\documentclass[12pt,reqno]{amsart}
\usepackage{amsmath}
\usepackage{graphicx}
\usepackage{amssymb}
\usepackage{amsfonts}
\usepackage{amsmath,latexsym,amssymb,amsfonts,amsbsy, amsthm}
\usepackage[usenames]{color}
\usepackage{xspace,colortbl}
\usepackage{mathrsfs}
\usepackage[colorlinks,linkcolor=blue,citecolor=blue]{hyperref}
\usepackage[titletoc]{appendix}
\usepackage{pdfsync}
\usepackage{esint}

\allowdisplaybreaks

\renewcommand{\theequation}{\thesection.\arabic{equation}}
\newcommand{\beq}{\begin{equation}}
	\newcommand{\eeq}{\end{equation}}
\newcommand{\ben}{\begin{eqnarray}}
	\newcommand{\een}{\end{eqnarray}}
\newcommand{\beno}{\begin{eqnarray*}}
	\newcommand{\eeno}{\end{eqnarray*}}

\newtheorem{thm}{Theorem}[section]
\newtheorem{defi}[thm]{Definition}
\newtheorem{lem}[thm]{Lemma}
\newtheorem{prop}[thm]{Proposition}
\newtheorem{coro}[thm]{Corollary}
\newtheorem{rmk}[thm]{Remark}
\newtheorem{exam}[thm]{Example}

\newtheorem*{question}{Question}
\newtheorem{treenodedef}[thm]{Definition}

\def\XXint#1#2#3{{\setbox0=\hbox{$#1{#2#3}{\int}$ }
		\vcenter{\hbox{$#2#3$ }}\kern-.6\wd0}}

\numberwithin{equation}{section}

\begin{document}
\title[bubble tree]{On Bubble Tree Convergence in the Two-Dimensional
Lane-Emden Problem}
\author[K.L. Wang]{Kelei Wang}
\address{School of Mathematics and Statistics, Wuhan University,
Wuhan, China}
\email{wangkelei@whu.edu.cn}

\author[J.C. Wei]{Juncheng Wei}
\address{Department of Mathematics, Chinese University of Hong Kong,
Shatin, New Territories, Hong Kong}
\email{wei@math.cuhk.edu.hk}

\author[K. Wu]{Ke Wu}
\address{School of Mathematics, Yunnan Normal University, Kunming, China}
\email{kewu@ynnu.edu.cn}

\author[H.Q. Zhao]{Hanqing Zhao}
\address{School of Mathematics and Statistics, Wuhan University,
Wuhan, China}
\email{zhq25math@whu.edu.cn}

\date{\today}


     \renewcommand{\theequation}{\thesection.\arabic{equation}}
	\setcounter{equation}{0}
\begin{abstract}
We develop a new method for bubble construction and no-neck mass
estimates for sign-changing planar Lane--Emden sequences as
$p\to+\infty$ under a uniform mass bound.
We derive the key no-neck estimates from a Pohozaev lower bound and
an angular energy estimate, which give a linear differential inequality.
In particular, our argument requires neither boundary conditions nor a
classification of singular bubbles.
Bubble selection and no-neck estimates may be useful in other
two-dimensional concentration problems.

As an application to the Dirichlet problem, we derive relations among
local peak values and establish Pohozaev identities at the tree nodes,
which resolve
the local
maximum and energy conjectures in [De Marchis, Ianni and Pacella,
J. Eur. Math. Soc. 2015] and the nonexistence conjecture for complete
regular clusters in [Battaglia, Ianni and Pistoia, J. Funct. Anal. 2025].
\end{abstract}

	\maketitle

	\vspace{-2.5\baselineskip}
{\small\setlength{\baselineskip}{12pt}\tableofcontents}
\section{Introduction}
In this paper, we consider bubble tree convergence
as $p\to+\infty$ for the two-dimensional Lane--Emden equation
\begin{equation}\label{eqn:solution to superlinear equation}
    -\Delta u=|u|^{p-1}u\quad\text{ in }\,\, \Omega,
\end{equation}
where $\Omega\subset\mathbb{R}^2$ is a domain, and
$u\in H^1_{\mathrm{loc}}(\Omega)\cap L^{p+1}_{\mathrm{loc}}(\Omega)$.
Under only the uniform mass bound
\begin{equation}\label{eq-mass-bound-intr}
    \limsup_{p\to+\infty}\int_{\Omega}V_p\,\mathrm{d} x<+\infty, \quad \text{where}~~ V_p:=p|u_p(x)|^{p-1},
\end{equation}
we show that the concentration of $V_p$ occurs only at finitely mani points,  and we  construct a finite bubble tree at
each interior concentration point. There bubble trees consists of regular or singular Liouville bubbles.
We also establish a mass quantization property, showing that the local mass at each concentration point are given by  these bubbles.

\subsection{Motivation and Previous Results}
The large exponent limit has been studied by many people for the Dirichlet
problem
\begin{equation}\label{eqn:solution to Dirichlet problem}
    \begin{cases}
        -\Delta u=|u|^{p-1}u\quad\text{ in }\,\,\Omega,\\
        u=0\quad\text{ on }\,\,\partial\Omega,
    \end{cases}
\end{equation}
when $\Omega$ is a smooth bounded domain in $\mathbb{R}^2$. Solutions to \eqref{eqn:solution to Dirichlet problem} are
critical points of the functional $J_p:H_0^1(\Omega)\to\mathbb{R}$,
\begin{equation}\label{energy functional }
J_p(u)=\frac{1}{2}\int_\Omega |\nabla u|^2\,\mathrm{d} x
       -\frac{1}{p+1}\int_\Omega |u|^{p+1}\,\mathrm{d} x.
\end{equation}
Variational methods give positive and sign-changing solutions for every
$p>1$. Such solutions can only exihibit concentration phenomena as $p\to+\infty$, because in 
dimension two there is no finite critical Sobolev exponent.

 Ren-Wei \cite{R-W-94,R-W-96} first studied the large exponent limit for least
energy positive solutions and proved that they concentrate at a single
point. The limiting local maximum and the regular Liouville bubble were
identified by Adimurthi-Grossi
\cite{adimurthi-grossi-2004}.
For general positive solutions, De Marchis-Ianni-Pacella
\cite{demarchis-ianni-pacella-2017} proved that a bound on the scaled
energy 
\begin{equation}\label{eq-scaled-energy-bound}
\limsup_{p\to+\infty}p\int_\Omega|\nabla u_p|^2\,\mathrm{d}x<+\infty,
\end{equation}
yields finitely many
concentration points. De Marchis-Grossi-Ianni-Pacella
\cite{demarchis-grossi-ianni-pacella-2018} and Thizy \cite{T-19}
proved that the local maximum values of $u_p$ converge to $\sqrt e$, and that each concentration point contributes
$8\pi e$ to the scaled energy.
Kamburov-Sirakov \cite{kamburov-sirakov-2018} obtained uniform
$L^\infty$ estimates in this setting; see also Battaglia
\cite{battaglia-2019} for results on simply connected domains.

The locations of concentration points form a critical point of the
Kirchhoff--Routh function.
Under suitable topological assumptions, Esposito-Musso-Pistoia
\cite{esposito-musso-pistoia-2006} constructed positive solutions with
several concentration points. For these bubbling solutions, the Morse
index, nondegeneracy and uniqueness have been studied by
De Marchis-Grossi-Ianni-Pacella
\cite{demarchis-grossi-ianni-pacella-2019}, Grossi-Ianni-Luo-Yan
\cite{grossi-ianni-luo-yan-2022} and Ianni-Luo-Yan
\cite{ianni-luo-yan-2025}.

For sign-changing solutions, there could appear the bubble cluster and bubble tower phenomena, so one must also consider the relative
positions and scales of positive and negative bubbles.
Grossi-Grumiau-Pacella \cite{G-G-P-13} studied the low energy case.
When the limiting scaled energy is $16\pi e$, Chen-Cheng-Zhao
\cite{C-C-Z-24} proved sharp estimates for the local maximum values,
including the comparison
$p(\lVert u_p^+\rVert_\infty-\lVert u_p^-\rVert_\infty)=O(1)$.
They also proved nondegeneracy when the Kirchhoff--Routh function is
nondegenerate at the concentration points of concentrating solutions.
Esposito-Musso-Pistoia
\cite{esposito-musso-pistoia-2007} also constructed solutions whose nodal
line meets $\partial\Omega$.

At higher energies, several bubbles may concentrate at the same point
on different scales. A description of these bubbles must therefore include
their relative scales.
Grossi-Grumiau-Pacella \cite{grossi-grumiau-pacella-2014} analyzed
bubble~towers containing regular and singular Liouville bubbles in the
radial case. Under symmetry, energy, and nodal assumptions,
De Marchis-Ianni-Pacella \cite{demarchis-ianni-pacella-2015} identified
positive regular and negative singular bubbles concentrating at the same
point. Motivated by the radial case, they formulated conjectures on the
limiting peak values and energies. For radial solutions with a fixed number of nodal regions,
Ianni-Salda\~na \cite{ianni-saldana-2021} obtained sharp asymptotics.
Further towering solutions were constructed by
Pistoia-Ricciardi \cite{pistoia-ricciardi-2024}.

Battaglia-Ianni-Pistoia \cite{battaglia-ianni-pistoia-2025} studied
clustering solutions in which different centers approach the same point.
For these clustering solutions, one must consider both the bubble scales
and the relative positions of the centers.

The rescaling of these towers and clusters leads to Liouville equations.
The regular bubbles satisfy $-\Delta w=e^w$.
For this equation, Brezis-Merle \cite{B-M-91} established local
concentration compactness. The $\sup+\inf$ estimate was proved by
Brezis-Li-Shafrir \cite{B-L-S-93}, and Li-Shafrir \cite{L-S-94}
established mass quantization.

For Lane--Emden sequences, the mass of smaller bubbles may appear as
Dirac masses in a bubble at a larger scale. Thus the regular bubbles
alone need not exhaust the mass at a concentration point. This requires
identifying the singular bubbles and estimating the mass on the connecting necks.

Our purpose is to exhaust the full concentration mass in a local
setting, without imposing boundary conditions or assuming symmetry of the bubbles. Under the mass bound, we construct a finite bubble
tree and prove that no mass is lost on the connecting necks.

\subsection{Problem Setup and Main Results}
\leavevmode%
Throughout the paper, when writng $p\to+\infty$, we always mean a sequence $p_i\to+\infty$. We often  pass to subsequences whenever necessary.
Unless otherwise stated, estimates involving $p$ hold only for sufficiently large
$p$, with a threshold that may depend on the fixed parameters.

For a sequence $u_p$ solving \eqref{eqn:solution to superlinear equation}, recalling \eqref{eq-mass-bound-intr},
we may assume the uniform mass bound
\begin{equation}\label{mass bound cond}
    \limsup_{p\to+\infty}\int_{\Omega}V_p(x)\,\mathrm{d}x
       \leq M<+\infty.
\end{equation}
\begin{question}
Under \eqref{mass bound cond}, how can we describe
the convergence properties of $V_p$ in the interior of $\Omega$?
\end{question}
In order to describe the convergence properties, we introduce the following definition of bubble.
We distinguish between regular and singular Liouville bubbles.
\begin{defi}[Regular and singular bubbles]
\leavevmode
\begin{enumerate}
\item[(i)]
A \emph{regular bubble} is a function
\(w\in C^2(\mathbb R^2)\) satisfying
\[
\begin{cases}
    -\Delta w=e^w \quad \text{in }\mathbb R^2,\\[1mm]
    \displaystyle\int_{\mathbb R^2}e^w\,dx<+\infty.
\end{cases}
\]

\item[(ii)]
A \emph{singular bubble} is a function
\[
w\in L^1_{\mathrm{loc}}(\mathbb R^2)
\cap C^2\bigl(\mathbb R^2\setminus\{z_1,\ldots,z_\ell\}\bigr)
\]
satisfying, in the sense of distributions,
\[
\begin{cases}
    -\Delta w
=e^w-\displaystyle\sum_{k=1}^{\ell}\alpha_k\delta_{z_k}
\quad \text{in }\mathbb R^2,\\[2mm]
    \displaystyle\int_{\mathbb R^2}e^w\,dx<+\infty,
\end{cases}
\]
where \(\{z_k\}_{k=1}^{\ell}\subset\mathbb R^2\) is a finite set and
\(\alpha_k> 0\) is the mass concentrated at \(z_k\).
\end{enumerate}
A \emph{bubble} is either a regular bubble or a singular bubble.
\end{defi}
Our main result is the following.
\begin{thm}\label{thm-main}\label{rmk-bubble-tree-structure}
Let $(u_p)$ be a sequence of solutions to
\eqref{eqn:solution to superlinear equation} in $\Omega$, satisfying
\eqref{mass bound cond}.
Then the following statements hold.
\begin{enumerate}
\item[(i)] There   exist $V_{\infty}\in L^1(\Omega)$, a finite set $\{x_1,\dots, x_N\}\subset\Omega$ and the corresponding local mass $m_i\geq 8\pi$ such that
\[V_p \,\mathrm{d}x\rightharpoonup V_{\infty}\,\mathrm{d}x+\sum_{i=1}^N m_i\delta_{x_i},\]
locally in the sense of Radon measures.
Moreover, 
\[V_{\infty}\in  C^\infty(\Omega\setminus\{x_1,\dots, x_N\}).\]
\item[(ii)] For each $i$, there exist finitely many bubbles $\{U_{ij}\}_{j=1}^{N_i}$ such that
    \begin{equation}\label{eq-identy-mass}
        m_i=\sum_{j=1}^{N_i} \int_{\mathbb{R}^2} e^{U_{ij}} \,\mathrm{d} x.
    \end{equation}
\end{enumerate}
\end{thm}

These bubbles arise from the finite bubble tree constructed in Section~\ref{sec-bubble-tree}, and the no-neck estimates in Section~\ref{sec-no-neck} give the mass identity \eqref{eq-identy-mass}.

\begin{rmk}
The scaling invariance of the potential mass makes \eqref{mass bound cond} a natural assumption. Under the rescaling
\[
 \widetilde u_p(x)=r^{\frac{2}{p-1}}u_p(x_0+rx),\qquad
 \widetilde V_p(x)=r^2V_p(x_0+rx),
\]
the integral of $V_p$ over a region equals that of $\widetilde V_p$ over the corresponding rescaled region.
\end{rmk}

\begin{rmk}\label{morse index and mass bound}
For sequences of solutions to
\eqref{eqn:solution to superlinear equation},
a uniform bound on the Morse index in $B_1$ implies \eqref{mass bound cond};
see \cite[\mbox{Theorem~1.1}]{Y-book}.
\end{rmk}

For sequences solving the Dirichlet problem \eqref{eqn:solution to Dirichlet problem} and satisfying \eqref{eq-scaled-energy-bound}, $V_\infty=0$, see \cite[Proposition~2.2]{demarchis-ianni-pacella-2015}. In the local problem, the limiting measure may have both a nonzero density $V_\infty$ and a Dirac mass, as the following example shows.

\begin{exam}
Let $u_p$ be the least energy nodal radial solution (with $u_p(0)>0$) of
\eqref{eqn:solution to Dirichlet problem} in $B_1(0)$. Define
\[\widetilde{V}_p(x)=(\lambda_p^-)^2V_p(\lambda_p^-x),\]
where $\lambda_p^-$ is chosen so that
$p(\lambda_p^-)^2\lVert u_p^-\rVert_\infty^{p-1}=1$.
The asymptotics in \cite{grossi-grumiau-pacella-2014} imply that
\[\widetilde{V}_p\,\mathrm{d}x\rightharpoonup
  \widetilde{V}_\infty\,\mathrm{d}x+\widetilde m\delta_0,\]
where $\widetilde m>0$ and
$\widetilde{V}_\infty>0$ in $B_1(0)\setminus\{0\}$.
\end{exam}

To describe the bubbles in Theorem~\ref{thm-main} more explicitly, we recall the available classification results for regular and singular Liouville equations.

\begin{rmk}
Chen-Li \cite{Chen-Li-91} proved that all solutions of
\[
 \begin{cases}
  -\Delta U=e^U\quad\text{in }\mathbb R^2,\\
  \displaystyle\int_{\mathbb R^2}e^U\,\mathrm{d}x<+\infty,
 \end{cases}
\]
have the form
\[
 U(x)=\log\frac{8\lambda^2}{(1+\lambda^2|x-x_0|^2)^2},
 \qquad \lambda>0,\quad x_0\in\mathbb R^2,
\]
and mass $8\pi$.

For a single source with $a>-1$, Prajapat-Tarantello \cite{P-T-01}
classified the solutions~of
\[
 \begin{cases}
  -\Delta U=e^U-4\pi a\delta_0\quad\text{in }\mathbb R^2,\\
  \displaystyle\int_{\mathbb R^2}e^U\,\mathrm{d}x<+\infty,
 \end{cases}
\]
and showed that their mass is $8\pi(1+a)$, with $a=0$ giving the regular equation above.
For $a>0$, Esposito \cite{E-SIAM-05} and del Pino-Esposito-Musso
\cite{dP-E-M-12} proved nondegeneracy results.

For several singularities with source terms $4\pi a_k\delta_{z_k}$, Lin-Wei-Yang-Zhang obtained mass restrictions when all coefficients $a_k$ are positive integers \cite[Theorem~2.1]{L-W-Y-Z-18}. They also treated the case in which one coefficient is any real number greater than $-1$ and all the others are positive integers \cite[Theorem~2.2]{L-W-Y-Z-18}. The bubbles in Theorem~\ref{thm-main} may fail to satisfy these conditions on the coefficients. A complete
classification in the case of multiple singularities remains open.
\end{rmk}

\begin{rmk}\label{rmk-dirichlet-single-source-conjecture}\label{rmk-intro-dirichlet-tree}
The mass decomposition in Theorem~\ref{thm-main} allows bubbles with
several singularities. Every nonzero bubble has mass at least $8\pi$ by
Proposition~\ref{bubble-enrgy-up-bound}. For a sequence of solutions to
the Dirichlet problem \eqref{eqn:solution to Dirichlet problem} satisfying
\eqref{eq-scaled-energy-bound}, we conjecture that every singular
Liouville bubble arising as $p\to+\infty$ has exactly one singular point.
\end{rmk}

For the Dirichlet problem \eqref{eqn:solution to Dirichlet problem}, we obtain the following necessary conditions on a complete bubble tree.

\newtheorem{introtreethm}[thm]{Theorem}
\begin{introtreethm}\label{thm-dirichlet-tree-conditions}
Let $\Omega\subset\mathbb R^2$ be a smooth bounded domain, and let $u_p$ be a sequence of solutions to \eqref{eqn:solution to Dirichlet problem} satisfying \eqref{eq-scaled-energy-bound}
for all sufficiently large $p$.
Suppose that $0\in\Omega$ is the only concentration point in $\overline\Omega$.
Let $\mathcal T$ be a complete finite bubble tree at $0$, and let $\mathcal T_{\operatorname{bubble}}$ be the set of bubble nodes of $\mathcal T$.
For $\nu\in\mathcal T_{\operatorname{bubble}}$, let $W_\nu$ be the limiting Liouville bubble.
Choose points $y_{\nu,p}$ whose rescaled coordinates at node $\nu$ converge to a point away from the singularities of $W_\nu$.
The bubble masses and the signed and absolute local peak values are
\[
 m_\nu:=\int_{\mathbb R^2}e^{W_\nu}\,\mathrm{d}z,
 \qquad u_\nu:=\lim_{p\to\infty}u_p(y_{\nu,p}),
 \qquad A_\nu:=|u_\nu|\geq1.
\]
For distinct $\eta,\nu\in\mathcal T_{\operatorname{bubble}}$, define
\[
 \operatorname{dist}(\eta,\nu):=
 \lim_{p\to\infty}\frac{\log|y_{\eta,p}-y_{\nu,p}|}{p}.
\]
For $\eta\in\mathcal T$, let $\mathcal T_{\operatorname{bubble}}(\eta)$ consist of the bubble nodes in the subtree rooted at $\eta$, including $\eta$ when it is a bubble.
Then these quantities satisfy
\[
\begin{cases}
 \displaystyle
 u_\nu=\frac{u_\nu m_\nu}{4\pi}\log A_\nu
 -\frac{1}{2\pi}
   \sum_{\substack{\eta\in\mathcal T_{\operatorname{bubble}}\\\eta\ne\nu}}
      u_\eta m_\eta\operatorname{dist}(\eta,\nu),
 &\nu\in\mathcal T_{\operatorname{bubble}},\\[4pt]
 \displaystyle
 \left(\sum_{\nu\in\mathcal T_{\operatorname{bubble}}}u_\nu m_\nu\right)^2
 =8\pi\sum_{\nu\in\mathcal T_{\operatorname{bubble}}}u_\nu^2m_\nu,
 &\\[4pt]
 \displaystyle
 \left(\sum_{\nu\in\mathcal T_{\operatorname{bubble}}(\eta)}u_\nu m_\nu\right)^2
 =8\pi\sum_{\nu\in\mathcal T_{\operatorname{bubble}}(\eta)}u_\nu^2m_\nu,
 &\eta\in\mathcal T.
\end{cases}
\]
\end{introtreethm}

We apply these relations to a two-bubble tower and a regular cluster under rotational symmetry.
In the following two theorems, let $\Omega\subset\mathbb R^2$ be a
smooth bounded domain containing $0$, invariant under a finite cyclic
group $G$ of rotations about $0$. Write $k=|G|$, and let $\mathcal R_k$
denote rotation through $2\pi/k$. Let $u_p$ be $G$-invariant solutions of
\eqref{eqn:solution to Dirichlet problem} satisfying
\[
 p\int_\Omega|\nabla u_p|^2\,\mathrm{d}x\leq E_0<+\infty
\]
for all sufficiently large $p$. Write $u_p^+=\max\{u_p,0\}$ and
$u_p^-=\max\{-u_p,0\}$. For the positive and negative peak points
$x_p^\pm$ specified in each theorem, set
\[
 A_p=u_p(x_p^+),\qquad B_p=-u_p(x_p^-),\qquad
 (\lambda_p^+)^2pA_p^{p-1}=1,\qquad
 (\lambda_p^-)^2pB_p^{p-1}=1,
\]
and put $d_p=|x_p^--x_p^+|$.

The first application concerns a two-bubble tower.

\begin{thm}\label{coro-tower-conjectures}
Assume that $\Omega$ is connected, $k\geq4e$, $E_0<40\pi e$, and $u_p$
has exactly two nodal domains. Write
\[
 {\mathrm{NL}_p:=\overline{\{x\in\Omega:u_p(x)=0\}}}
\]
for the nodal line,
and assume that $0\notin\mathrm{NL}_p$ and
$\mathrm{NL}_p\cap\partial\Omega=\varnothing$.
Choose $x_p^+$ and $x_p^-$ as global maximum and minimum points of $u_p$,
respectively, and fix the sign so that $A_p=\lVert u_p\rVert_\infty$.
Then the complete concentration tree at $0$ consists of exactly two
bubbles, namely an inner positive regular bubble and an outer negative bubble
with one singularity. They exhaust the full nonlinear mass and energy of the
solution. Moreover,
\[
 \begin{aligned}
 A:=\lim_{p\to+\infty}A_p
   &=\frac{\sqrt e}{\bar t}
       e^{\frac{\bar t}{2(\bar t+\sqrt e)}}\mathrel{\approx}2.460746,\\
 B:=\lim_{p\to+\infty}B_p
   &=e^{\frac{\bar t}{2(\bar t+\sqrt e)}}\mathrel{\approx}1.175425,
 \end{aligned}
\]
where $\bar t\in(0,1)$ is the unique root of
\[
 2\sqrt e\log\bar t+\bar t=0,\qquad \bar t\mathrel{\approx}0.787545.
\]
In particular, $A>\sqrt e$ and $1<B<\sqrt e$. The positive and negative
scaled energies satisfy
\[
 \begin{aligned}
 \lim_{p\to+\infty}p\int_\Omega|\nabla u_p^+|^2\,\mathrm{d}x
       &=8\pi A^2>8\pi e,\\
 \lim_{p\to+\infty}p\int_\Omega|\nabla u_p^-|^2\,\mathrm{d}x
       &=8\pi B(B+2A)>8\pi e.
 \end{aligned}
\]
\end{thm}

\begin{rmk}\label{rmk-conjectures}
Theorem~\ref{coro-tower-conjectures} resolves conjectures (C1)--(C3)
of De Marchis-Ianni-Pacella
\cite[Remark~5.2]{demarchis-ianni-pacella-2015}.
In the stated symmetric class, the peak values and scaled energies
coincide with those of the least energy nodal radial solution
\cite[Theorem~2]{grossi-grumiau-pacella-2014}, and the two bubbles
exhaust the concentration.
\end{rmk}

The second application concerns complete regular clusters.

\begin{thm}\label{coro-cluster-obstruction}
Suppose that, along a subsequence, $0$ is the only concentration
point in $\overline\Omega$ and the bubbles in the full bubble
tree at $0$ are exactly one positive regular bubble centered at
$x_p^+=0$ and $k$ negative regular bubbles
with centers
\[
 x_{j,p}=\mathcal R_k^{j-1}x_p^-,\qquad j=1,\ldots,k,
\]
and common absolute local peak value $B_p$.
The positive local peak
value is $A_p=u_p(0)$, and $d_p=|x_p^-|$.
If, in addition,
\[
 d_p\longrightarrow0,\qquad
 \frac{d_p}{\lambda_p^++\lambda_p^-}\longrightarrow+\infty,
\]
then $3\leq k\leq5$. In particular, such a complete regular cluster
cannot occur for $k\geq6$.
\end{thm}

\begin{rmk}\label{rmk-cluster-conjectures}
Theorem \ref{coro-cluster-obstruction} resolves the nonexistence conjecture
of Battaglia-Ianni-Pistoia
\cite[Remark 1.3]{battaglia-ianni-pistoia-2025} for the complete regular
configuration stated above. The existence of such a cluster for $k=3$
remains open, as discussed in
\cite[Remark 1.4]{battaglia-ianni-pistoia-2025}.
\end{rmk}

\subsection{\texorpdfstring{\for{toc}{Difficulties and Outline}\except{toc}{Difficulties and Outline}}{Difficulties and Outline}}
\begingroup
\emergencystretch=1em
De Marchis-Ianni-Pacella \cite[Proposition~2.2]{demarchis-ianni-pacella-2015}
used Druet's method \cite{druet-2006} to select finitely many regular
bubbles satisfying the bubble cluster conditions.
However, this selection does not show that these bubbles carry all the energy,
and it does not exclude other bubbles
\cite[Remark 5.2]{demarchis-ianni-pacella-2015}.

\endgroup

We build the tree from the superlevel sets 
$\{s_m^2V_p>\gamma\}$ at geometric scales $s_m$, selecting bubble regions via ball coverings of these sets.
 We then define an equivalence relation on these bubble regions: two regions are equivalent whenever their associated balls have comparable radii and the distance between their centers is bounded by a fixed multiple of either radius. Node domains (see Definition~\ref{def-node-domain}) with positive limiting potential mass are bubble domains, while those with zero limiting mass are null domains. Necks are the annuli between parent and child scales.

Epsilon-regularity gives a fixed positive lower bound for the potential mass of a small ball centered in each selected region.
Since these balls have bounded overlap, the mass bound controls the number of selected regions and hence gives a finite tree.
The covering property and the tree structure (see Section~\ref{sec-bubble-tree}) also give uniform local bounds for the rescaled potentials away from the child points.
Away from the child points, the rescaled potentials converge locally to either zero or $e^W$. Here $W$ is a finite-mass solution of a regular or singular Liouville equation, with singularities only at the child points. Moreover, leaves carry regular bubbles of mass $8\pi$.

To complete the mass identity, we must show that the connecting necks carry no mass.
On each neck region at scale $s_m$, the construction gives
\[
 s_m^2V_p(x)<\gamma.
\]%
This bound alone does not control the total mass on long necks.
For the Liouville equation, moving-plane or moving-sphere arguments yield $\sup+\inf$ estimates \cite{B-L-S-93}.
Li-Shafrir \cite{L-S-94} use estimates of this type to derive pointwise decay on necks.
Adapting this argument presents two difficulties.
First, we do not assume symmetry of the bubbles, and no general classification is available for bubbles with several singularities.
Second, the necks may intersect the nodal set of $u_p$, so comparison arguments for positive solutions cannot be applied across the nodal set.

We employ the following method to estimate the mass density in cylindrical coordinates.
After translating the center of the neck to the origin, let $\lambda_1$ be its inner concentration scale.
Set $r=\lambda_1e^t$ and define
\[
 f_p(t)=r^2\int_{\mathbb S^1}V_p(r\theta)\,\mathrm{d}\theta.
\]%
Its integral over the corresponding cylinder interval is exactly the neck mass.
We derive decay estimates for $f_p$ to control this integral.
The Pohozaev identity and the mass $8\pi$ of a regular leaf give a lower bound for the radial energy.
For the rescaled solution $v_p(t,\theta):=r^{\frac{2}{p-1}}u_p(r\theta)$, we compare the angular energy of $|v_p|^{\frac{p-1}{2}}$ with its squared $L^2$ norm. At each fixed $t$, if the angular energy is small relative to this squared norm, the radial term gives the required lower bound for the positive terms in $f_p''$; otherwise, the angular term does. In either case, after absorbing the negative terms, we obtain a linear differential inequality for $f_p$.
A comparison argument gives exponential decay of $f_p$ away from both ends of the cylinder.

\begin{samepage}
\noindent{Integrating this estimate gives}
\[
 \lim_{R\to+\infty}\limsup_{p\to+\infty}
       \int_{\mathcal N_\nu(R)}V_p\,\mathrm{d}x=0.
\]
\end{samepage}%
Together with the node limits, this proves Theorem~\ref{thm-main}.

The rest of the paper is organized as follows. Section~\ref{sec-concentration-compactness} establishes the local concentration and convergence estimates. These estimates are used in Section~\ref{sec-bubble-tree} to construct the bubble tree. Section~\ref{sec-no-neck} proves the no-neck estimates and completes the proof of Theorem~\ref{thm-main}. Section~\ref{sec-local-maximum} proves the necessary conditions in Theorem~\ref{thm-dirichlet-tree-conditions} and applies them to prove Theorems~\ref{coro-tower-conjectures} and~\ref{coro-cluster-obstruction}.
Appendix~\ref{app:bubble-mass} proves that each Liouville bubble has mass at least $8\pi$.

\section{Concentration Compactness Property}\label{sec-concentration-compactness}

In this section, we establish the local estimates needed for the bubble tree construction.
For fixed $p$, standard elliptic estimates give
\[
 u_p\in L^q_{\mathrm{loc}}(\Omega),\quad
 |u_p|^{p-1}u_p\in L^q_{\mathrm{loc}}(\Omega),\quad
 u_p\in W^{2,q}_{\mathrm{loc}}(\Omega),\qquad {\text{for any }}1<q<\infty,
\]
which implies $u_p\in C^2_{\mathrm{loc}}(\Omega)$.

Recall that $V_p=p|u_p|^{p-1}$. It satisfies
\begin{equation}\label{4}
 -\Delta V_p=\frac{p-1}{p}V_p^2
 -\frac{p-2}{p-1}\frac{|\nabla V_p|^2}{V_p}.
\end{equation}
On the nodal set of $u_p$, the quotient is defined by its continuous extension
\[
 \frac{|\nabla V_p|^2}{V_p}
 =p(p-1)^2|u_p|^{p-3}|\nabla u_p|^2.
\]
In particular, $V_p\in C^2_{\mathrm{loc}}(\Omega)$ and
$-\Delta V_p\leq V_p^2$ in $\Omega$.
Equation~\eqref{4} is invariant under the rescaling
\[
 \widetilde V_p(x):=r^2V_p(x_0+rx),\qquad
 \widetilde u_p(x):=r^{\frac{2}{p-1}}u_p(x_0+rx).
\]

\subsection{Epsilon-Regularity}

We mainly rely on the following $\varepsilon$-regularity result. It follows from Schoen's rescaling argument \cite{S-84},
see also \cite[Theorem~2.2.1]{T-00}.
\begin{lem}\label{lm-1}
There exist constants $\varepsilon^*\in(0,\frac{1}{2})$ and $C_1\geq 1$
such that for any  $f\in C^2(B_r(x_0))$ and $f\geq0$ satisfying
\[
 -\Delta f\leq f^2\quad\text{in }B_r(x_0),
\]
if
\[
 \int_{B_r(x_0)}f\,\mathrm{d}x\leq\varepsilon^*,\]
then
\[
 \sup_{B_{\frac{r}{2}}(x_0)}f
 \leq \frac{C_1}{r^2}\int_{B_r(x_0)}f\,\mathrm{d}x.
\]
\end{lem}
In view of \eqref{4}, this estimate holds for $f=V_p$ when $p\geq2$, whenever
$B_r(x_0)\subset\Omega$.

\begin{coro}\label{cor-2-2}
There exist a finite set
\[
 \mathcal S=\{x_1,\ldots,x_N\}\subset\Omega,
\]
numbers
$m_j\geq\varepsilon^*$, and a non-negative function
\[
 V_\infty\in L^1(\Omega)\cap L^\infty_{\mathrm{loc}}(\Omega\setminus\mathcal S)
\]
such that
\begin{equation}\label{eq-convergence}
 V_p\,\mathrm{d}x\rightharpoonup
 V_\infty\,\mathrm{d}x+\sum_{j=1}^Nm_j\delta_{x_j}.
\end{equation}
Moreover, $N\varepsilon^*\leq M$.
\end{coro}
\begin{proof}
The mass bound gives
$\int_{\Omega}V_p\,\mathrm{d}x\leq M+1$ for all sufficiently large $p$. After passing to a subsequence,
we have
\[
 {V_p\,\mathrm{d}x\rightharpoonup\mu
 \quad\text{locally in }\Omega,}
\]
where $\mu$ is a non-negative Radon measure satisfying
$\mu(\Omega)\leq M$. Define
\[
 \mathcal S=\{x\in\Omega:\mu(\{x\})\geq\varepsilon^*\}.
\]
Then $\#\mathcal S\leq \frac{M}{\varepsilon^*}$.

For $x\in\Omega\setminus\mathcal S$, choose $r_x>0$ with
$\overline{B_{r_x}(x)}\subset\Omega\setminus\mathcal S$ and
$\mu(\overline{B_{r_x}(x)})<\varepsilon^*$, which implies that
\[
 \limsup_{p\to\infty}\int_{B_{r_x}(x)}V_p\,\mathrm{d}x
 \leq\mu(\overline{B_{r_x}(x)})<\varepsilon^*.
\]
Lemma~\ref{lm-1} gives
\[
 \sup_{B_{\frac{r_x}{2}}(x)}V_p
 \leq\frac{C_1}{r_x^2}\int_{B_{r_x}(x)}V_p\,\mathrm{d}x
 \leq C_x,\qquad {\text{for sufficiently large }p}.
\]
Thus $\mu$ has a locally bounded density on $\Omega\setminus\mathcal S$.
For a compact $K\subset\Omega\setminus\mathcal S$, take a finite covering
\[
 K\subset\bigcup_{l=1}^J B_{\frac{r_{x_l}}{2}}(x_l),
\]
and use the local bounds on these balls to obtain
\[
 \sup_K V_p\leq\max_{1\leq l\leq J}C_{x_l},\qquad
 {\text{for sufficiently large }p}.
\]

The Radon--Nikodym theorem  yields
\begin{samepage}
\[
 \mu=V_\infty\,\mathrm{d}x
       +\sum_{j=1}^N\mu(\{x_j\})\delta_{x_j},\qquad
 m_j:=\mu(\{x_j\})\geq\varepsilon^*,
\]
where $V_\infty\in L^1(\Omega)\cap
L^\infty_{\mathrm{loc}}(\Omega\setminus\mathcal S)$.
\end{samepage}
\end{proof}

Fix $x_j\in\mathcal S$ and choose $R_j>0$ so that
$\overline{B_{2R_j}(x_j)}\subset\Omega$ contains no other concentration
point. On $B_1(0)$, define
\[
 \widetilde u_p(z):=(2R_j)^{\frac{2}{p-1}}u_p(x_j+2R_jz),\qquad
 \widetilde V_p(z):=(2R_j)^2V_p(x_j+2R_jz).
\]
The mass is invariant under this rescaling, and the
limiting density becomes
\[
 \widetilde V_\infty(z)=(2R_j)^2V_\infty(x_j+2R_jz).
\]
For each fixed $r\in(0,1)$, the annulus
$\overline{B_{2R_j}(x_j)}\setminus B_{2rR_j}(x_j)$ is a compact subset
of $\Omega\setminus\mathcal S$.
Thus, by Corollary~\ref{cor-2-2}, there exists $D(r)>0$ for some $r\in(0,1)$ such that
\[\limsup_{p\to+\infty}\sup_{x\in B_1(0)\setminus B_r(0)}\widetilde{V}_p(x)
       \leq D(r)<+\infty.\]

From now on, we isolate each concentration point and rescale to
$B_1(0)$, with a single concentration point at $0$.
We may assume that
\begin{equation}\label{eq:single-concentration}
 V_p\,\mathrm{d}x\rightharpoonup V_\infty\,\mathrm{d}x+m\delta_0,
 \qquad m\geq\varepsilon^*.
\end{equation}
where
$V_\infty\in L^1(B_1)\cap L^\infty_{\mathrm{loc}}(B_1\setminus\{0\})$. Here $V_p$ satisfies the uniform mass bound
\begin{equation}\label{mass bound cond-1}
    \limsup_{p\to+\infty}\int_{B_1(0)}V_p(x)\,\mathrm{d}x
       \leq M<+\infty{,}
\end{equation}
and the outer annulus bound
\begin{equation}\label{non-blowup 1/2-1}
    \limsup_{p\to+\infty}\sup_{B_1(0)\setminus B_r(0)} V_p(x)
       \leq D(r)<+\infty,\quad r\in(0,1).
\end{equation}

\subsection{\texorpdfstring{$L^\infty$}{L-infinity} Estimates}

We first use the Pohozaev identity \cite{P-65} and the mass bound to obtain a uniform interior bound for $u_p$.

\begin{lem}\label{Pohozaev identity}
For $\overline{B_r(x_0)}\subset B_1$, one has
\[
\begin{aligned}
 \frac{2}{p+1}\int_{B_r(x_0)}|u_p|^{p+1}\,\mathrm{d}x
 ={}&r\int_{\partial B_r(x_0)}(\partial_{\vec{n}} u_p)^2\,\mathrm{d}s
 -\frac r2\int_{\partial B_r(x_0)}|\nabla u_p|^2\,\mathrm{d}s\\
 &+\frac r{p+1}\int_{\partial B_r(x_0)}|u_p|^{p+1}\,\mathrm{d}s,
\end{aligned}
\]
where $\vec{n}$ is the outer unit normal and $\partial_{\vec{n}}f:=\nabla f\cdot\vec{n}$.
\end{lem}
\begin{proof}
Set $X:=x-x_0$.
Equation~\eqref{eqn:solution to superlinear equation} gives
\[
 \operatorname{div}\left((X\cdot\nabla u_p)\nabla u_p
 -\frac12|\nabla u_p|^2X+{\frac{|u_p|^{p+1}}{p+1}}X\right)
 ={\frac{2}{p+1}|u_p|^{p+1}}.
\]
We integrate over $B_r(x_0)$ and use $X=r\vec{n}$ on $\partial B_r(x_0)$ to obtain
the identity.
\end{proof}

\begin{lem}\label{lm-leng}
Let $(u_p)$ solve \eqref{eqn:solution to superlinear equation} in $B_1(0)$
and satisfy \eqref{mass bound cond-1}. There exists $C_2=C_2(M)\geq1$ such that,
for all sufficiently large $p$,
\[
 \|u_p\|_{L^\infty(B_{1/2})}\leq C_2.
\]
\end{lem}
\begin{proof}
By \eqref{mass bound cond-1}, for sufficiently large $p\geq8$,
$\int_{B_1}V_p\,\mathrm{d}x\leq M_0:=M+1$.
Set  
\[
 L_p:=\max_{\overline{B_{3/4}}}(3/4-|x|)^{2/(p-1)}|u_p(x)|.
\]
We may assume $L_p>1$. Choose a point $x_p$ at
which the maximum is attained, and write $r_p=3/4-|x_p|>0$. Replacing $u_p$ by
$-u_p$ if necessary, we may assume $u_p(x_p)>0$. Put
\[
 A_p:=2^{2/(p-1)}u_p(x_p),\quad
 \lambda_p:=(pA_p^{p-1})^{-1/2},\quad R_p:=\frac{r_p}{2\lambda_p},\quad
 v_p(y):=\frac{u_p(x_p+\lambda_p y)}{A_p}.
\]
The choice of $x_p$ gives $|v_p|\leq1$ in $B_{R_p}$, and
\[
 v_p(0)=2^{-2/(p-1)},\qquad
 -\Delta v_p=\frac1p|v_p|^{p-1}v_p\quad\text{in }B_{R_p},\qquad
 \int_{B_{R_p}}|v_p|^{p-1}\,\mathrm{d}y\leq M_0.
\]
Moreover, $R_p=\sqrt p\,L_p^{(p-1)/2}$. 

{\bf Claim.}\quad  $\log R_p\leq C(M)p$.

If $R_p<e^2$, this is immediate. Hence in the following we assume  $R_p\geq e^2$. Since $\Delta v_p\geq-1/p$, the mean
value inequality applied to $v_p(y)+|y|^2/(4p)$ gives
\[
 \frac{1}{|B_1|}\int_{B_1}v_p\,\mathrm{d}y\geq2^{-2/(p-1)}-\frac1{8p}
 \geq1-\frac3p.
\]
By Jensen's inequality and $p\geq8$, there is an absolute constant $c_0>0$ such that
\[
 \int_{B_1}|v_p|^{p+1}\,\mathrm{d}y
 \geq\pi\left(1-\frac3p\right)^{p+1}\geq c_0.
\]
Define the logarithmic cutoff $\chi$ by
\[
 \chi(y)=
 \begin{cases}
  1,& |y|\leq\sqrt R_p,\\
  \dfrac{2\log(R_p/|y|)}{\log R_p},& \sqrt R_p<|y|<R_p,\\
  0,& |y|\geq R_p.
 \end{cases}
\]
Then $\int|\nabla\chi|^2=4\pi/\log R_p$.

Testing the equation for $v_p$ with
$\chi^2v_p$ and using $|v_p|\leq1$ gives
\[
 \int_{B_{\sqrt R_p}}|\nabla v_p|^2\,\mathrm{d}y
 \leq\frac{2M_0}{p}+\frac{16\pi}{\log R_p}.
\]
Applying Lemma~\ref{Pohozaev identity} to $u_p$ on $B_{\lambda_p r_p}(x_p)$
and rescaling, we obtain, for $1\leq r\leq\sqrt R_p$,
\[
 \begin{aligned}
 \frac{2}{p(p+1)}\int_{B_r}|v_p|^{p+1}\,\mathrm{d}y
 ={}&r\int_{\partial B_r}(\partial_{\vec n}v_p)^2\,\mathrm{d}s
 -\frac r2\int_{\partial B_r}|\nabla v_p|^2\,\mathrm{d}s\\
 &+\frac{r}{p(p+1)}\int_{\partial B_r}|v_p|^{p+1}\,\mathrm{d}s.
 \end{aligned}
\]
Dividing by $r$ and integrating from $1$ to $\sqrt R_p$ gives
\[
 \frac{c_0\log R_p}{p(p+1)}
 \leq\frac12\int_{B_{\sqrt R_p}}|\nabla v_p|^2\,\mathrm{d}y
      +\frac{M_0}{p(p+1)}
 \leq\frac {M_0}p+\frac{8\pi}{\log R_p}+\frac{M_0}{p(p+1)}.
\]
If $\log R_p\geq p$, this gives $\log R_p/p\leq C(M)$; the same bound
holds trivially if $\log R_p<p$. This finishes the proof of the claim.

Since
$R_p=\sqrt p\,L_p^{(p-1)/2}$,  we get
\[\frac{1}{2}\frac{\log p}{p}+\frac{p-1}{2p}\log L_p \leq C(M).\]
Thus $L_p$ are bounded.

Finally, 
\[\sup_{B_{1/2}}|u_p|\leq 4L_p,\]
and we finish the proof.
\end{proof}

\subsection{Convergence near a Concentration Point}
We first establish a dichotomy on $V_\infty$.
\begin{samepage}
\begin{lem}\label{alternative}
Exactly one of the following
alternatives holds.
\begin{itemize}
 \item $V_\infty\equiv0$ in $B_1\setminus\{0\}$;
 \item $V_\infty>0$ everywhere in $B_1\setminus\{0\}$. There exist
 $\sigma\in\{-1,1\}$ and $w_\infty=\log V_\infty$ such that
 \[
  \begin{aligned}
  &\sigma u_p\longrightarrow1
  \quad\text{in }C^1_{\mathrm{loc}}(B_1\setminus\{0\}),\\
  &w_p:=p(\sigma u_p-1)+\log p\longrightarrow w_\infty
  \quad\text{in }C^2_{\mathrm{loc}}(B_1\setminus\{0\}).
  \end{aligned}
 \]
 The limit satisfies $-\Delta w_\infty=e^{w_\infty}$ in $B_1\setminus\{0\}$.
\end{itemize}
\end{lem}
\end{samepage}
\begin{proof}
Lemma~\ref{lm-1} and \eqref{eq:single-concentration} give, for
any compact $K\subset B_1\setminus\{0\}$ and large $p$,
\begin{equation}\label{eq-V_p-bound}
 \sup_K V_p\leq C_K.
\end{equation}
By \eqref{eq-V_p-bound}, we have
\begin{equation}\label{eq-u_p-bound}
 \sup_K|u_p|\leq(\frac{C_K}{p})^{\frac{1}{p-1}}{<1},\qquad
 \sup_K|\Delta u_p|\leq \frac{C_K}{p}.
\end{equation}
Standard elliptic estimates give
\begin{equation}\label{eq-lim-u-inf}
    \begin{cases}
    u_p\to u_\infty\quad \text{in }C^1_{\mathrm{loc}}(B_1\setminus\{0\}),\\
 \Delta u_\infty=0,\quad |u_\infty|\leq1
 \quad\text{in }B_1\setminus\{0\}.
\end{cases}
\end{equation}

Suppose $V_\infty\not\equiv0$. We show that the second alternative holds. Choose
a ball $ \overline{B_r(x_0)}\subset B_1\setminus\{0\}$ such that
\[
 c_0:=\int_{B_r(x_0)}V_\infty\,\mathrm{d}x>0.
\]
By the weak convergence of $V_p$, for large $p$,
\[
 \int_{B_r(x_0)}V_p\,\mathrm{d}x\geq \frac{c_0}{2}.\]
 Hence there exists a point 
$y_p\in B_r(x_0)$ such that
\[ V_p(y_p)\geq c:=\frac{c_0}{4|B_r(x_0)|}>0.
\]
We may assume $y_p\to y_0\in\overline{B_r(x_0)}$.
The lower bound for $V_p(y_p)$ and \eqref{eq-V_p-bound} give
\[
 |u_p(y_p)|=(\frac{V_p(y_p)}{p})^{\frac{1}{p-1}}\longrightarrow1.
\]
Since $|u_\infty(y_0)|=1$, the strong maximum principle gives
\[
 u_\infty\equiv 1 \quad \text{or} -1 \quad\text{in }B_1\setminus\{0\}.
\]
Assume it is the first case.
Then for every compact $K\subset B_1\setminus\{0\}$, by \eqref{eq-lim-u-inf},
\[
 \inf_K u_p>0,\qquad {\text{for large }p}.
\]

{\bf Claim.}\quad  For large $p$, $\|w_p\|_{L^\infty(K)}\leq C_K$.

Fix a compact $K\subset B_1\setminus\{0\}$ and choose a smooth connected
domain $\Omega$ such that
\[
 K\cup\overline{B_r(x_0)}\subset\Omega,\qquad
 \overline\Omega\subset B_1\setminus\{0\}.
\]
The definition of $V_p$ and the choice of $y_p$ give, for $x\in\overline\Omega$,
\begin{equation}\label{eq-w_p--up-bound}
 w_p\leq\log p+p\bigl((\frac{C_\Omega}{p})^{\frac{1}{p-1}}-1\bigr)\leq C_\Omega,
 \qquad w_p(y_p)\geq\log c+o(1).
\end{equation}
For the lower bound, write $w_p=g_p-h_p$ in $\Omega$, where
\[
 \begin{cases}
  -\Delta g_p=\sigma V_pu_p&\text{in }\Omega,\\
  g_p=0&\text{on }\partial\Omega,
 \end{cases}
 \qquad
 \begin{cases}
  \Delta h_p=0&\text{in }\Omega,\\
  h_p=-w_p&\text{on }\partial\Omega.
 \end{cases}
\]
For large $p$,
\[
 0<\sigma V_pu_p\leq C_\Omega\quad\text{in }\Omega,
 \qquad 0\leq g_p\leq C_\Omega\quad\text{in }\Omega.
\]
Since $g_p\geq0$, \eqref{eq-w_p--up-bound} gives, for some $C>0$ independent of $p$,
\[
 h_p+C\geq1\quad\text{in }\Omega.
\]
The upper bound for $g_p$ and the lower bound for $w_p(y_p)$ give
a uniform upper bound for $h_p(y_p)+C$. The Harnack inequality in $\Omega$,
applied to $h_p+C$ on $K\cup\overline{B_r(x_0)}$, gives
\begin{equation}\label{eq-w_p-lower-bound}
 h_p(x)+C\leq C_K(h_p(y_p)+C)\leq C_K,
 \qquad x\in K,
\end{equation}
It follows that $w_p(x)\geq-C_K$ in $K$. 

To pass to the limit, we write the equation as
\[
 -\Delta w_p=p\left(1+\frac{w_p-\log p}{p}\right)^p=:F_p(w_p)
 \quad\text{in }\Omega.
\]
For fixed $A>0$ and sufficiently large $p$ with $p-\log p>A$,
\[
 \sup_{|t|\leq A}\bigl(|F_p(t)|+|F_p'(t)|\bigr)\leq C_A,
 \qquad
 \|F_p-e^{(\cdot)}\|_{C^1([-A,A])}\to0.
\]
The local bounds on $w_p$ and the estimates for $F_p$ give
interior $W^{2,q}$ bounds and then $C^{2,\alpha}$ bounds for some $\alpha\in(0,1)$. Hence
\[
 {w_p\to w_\infty\quad\text{in }C^2_{\mathrm{loc}}(B_1\setminus\{0\}),\quad
 -\Delta w_\infty=e^{w_\infty}\quad\text{in }B_1\setminus\{0\}.}
\]
Finally, we identify $V_\infty$. For
a compact $K\subset B_1\setminus\{0\}$,
\[
 \begin{aligned}
 &\log V_p=\log p+(p-1)\log\left(1+\frac{w_p-\log p}{p}\right),\\
 &\|\log V_p-w_p\|_{L^\infty(K)}\to0.
 \end{aligned}
\]
Thus $V_\infty=e^{w_\infty}>0$ in $B_1\setminus\{0\}$.
\end{proof}

\begin{rmk}\label{infty-estiamtes-lm}
By Lemma~\ref{lm-leng} and \eqref{mass bound cond-1}, there exists $C_3=C_3(M)>0$
such that, for all sufficiently large $p$,
\[
 \|u_p\|_{L^\infty(B_{\frac12})}\leq C_3,\qquad
 p\int_{B_{\frac12}}|u_p|^{p+1}\,\mathrm{d}x\leq C_3.
\]
Moreover, the outer bound \eqref{non-blowup 1/2-1} gives
$\|u_p\|_{L^\infty(B_1)}\leq C$ for large $p$.
\end{rmk}

\begin{coro}\label{rmk-Vu-well-defined}
Assume $V_\infty>0$. There exists
$\alpha_j\in\mathbb R$ such that
\[
 V_pu_p\,\mathrm{d}x\rightharpoonup
 \sigma V_\infty\,\mathrm{d}x+\alpha_j\delta_0,
 \qquad |\alpha_j|\leq C_3m.
\]
Moreover, $w_\infty\in L^1_{\mathrm{loc}}(B_1)$ and
\begin{equation}\label{eq-limits-w_inf}
 -\Delta w_\infty=e^{w_\infty}+\sigma\alpha_j\delta_0.
\end{equation}
\end{coro}
\begin{proof}
Remark~\ref{infty-estiamtes-lm} and \eqref{eq-u_p-bound} give, for every
compact $K\subset B_1$,
\[
 \int_K|V_pu_p|\,\mathrm{d}x\leq C_K
 ,\qquad {\text{for large }p}.
\]
Thus a subsequence of $V_pu_p\,\mathrm{d}x$ converges locally
as signed Radon measures. By Lemma~\ref{alternative}, its limit is
$\sigma V_\infty\,\mathrm{d}x$ on $B_1\setminus\{0\}$. 
Consequently, the only possible singular contribution to the limit of 
$V_pu_p\,\mathrm{d}x$ is a Dirac mass at 0.
Since
\[|V_pu_p|\leq C_3V_p,\qquad \text{in } \,\,B_{\frac{1}{2}},\] 
it follows that
\[
 |\alpha_j|\leq C_3m.
\]

We now prove \eqref{eq-limits-w_inf}.
Fix $0<\rho<\frac{1}{2}$. Write $w_p=\psi_p+P_p$ in
$B_\rho$, where
\[
 \begin{cases}
  \Delta\psi_p=0&\text{in }B_\rho,\\
  \psi_p=w_p&\text{on }\partial B_\rho,
 \end{cases}
 \qquad
 \begin{cases}
  -\Delta P_p=\sigma V_pu_p&\text{in }B_\rho,\\
  P_p=0&\text{on }\partial B_\rho.
 \end{cases}
\]
Lemma~\ref{alternative} and the maximum principle give
$\psi_p\to\psi_\infty$ in $L^\infty(B_\rho)$. For the Dirichlet Green function $G_\rho$ and any
$1<q<2$, we have
\[
 \sup_{y\in B_\rho}\|\nabla_xG_\rho(\cdot,y)\|_{L^q(B_\rho)}
 \leq C_{\rho,q},
 \qquad \|P_p\|_{W^{1,q}(B_\rho)}\leq C_{\rho,q}.
\]
It follows that
\[
 w_p\to w_\infty\quad\text{in }L^1(B_\rho).
\]
Passing to the limit in
$-\Delta w_p=\sigma V_pu_p$ proves \eqref{eq-limits-w_inf} in $B_\rho$;
Lemma~\ref{alternative} gives the equation in $B_1\setminus\{0\}$.
\end{proof}

\begin{coro}\label{coro-int-able}
In \eqref{eq-limits-w_inf}, one has $\sigma\alpha_j<4\pi$.
Moreover,
\begin{equation}\label{eq-w-inf-asy}
 w_\infty(x)=-\frac{\sigma\alpha_j}{2\pi}\log|x|+O(1)
 \quad\text{as }x\to0.
\end{equation}
\end{coro}
\begin{proof}
Set
\[
 w(x):=-\frac1{2\pi}\int_{B_{\frac{1}{2}}}\log|x-y|\,e^{w_\infty(y)}\,\mathrm{d}y.
\]
Then $w\in L^1(B_{\frac{1}{2}})$ and $w\geq0$ in $B_{\frac{1}{2}}$.
It satisfies $-\Delta w=e^{w_\infty}$ in $B_{\frac{1}{2}}$. Equation \eqref{eq-limits-w_inf} implies
\begin{equation}\label{eq-w-inf----w}
 H:=w_\infty+\frac{\sigma\alpha_j}{2\pi}\log|x|-w,
 \qquad\text{in }\,\,B_{\frac{1}{2}},
\end{equation}
and $H$ is harmonic in $B_{\frac{1}{2}}$,
which gives $H\in C^\infty(B_{\frac{1}{2}})$ and
$\|H\|_{L^\infty(B_{\frac{1}{4}})}\leq C$. Since $w\geq0$, we have
\[
 e^{w_\infty(x)}=e^{H(x)}|x|^{-\frac{\sigma\alpha_j}{2\pi}}e^{w(x)}
 \geq c|x|^{-\frac{\sigma\alpha_j}{2\pi}}
 ,\qquad x\in B_{\frac{1}{4}}\setminus\{0\}.
\]
By the integrability of $e^{w_\infty}$, we have $\sigma\alpha_j<4\pi$.

By Brezis--Merle \cite[Corollary 1 and Remark 2]{B-M-91} and $\sigma\alpha_j<4\pi$, we deduce
\[
 \begin{aligned}
 &e^{q|w|}\in L^1(B_{\frac{1}{4}}),\qquad
 |x|^{-\frac{\sigma\alpha_j}{2\pi}}\in L^s(B_{\frac{1}{4}}),
 \end{aligned}
\]
where $1\leq q<\infty$ and $s>1$ is sufficiently close to $1$.
For $1<t<s$, H\"older's inequality gives
\[
 \|e^{w_\infty}\|_{L^t(B_{\frac{1}{4}})}
 \leq C\bigl\||x|^{-\frac{\sigma\alpha_j}{2\pi}}\bigr\|_{L^s(B_{\frac{1}{4}})}
       \|e^w\|_{L^{\frac{st}{s-t}}(B_{\frac{1}{4}})}<\infty.
\]
Standard elliptic estimates yield
\[
 w\in W^{2,t}(B_{\frac{1}{8}})\subset L^\infty(B_{\frac{1}{8}}).
\]
Finally, equation \eqref{eq-w-inf----w} proves \eqref{eq-w-inf-asy}.
\end{proof}

We next extract a regular bubble at a maximum point.
\begin{lem}\label{1st bubble}
Under \eqref{eq:single-concentration}, choose $\bar x_p$ so that
\[
 V_p(\bar x_p)=\max_{\overline{B_{\frac{1}{2}}}}V_p,
 \qquad \bar\lambda_p:=V_p(\bar x_p)^{-\frac{1}{2}}.
\]
Then $\bar x_p\to0$ and $\bar\lambda_p\to0$. For every $\delta>0$
there exists $L_1>0$ such that, for all sufficiently large $p$,
\[
 \int_{B_{e^{L_1}\bar\lambda_p}(\bar x_p)}V_p\,\mathrm{d}x
 \geq8\pi-\delta.
\]
\end{lem}
\begin{proof}
Equations \eqref{eq:single-concentration} and \eqref{eq-V_p-bound} give
$\bar x_p\to0$ and $\bar\lambda_p\to0$. Set
\[
 v_p(z):=p\left(\frac{u_p(\bar x_p+\bar\lambda_pz)}
                         {u_p(\bar x_p)}-1\right).
\]
For each fixed $R>0$ and large $p$,
$\bar x_p+\bar\lambda_pB_R\subset B_{\frac{1}{2}}$. Hence
$v_p(0)=0$, $v_p\leq0$, and $|\Delta v_p|\leq1$ on $B_R$.
The interior argument in \cite[proof of Proposition~2.2, Step~1]{demarchis-ianni-pacella-2015}
gives, after passing to a subsequence,
\[
 v_p\longrightarrow U\quad\text{in }C^1_{\mathrm{loc}}(\mathbb R^2),
 \qquad -\Delta U=e^U,\quad U(0)=\sup_{\mathbb R^2}U=0.
\]
Moreover,
\[
 \bar\lambda_p^2V_p(\bar x_p+\bar\lambda_pz)
 =\left|1+\frac{v_p(z)}p\right|^{p-1}
 \longrightarrow e^{U(z)}
 \quad\text{locally uniformly in }\mathbb R^2.
\]
The local mass bound and Fatou's lemma give
$\int_{\mathbb R^2}e^U\,\mathrm{d}z<\infty$.
By Chen--Li \cite[Theorem~1]{Chen-Li-91},
\[
 U(z)=-2\log\left(1+\frac{|z|^2}{8}\right),\qquad
 \int_{\mathbb R^2}e^U\,\mathrm{d}z=8\pi.
\]
Choose $L_1>0$ so that
$\int_{B_{e^{L_1}}}e^U\,\mathrm{d}z>8\pi-\delta/2$.
Local uniform convergence and a change of variables give the asserted lower bound.
\end{proof}

The following lemma rules out bubble towers for positive solutions.

\begin{lem}\label{no + bubble}
Under \eqref{eq:single-concentration}, suppose that, for some fixed
$\rho\in(0,1)$, the functions $u_p$ do not change sign in $B_\rho$ for all
sufficiently large $p$. Then $V_\infty\equiv0$ in $B_1\setminus\{0\}$.
\end{lem}
\begin{proof}
Assume by contradiction that $V_\infty>0$ and let $\sigma$ be
as in Lemma~\ref{alternative}. 
Since $\bar{x}_p$ is the maximum point in $B_{\frac{1}{2}}$, it follows that 
\[V_p(\bar x_p)\to+\infty,\quad\liminf_{p\to\infty}|u_p(\bar x_p)|\geq1.\]
The convergence in the proof of
Lemma~\ref{1st bubble} gives, for every fixed $R>0$,
\[
 \frac{\sigma u_p(\bar x_p+\bar\lambda_pz)}{|u_p(\bar x_p)|}\longrightarrow1
 \quad\text{uniformly on }B_R.
\]
Fix $0<\delta<1$ and choose $R>0$ by Lemma~\ref{1st bubble}. Then
\[
 \liminf_{p\to\infty}
 \int_{B_{R\bar\lambda_p}(\bar x_p)}\sigma V_pu_p\,\mathrm{d}x
 \geq(1-\delta)(8\pi-\delta).
\]
Fix $0<r<\rho$. Since $\bar x_p\to0$ and $\bar\lambda_p\to0$,
\[
 B_{R\bar\lambda_p}(\bar x_p)\subset B_r,\qquad {\text{for large }p}.
\]
Since $\sigma V_pu_p\geq0$ in $B_\rho$, the preceding lower bound and
weak convergence give
\[
 \sigma\alpha_j+\int_{B_r}V_\infty\,\mathrm{d}x
 =\lim_{p\to\infty}\int_{B_r}\sigma V_pu_p\,\mathrm{d}x
 \geq(1-\delta)(8\pi-\delta).
\]
Letting $r\to0$ and then $\delta\to0$ gives
$\sigma\alpha_j\geq8\pi$, a contradiction to Corollary~\ref{coro-int-able}.
\end{proof}

When $V_\infty>0$, Lemma~\ref{no + bubble} gives a nodal domain
of the opposite sign near the concentration point.
To estimate its energy, we recall the sharp Sobolev inequality of Ren and Wei~\cite[Lemma~2.1]{R-W-94}.

\begin{lem}\label{lm:sharp-sobolev}
For any $q\geq 2$, there exist constants $D_q>0$ such that 
\[
 \|v\|_{L^q(B_1)}\leq D_q\sqrt q\,\|\nabla v\|_{L^2(B_1)},\]
for each $v\in H^1_0(B_1)$. Moreover, $D_q\to(8\pi e)^{-\frac{1}{2}}$ as $q\to\infty$.
\end{lem}

\begin{lem}\label{lm-energy-------}
Assume $V_\infty>0$ in $B_1\setminus\{0\}$. Then
\[
 \sigma\alpha_j\leq-8\pi\sqrt e.
\]
\end{lem}
\begin{proof}
Recall $H$, $w$ and $w_\infty$ defined in Corollary \ref{coro-int-able}.
By \eqref{eq-w-inf-asy}, \eqref{eq-w-inf----w}, and $\sigma\alpha_j<4\pi$,
standard potential estimates give
\begin{equation}\label{eq-w-pot-2}
 |x|\,|\nabla w(x)|\longrightarrow0\quad\text{as }x\to0.
\end{equation}
Since $H$ is smooth across $0$,
\[
 \nabla w_\infty(x)=-\frac{\sigma\alpha_j}{2\pi}\frac{x}{|x|^2}
 +o(|x|^{-1}),\qquad
 e^{w_\infty(x)}\leq C|x|^{-\frac{\sigma\alpha_j}{2\pi}}.
\]
Fix $R>0$ small. Multiply the identity in Lemma~\ref{Pohozaev identity}
on $B_R$ by $p^2$ and pass to the limit using Lemma~\ref{alternative}
on $\partial B_R$. Since
$\sigma\alpha_j<4\pi$, the boundary integral involving $e^{w_\infty}$ tends to zero as $R\to0$. We obtain
\begin{equation}\label{eq-3-used-1111}
 \lim_{p\to\infty}\frac{2p^2}{p+1}
 \int_{B_R}|u_p|^{p+1}\,\mathrm{d}x
 =\frac{\alpha_j^2}{4\pi}+o_R(1).
\end{equation}
Indeed,
\[
 \begin{aligned}
 &R\int_{\partial B_R}(\partial_{\vec{n}} w_\infty)^2\,\mathrm{d}s
 -\frac R2\int_{\partial B_R}|\nabla w_\infty|^2\,\mathrm{d}s
 =\frac{\alpha_j^2}{4\pi}+o_R(1),\\
 &R\int_{\partial B_R}e^{w_\infty}\,\mathrm{d}s
 \leq CR^{2-\frac{\sigma\alpha_j}{2\pi}}\to0,\qquad \text{as }\,\,R\to0.
 \end{aligned}
\]

We next obtain the lower energy bound.
If $u_p$ did not change sign in a fixed neighborhood of $0$,
Lemma~\ref{no + bubble} would give $V_\infty=0$. Since $V_\infty>0$, $\sigma u_p$ is negative somewhere inside every fixed small circle for all sufficiently large $p$. Lemma~\ref{alternative} fixes the sign
on the circle itself. Thus, for each fixed small $r>0$,
\[
 \inf_{B_r}\sigma u_p<0,\qquad
 \inf_{\partial B_r}\sigma u_p>0,\qquad {\text{for large }p}.
\]
A diagonal choice of radii gives
\[
 r_p\to0,\qquad
 \inf_{B_{r_p}}\sigma u_p<0,\qquad
 \inf_{\partial B_{r_p}}\sigma u_p>0.
\]
Let $\Omega_p$ be the nodal domain containing such a negative point.
Since $\sigma u_p>0$ on $\partial B_{r_p}$, we have $\Omega_p\subset B_{r_p}$.

The zero extension $v_p:=(-\sigma u_p)\boldsymbol{1}_{\Omega_p}$
belongs to $H^1_0(B_1)$. This follows by truncating at positive levels
inside the nodal domain and then letting the levels tend to zero.
Testing the equation with $v_p$ gives
\[
 0<\int_{\Omega_p}|u_p|^{p+1}\,\mathrm{d}x
 =\int_{B_1}|\nabla v_p|^2\,\mathrm{d}x.
\]
Lemma~\ref{lm:sharp-sobolev} with $q=p+1$ gives
\[
 \int_{\Omega_p}|u_p|^{p+1}\,\mathrm{d}x
 \geq\bigl(D_{p+1}^2(p+1)\bigr)^{-\frac{p+1}{p-1}}.
\]
For fixed small $R$ and large $p$, $\Omega_p\subset B_{r_p}\subset B_R$.
The lower bound and \eqref{eq-3-used-1111} give
\[
 \begin{aligned}
 8\pi e&\leq\liminf_{p\to\infty}
               p\int_{\Omega_p}|u_p|^{p+1}\,\mathrm{d}x\\
 &\leq\lim_{p\to\infty}p\int_{B_R}|u_p|^{p+1}\,\mathrm{d}x
 =\frac{\alpha_j^2}{8\pi}+o_R(1).
 \end{aligned}
\]
Letting $R\to0$, we obtain
$|\alpha_j|\geq8\pi\sqrt e$. This, together with $\sigma\alpha_j<4\pi$, shows that $\sigma\alpha_j\leq-8\pi\sqrt e$.
\end{proof}

\begin{coro}\label{coro:global-density}
Under the assumptions of Theorem~\ref{thm-main}, one has
\[
 m_j\geq8\pi,\qquad 1\leq j\leq N,\qquad
 V_\infty\in L^1(\Omega)\cap {L^\infty_{\mathrm{loc}}(\Omega)},
 \qquad N\leq \frac{M}{8\pi}.
\]
in Corollary~\ref{cor-2-2}. Moreover,
\[
 V_p\to V_\infty\quad\text{in }C^0_{\mathrm{loc}}(\Omega\setminus\mathcal S).
\]
On $\Omega\setminus\mathcal S$, either $V_\infty\equiv0$, or
$V_\infty>0$ and $V_\infty$ is smooth. In the latter case,
\[
 V_\infty\in C^0(\Omega),\qquad
 V_\infty(x_j)=0,\quad 1\leq j\leq N.
\]
\end{coro}
\begin{proof}
The convergence and the alternative follow from Lemma~\ref{lm-1} and
the argument of Lemma~\ref{alternative}. The remaining assertions follow
from Lemmas~\ref{1st bubble} and~\ref{lm-energy-------},
\eqref{eq-w-inf-asy}, and the mass bound, after rescaling near each $x_j$.
\end{proof}

\section{Bubble Tree Construction}\label{sec-bubble-tree}
In this section, we construct the bubble tree. We use ball coverings of the
superlevel sets of the potential mass to select
bubble regions. The mass bound and the covering estimates give a uniform
bound on the number of bubbles. We then use their centers and scales to construct
a finite tree.

By Corollary~\ref{coro:global-density}, we may assume
\begin{equation}\label{eq-tree-local-measure}
 V_p\,\mathrm{d}x\rightharpoonup V_\infty\,\mathrm{d}x+m\delta_0,
\end{equation}
where $m\geq8\pi$, $V_\infty\in C^0(B_1(0))$ and
$V_p\to V_\infty$ in $C_{\mathrm{loc}}(B_1(0)\setminus\{0\})$. Moreover,
\[
 \int_{B_1(0)}V_p\,\mathrm{d}x\leq M.
\]
For positive sequences, we write $A_p\sim B_p$ if
\[
 cB_p\leq A_p\leq CB_p,\qquad p\geq p_1,
\]
for some constants $0<c\leq C<+\infty$ independent of $p$.

\subsection{\texorpdfstring{\for{toc}{Construction of the Tree}\except{toc}{Construction of the Tree}}{Construction of the Tree}}
Fix $\gamma>0$ sufficiently small (to be determined in section \ref{sec-no-neck}). Recall
$C_1\geq1$ defined in Lemma \ref{lm-1}, and we assume that
$\gamma\leq\varepsilon^*$. Since $V_\infty\in C^0(B_1(0))$, we also assume 
\[\|V_\infty\|_{L^\infty(B_1(0))}\leq D.\]
Therefore,
we can choose $p_0>3$ so that,
for all $p\geq p_0$,
\begin{equation}\label{V-p-bound-qq}
    V_p\leq D+1\quad\text{ in }B_1(0)\setminus B_{\delta}(0),
\end{equation}
for any fixed $0<\delta<\frac12$.
Let $0<\rho<1$ be a parameter to be chosen in Remark \ref{choose-rho}.
Choose a fixed $s_*>0$ such that
\begin{equation}\label{eq-tree-initial-scale}
 s_*<\frac{1}{100},\qquad
 s_*^2(D+1)<\frac{\gamma}{4}.
\end{equation}
This, together with \eqref{V-p-bound-qq}, shows that 
\begin{equation}\label{eq-level-bound}
    s_*^2\sup_{B_1(0)\setminus B_\delta(0)}V_p
 \leq s_*^2(D+1)
 <\frac{\gamma}{4}.
\end{equation}
for every fixed $0<\delta<\frac12$ (independent of $p$) and sufficiently large $p$.

For any positive integer $m$, let us define the scaling parameter
\[
 s_m:=s_*\rho^m
\]
and the super-level set
\[\mathcal A_m:=\{x\in B_1(0):s_m^2V_p(x)>\gamma\}.\]
By \eqref{eq-level-bound}, we obtain
\[\mathcal A_m\subset\mathcal A_0\subset B_\delta(0).\]
In particular, all the balls used below satisfy that for large $p$ 
\[\overline{B_{2s_m}(x_{m,j})}\subset B_{\delta+3s_*}(0)\subset B_1(0).\]
\begin{rmk}
    For each fixed $p\geq p_0$, $\|V_p\|_{L^\infty(B_1(0))}<+\infty$; hence
$\mathcal A_m=\emptyset$ when $s_m^2\|V_p\|_{L^\infty(B_1(0))}\leq\gamma$.
Thus the last nonempty level $m_0=m_0(p,\rho)$ is finite;
$\mathcal A_0$ is nonempty by \eqref{eq-tree-local-measure}.
\end{rmk}
For each nonempty $\mathcal A_m$, we can choose a maximal $s_m$-separated net
$\{x_{m,j}\}_{j=1}^{N_m}\subset\mathcal A_m$ such that
\begin{equation}\label{eq-separated-subset-m}
 B_{\frac{s_m}{2}}(x_{m,i})\cap B_{\frac{s_m}{2}}(x_{m,j})=\emptyset,\quad i\neq j,
 \qquad
 \mathcal A_m\subset\bigcup_{j=1}^{N_m}B_{s_m}(x_{m,j}).
\end{equation}
For each fixed $p$, define the rescaled potential mass and centers by
\[
 V_m(z):=\left(\frac{s_m}{\rho}\right)^2
       V_p\left(\frac{s_m}{\rho}z\right),\qquad
 z_{m,j}:=\frac{\rho}{s_m}x_{m,j},
 \qquad z\in B_{\frac{\rho}{s_m}}(0).
\]
Then, \eqref{separated-net} gives
\begin{equation}\label{separated-net}
 B_{\frac{\rho}{2}}(z_{m,i})\cap B_{\frac{\rho}{2}}(z_{m,j})=\emptyset
       ,\quad i\neq j,
\end{equation}
and
\begin{equation}\label{separated-net-cover}
 \{z_{m,j}\}_{j=1}^{N_m}
 \subset\{z\in B_{\frac{\rho}{s_m}}(0):V_m(z)>\gamma\rho^{-2}\}
 \subset\bigcup_{j=1}^{N_m}B_\rho(z_{m,j}).
\end{equation}
The scaling invariance gives
\[
 \int_{B_{\frac{\rho}{2}}(z_{m,j})}V_m(z)\,\mathrm{d}z
       =\int_{B_{\frac{s_m}{2}}(x_{m,j})}V_p(x)\,\mathrm{d}x.
\]

\begin{lem}\label{covering number uni-bound}
For every $0<\rho<1$ and $0\leq m\leq m_0$, $N_m\leq C_4$,
where 
\[C_4:=\max\left\{1,\frac{4C_1M}{\gamma}\right\}.\]
\end{lem}
\begin{proof}
For each $1\leq j\leq N_m$, we first show that
\begin{equation}\label{inver-ep-reg}
    {\int_{B_{\frac{s_m}{2}}(x_{m,j})}V_p\,\mathrm{d}x
 \geq\frac{\gamma}{4C_1}.}
\end{equation}
If this integral is greater than $\varepsilon^*$, then by
$\gamma\leq\varepsilon^*$ and $C_1\geq1$, we have
\[
 {\int_{B_{\frac{s_m}{2}}(x_{m,j})}V_p\,\mathrm{d}x
 >\varepsilon^*\geq\frac{\gamma}{4C_1}.}
\]
Otherwise, $x_{m,j}\in\mathcal A_m$ and Lemma~\ref{lm-1} give
\[
 {\gamma<s_m^2V_p(x_{m,j})
 \leq4C_1\int_{B_{\frac{s_m}{2}}(x_{m,j})}V_p\,\mathrm{d}x.}
\]
The balls $B_{\frac{s_m}{2}}(x_{m,j})$ are disjoint by
\eqref{eq-separated-subset-m} and contained in $B_1(0)$. Summing \eqref{inver-ep-reg} yields
\[
 {N_m\frac{\gamma}{4C_1}
 \leq\sum_{j=1}^{N_m}\int_{B_{\frac{s_m}{2}}(x_{m,j})}V_p\,\mathrm{d}x
 \leq\int_{B_1(0)}V_p\,\mathrm{d}x\leq M.}
\]
The definition of $C_4$ gives $N_m\leq C_4$.

\end{proof}

\begin{rmk}\label{choose-rho}
The bound $C_4$ in Lemma~\ref{covering number uni-bound} is independent
of $\rho$. For the rest of this section, we fix
\begin{equation}\label{eq-def-rho}
 {\rho:=\frac{1}{200C_4}.}
\end{equation}
\end{rmk}

\begin{lem}\label{lm-no-in}
For each $0\leq m\leq m_0-1$ and $1\leq j\leq N_m$, there exists
$\tau_{m,j}\in[\frac{5}{4},\sqrt2]$ such that, for every center $x_{m+1,j'}$,
\begin{equation}\label{eq-no-son ball in ann}
 B_{2s_{m+1}}(x_{m+1,j'})\cap
 \left(B_{\tau_{m,j}s_m}(x_{m,j})
       \setminus B_{(\tau_{m,j}-2\rho)s_m}(x_{m,j})\right)=\emptyset.
\end{equation}
\end{lem}
\begin{proof}
Write
$d_{j'}:=\frac{|x_{m+1,j'}-x_{m,j}|}{s_m}$. It suffices to choose
\[
 \tau_{m,j}\in[\frac{5}{4},\sqrt2]\setminus
       \bigcup_{j'=1}^{N_{m+1}}[d_{j'}-2\rho,d_{j'}+4\rho].
\]
The excluded intervals have total length at most
$6C_4\rho=\frac{3}{100}<\sqrt2-\frac{5}{4}$, so an admissible
$\tau_{m,j}$ exists.
\end{proof}

Set
\begin{equation}\label{eq-labe-D-Om}
     {D_{m,j}}:=B_{\tau_{m,j}s_m}(x_{m,j}),\qquad
 \mathcal U_m:=\bigcup_{j=1}^{N_m}{D_{m,j}},\qquad
 \Omega_{m,j}:=\overline{D_{m,j}}\setminus\mathcal U_{m+1},
\end{equation}
with the convention $\mathcal U_{m_0+1}=\emptyset$.
\begin{lem}
    For every $j'$ at level $m+1$, there exists $x_{m,j}$ such that
    \begin{equation}\label{eq-tree-shrunken-containment}
 B_{2s_{m+1}}(x_{m+1,j'})
 \subset B_{(\tau_{m,j}-2\rho)s_m}(x_{m,j}).
\end{equation}
As a consquence, $\mathcal U_{m+1}\subset\mathcal U_m$.
\end{lem}
\begin{proof}
    By $x_{m+1,j'}\in\mathcal A_{m+1}\subset\mathcal A_m$ and \eqref{eq-separated-subset-m},
there exists $x_{m,j}$ such that
\[x_{m+1,j'}\in B_{s_m}(x_{m,j}),\]
which implies that for $y\in B_{2s_{m+1}}(x_{m+1,j'})$,
\begin{equation}\label{dist-y-x-mj}
    |y-x_{m,j}|\leq |y-x_{m+1,j'}|+|x_{m+1,j'}-x_{m,j}|<s_m+2s_{m+1}=(1+2\rho)s_m.
\end{equation}
By Lemma \ref{lm-no-in}, there exists
$\tau_{m,j}\in[\frac{5}{4},\sqrt2]$ such that
\[B_{2s_{m+1}}(x_{m+1,j'})\cap
 \left(B_{\tau_{m,j}s_m}(x_{m,j})
       \setminus B_{(\tau_{m,j}-2\rho)s_m}(x_{m,j})\right)=\emptyset.\]
This, together with \eqref{dist-y-x-mj} and $\rho\leq1/200$, implies that
\[
 |y-x_{m,j}|<(1+2\rho)s_m
 <(\tau_{m,j}-2\rho)s_m,
\]
for $y\in B_{2s_{m+1}}(x_{m+1,j'})$. Thus, 
\[B_{2s_{m+1}}(x_{m+1,j'})
 \subset B_{(\tau_{m,j}-2\rho)s_m}(x_{m,j}).\]
 Since
$\tau_{m+1,j'}\leq\sqrt2<2$, it also gives
$\mathcal U_{m+1}\subset\mathcal U_m$.
\end{proof}

We use the maximum of $s_m^2V_p$ on $\Omega_{m,j}$ to
distinguish between bubble regions and neck regions.

\begin{defi}
For each $\Omega_{m,j}$, set
\[
 V_{m,j}(\mathrm{check}):=s_m^2\max_{\Omega_{m,j}}V_p.
\]
We call $\Omega_{m,j}$ a neck region if $V_{m,j}(\mathrm{check})<\gamma$, and
a bubble region if $V_{m,j}(\mathrm{check})\geq\gamma$. Write
\[
 \mathcal G_p:=\{\Omega_{m,j}:V_{m,j}(\mathrm{check})\geq\gamma\}.
\]
\end{defi}

\begin{prop}\label{bubble stop lem}
There exists a constant $C_{\mathrm{tree}}=C_{\mathrm{tree}}(\gamma,M,\varepsilon^*)$ such that
$\#\mathcal G_p\leq C_{\mathrm{tree}}$ for all large $p$.
\end{prop}
\begin{proof}
For each bubble region $\Omega_{m,j}$, choose $y_{m,j}\in\Omega_{m,j}$ such that
$s_m^2V_p(y_{m,j})\geq\gamma$. The same argument as in the proof of
Lemma~\ref{covering number uni-bound}, applied to $B_{\rho^2s_m}(y_{m,j})$,
gives
\begin{equation}\label{eq-ep-reg-1--1}
 \int_{B_{\rho^2s_m}(y_{m,j})}V_p\,\mathrm{d}x
       \geq\frac{\gamma\rho^4}{C_1}.
\end{equation}

{\bf Claim 1.}\quad For any positive integer $m_1,m_2$ satisfying $m_1+2\leq m_2$, 
\[B_{\rho^2s_{m_1}}(y_{m_1,j})\cap B_{\rho^2s_{m_2}}(y_{m_2,j'})=\emptyset.\]
To control overlap between levels, we define
\[\mathcal U_{m,\pm}:=\bigcup_{j=1}^{N_m}B_{(\tau_{m,j}\pm\rho)s_m}(x_{m,j}).\]
Let $x\in B_{\rho^2s_m}(y_{m,j})$.
Since $y_{m,j}\in\Omega_{m,j}$, (3.11) gives
\[y_{m,j}\in D_{m,j}\quad\text{and}\quad y_{m,j}\notin D_{m+1,j'}\] for every
$1\leq j'\leq N_{m+1}$.
Hence,
\[
\begin{aligned}
|x-x_{m,j}|
&\leq |x-y_{m,j}|+|y_{m,j}-x_{m,j}|\\
&<(\tau_{m,j}+\rho^2)s_m
<(\tau_{m,j}+\rho)s_m.
\end{aligned}
\]
Moreover, using $s_{m+1}=\rho s_m$, we obtain
\[
\begin{aligned}
|x-x_{m+1,j'}|
&\geq |y_{m,j}-x_{m+1,j'}|-|x-y_{m,j}|\\
&>\tau_{m+1,j'}s_{m+1}-\rho^2s_m\\
&=(\tau_{m+1,j'}-\rho)s_{m+1}
\end{aligned}
\]
for every $1\leq j'\leq N_{m+1}$.
Therefore,
\[
B_{\rho^2s_m}(y_{m,j})
\subset \mathcal U_{m,+}\setminus\mathcal U_{m+1,-}.
\]
The containment \eqref{eq-tree-shrunken-containment} also gives
$\mathcal U_{m+1,+}\subset\mathcal U_{m,-}$. 
Consequently, 
\[B_{\rho^2s_{m_1}}(y_{m_1,j})\subset \mathcal U_{m_1,+}\setminus\mathcal U_{m_1+1,-}\]
and
\[B_{\rho^2s_{m_2}}(y_{m_2,j})\subset \mathcal U_{m_2,+}\subset\mathcal U_{m_2-1,-}\subset\mathcal U_{m_1+1,-}.\]
This gives $B_{\rho^2s_{m_1}}(y_{m_1,j})\cap B_{\rho^2s_{m_2}}(y_{m_2,j})=\emptyset$.

{\bf Claim 2.}\quad For any positive integer $m$,
\[\#\{(m,j):\ \Omega_{m,j}\in\mathcal G_p,\ 
                 x\in B_{\rho^2s_m}(y_{m,j})\}\leq 32.\]
If $x\in B_{\rho^2s_m}(y_{m,j})$, then
\[
 B_{\frac{s_m}{2}}(x_{m,j})\subset B_{2s_m}(x).
\]
Hence,
for fixed $m$,
\[\bigcup_{\Omega_{m,j}\in\mathcal G_p,\ 
                 x\in B_{\rho^2s_m}(y_{m,j})}B_{\frac{s_m}{2}}(x_{m,j})\subset B_{2s_m}(x)\]
By \eqref{eq-separated-subset-m}, the balls $B_{\frac{s_m}{2}}(x_{m,j})$
are pairwise disjoint. It follows that
\[\#\{j: \Omega_{m,j}\in\mathcal G_p,\ 
                 x\in B_{\rho^2s_m}(y_{m,j})\}\leq \frac{\pi(2s_m)^2}{\pi(\frac{s_m}{2})^2}=16\]
By Claim 1, each $x$ belongs to at most $32$ of these balls. Hence
\[
 \#\mathcal G_p\,\frac{\gamma\rho^4}{C_1}
 \leq\sum_{\Omega_{m,j}\in\mathcal G_p}
       \int_{B_{\rho^2s_m}(y_{m,j})}V_p\,\mathrm{d}x
 \leq32\int_{B_1(0)}V_p\,\mathrm{d}x\leq32M.
\]
We may take $C_{\mathrm{tree}}:=\frac{32MC_1}{\gamma\rho^4}$.
\end{proof}

Proposition \ref{bubble stop lem} bounds the number of bubble regions uniformly.
We may assume that $\#\mathcal G_p=J$ is fixed. Label its regions by $i=1,\ldots,J$, and write
\begin{equation}\label{def-a-q}
    \Omega_i:=\Omega_{m_i(p),j_i(p)},\quad q_i:=s_{m_i(p)},\quad\text{and}\quad
a_i:=x_{m_i(p),j_i(p)}.
\end{equation}

\begin{lem}\label{lem-bubble-centers-scales}
For each $i=1,\ldots,J$, we have $a_i\to0$ and $q_i\to0$.
\end{lem}
\begin{proof}
Since $a_i\in\mathcal A_0\subset B_\delta(0)$ for every fixed
$\delta>0$ and large $p$, we have $a_i\to0$. Assume by contradiction that $q_i\not\to0$.
Then $m_i=m$ for some fixed $m$. For large $p$,
\[
 N_m=N_{m+1}=1,\qquad
 \Omega_{m,1}\subset\overline{B_{2s_m}(0)}\setminus B_{s_{m+1}}(0)
       \subset B_1(0)\setminus\{0\}.
\]
However, \eqref{V-p-bound-qq} and \eqref{eq-tree-initial-scale} imply
\[
 V_{m,1}(\mathrm{check})
 \leq s_m^2D+o(1)<\gamma,
\]
contradicting wiht $V_{m,1}(\mathrm{check})\geq \gamma$.
\end{proof}

Since there are finitely many labels, we may assume that all ratios
$\frac{q_i}{q_j}$ and $\frac{|a_i-a_j|}{q_i+q_j}$ have limits in $[0,+\infty]$.
\begin{defi}\label{defi-3-5}
Two bubble regions $\Omega_i$ and $\Omega_j$ are equivalent if
\[
 q_i\sim q_j,\qquad
 \frac{|a_i-a_j|}{q_i+q_j}=O(1).
\]
\end{defi}
The definition and the triangle inequality show that this is an equivalence relation. Choose one representative of each equivalence class,
let $\mathcal I\subset\{1,\ldots,J\}$ be the set of their indices, and write
\begin{equation}\label{label}
    \mathcal G_{\mathrm{rep}}:=\{\Omega_i:i\in\mathcal I\},\qquad
 \mathcal E_i:=\{j:\Omega_j\text{ is equivalent to }\Omega_i\}
       ,\quad i\in\mathcal I.
\end{equation}
Consequently, 
\[\mathcal{G}_p=\bigcup_{i\in\mathcal{I}}\{\Omega_j:j\in\mathcal{E}_i\}.\]

\begin{defi}
Two distinct representatives $\Omega_i,\Omega_j$ form a bubble tower if
\[
 \frac{q_i}{q_j}\to0\ \text{or}\ +\infty,\qquad
 \frac{|a_i-a_j|}{q_i+q_j}=O(1).
\]
They form a bubble cluster if
\[
 \frac{|a_i-a_j|}{q_i+q_j}\to+\infty.
\]
\end{defi}
\begin{defi}
For a tower, we write $i\prec j$ (or $\Omega_i\prec\Omega_j$) if
\begin{equation}\label{eq-tree-order}
 \frac{q_j}{q_i}\to0,\qquad |a_j-a_i|=O(q_i).
\end{equation}
\end{defi}
The relation $\prec$ is a strict partial order on $\mathcal I$. Transitivity follows from the triangle inequality. For two representatives
$i,j$ satisfying $i\prec k$ and $j\prec k$,
\[
 |a_i-a_j|\leq|a_i-a_k|+|a_j-a_k|=O(q_i+q_j).
\]
If $q_i\sim q_j$, then $i,j$ would be equivalent. Thus, for distinct $i,j$ with $i\prec k$ and $j\prec k$,
either $i\prec j$ or $j\prec i$.

\begin{defi}
For a nonempty set $S\subset\mathcal I$, define its lowest-level
representatives by
\[
 \mathcal L(S):=\{i\in S:\nexists j\in S\text{ with }j\prec i\}.
\]
\end{defi}
\begin{defi}
For $i\in\mathcal I$, define its strict descendants by
\[
 \operatorname{Desc}(i):=\{j\in\mathcal I:i\prec j\}.
\]
\end{defi}
\begin{rmk}\label{rmk-tree-desc-decomp}
For the corresponding sets of bubble regions, we write
\[
 \begin{aligned}
 &\mathcal L(\{\Omega_i:i\in S\}):=\{\Omega_i:i\in\mathcal L(S)\},\\
 &\operatorname{Desc}(\Omega_i):=\{\Omega_j:j\in\operatorname{Desc}(i)\}.
 \end{aligned}
\]
By the preceding argument,
\[
 \mathcal I=\bigsqcup_{i\in\mathcal L(\mathcal I)}
                         (\{i\}\cup\operatorname{Desc}(i)).
\]
If $\operatorname{Desc}(i)\neq\emptyset$, we obtain
\[
 \operatorname{Desc}(i)=\bigsqcup_{j\in\mathcal L(\operatorname{Desc}(i))}
                         (\{j\}\cup\operatorname{Desc}(j)).
\]
\end{rmk}

We begin with the root and its associated set
\[
 {o=\kappa_0=(),\qquad S_o:=\mathcal L(\mathcal I).}
\]
Suppose that a sequence $\nu=\kappa_h=(i_1,\ldots,i_h)$ has been constructed,
with an associated nonempty set $S_\nu\subset\mathcal I$ such that $i\nprec j$
and $j\nprec i$ for distinct $i,j\in S_\nu$. For $1\leq j\leq h$, $i_j$ is the number
of the group chosen at step $j$. We choose the center $x_\nu$ and the scale $r_\nu$,
and divide the indices into groups as follows.

\textbf{Case A.}\quad If $S_\nu=\{i\}$, set
\[
 x_\nu:=a_i,\qquad r_\nu:=q_i.
\]
If $\operatorname{Desc}(i)=\emptyset$, then there are no groups.

\textbf{Case B.}\quad If $\#S_\nu\geq2$, choose any element $i_\nu\in S_\nu$, and set
\begin{equation}\label{def-r-nu}
    x_\nu:=a_{i_\nu},\qquad
 r_\nu:=10\operatorname{diam}\{a_i:i\in S_\nu\}.
\end{equation}
We divide
\[
\begin{cases}
    \mathcal L(\operatorname{Desc}(i)), & \text{in Case A},\\
    S_\nu, & \text{in Case B},
\end{cases}
\]
into several groups as follows:

By \eqref{eq-tree-order} in Case A and \eqref{def-r-nu} in Case B, we obtain 
\[\frac{|a_j-x_\nu|}{r_\nu}=O(1),\]
where 
\[j\in\begin{cases}
    \mathcal L(\operatorname{Desc}(i))\quad \text{ in Case A},\\
    S_\nu\quad \text{ in Case B}. 
\end{cases}\]

Let $\bar N_{\kappa_h}$ be the number of groups, and number them by
$i_{h+1}=1,\ldots,\bar N_{\kappa_h}$.
For each group, form the sequence $\kappa_{h+1}:=(i_1,\ldots,i_h,i_{h+1})$
and let $S_{\kappa_{h+1}}$ be that group.

In Case A with $\operatorname{Desc}(i)=\emptyset$,
we denote $\bar N_{\kappa_h}=0$. 
Otherwise, we divide
$\mathcal L(\operatorname{Desc}(i))$ in Case A or $S_\nu$ in Case B into several groups such that
\[\mathcal L(\operatorname{Desc}(i))=\bigsqcup_{i_{h+1}=1}^{\bar N_{\kappa_h}} S_{\kappa_{h+1}}\quad\text{ or }\quad S_\nu=\bigsqcup_{i_{h+1}=1}^{\bar N_{\kappa_h}} S_{\kappa_{h+1}},\]
where the group indices $\mu,\widetilde\mu$ satisfy
\[
 \begin{cases}
 \frac{|a_j-a_k|}{r_\nu}\to0,&j,k\in S_\mu,\\
 \frac{|a_j-a_k|}{r_\nu}\to d_{jk}>0,&j\in S_\mu,\ k\in S_{\widetilde\mu},\quad
                                      \mu\neq\widetilde\mu.
 \end{cases}
\]

\begin{treenodedef}[Tree nodes]\label{def-tree-nodes}
\begin{samepage}
Following the construction above, define the levels by
\[
 \mathcal T_0:=\{o\},\qquad
 \mathcal T_{h+1}:=\bigcup_{\nu\in\mathcal T_h}
    \{(\nu,\ell):1\leq\ell\leq\bar N_\nu\},\qquad h\geq0.
\]
Define the set of tree nodes by
\[
 \mathcal T:=\bigcup_{h\geq0}\mathcal T_h.
\]
\end{samepage}
Here $(\nu,\ell):=(i_1,\ldots,i_h,\ell)$ for $\nu=(i_1,\ldots,i_h)$,
and $S_{(\nu,\ell)}$ is the $\ell$th group associated with $\nu$.
For $\nu=\kappa_h\in\mathcal T$, write
\[
 \mathcal G_{\kappa_h}:=\{\Omega_i:i\in S_\nu\},\qquad
 \operatorname{Child}(\nu)
   :=\{(\nu,\ell):1\leq\ell\leq\bar N_\nu\}.
\]
For each $\mu\in\operatorname{Child}(\nu)$, put $\pi(\mu):=\nu$. A node is a leaf if it has no children.
We call $\nu$ a representative node if $S_\nu=\{i\}$ and a branching node if
$\#S_\nu\geq2$. At a representative node, write
\[
 \mathcal G_{\kappa_h}=\{\Omega_{\kappa_h}\},\qquad
 \Omega_{\kappa_h}:=\Omega_i
  =\overline{B_{\tau_{m_i,j_i}q_i}(a_i)}\setminus\mathcal U_{m_i+1}.
\]
\end{treenodedef}

\begin{rmk}
At a representative node $S_\nu=\{i\}$ with
$\operatorname{Desc}(i)\ne\emptyset$, the grouping rule gives
\[
 \mathcal L(\operatorname{Desc}(i))
 =\bigsqcup_{\mu\in\operatorname{Child}(\nu)}S_\mu.
\]
If $\operatorname{Desc}(i)=\emptyset$, then $\nu$ has no children.
At a branching node, the grouping rule gives
\begin{equation}\label{def-seve-groups}
 S_\nu=\bigsqcup_{\mu\in\operatorname{Child}(\nu)}S_\mu.
\end{equation}
\end{rmk}

At a branching node $\nu$, \eqref{def-r-nu} gives
\[
 \max_{j,k\in S_\nu}\lim_{p\to\infty}
 \frac{|a_j-a_k|}{r_\nu}=\frac1{10}.
\]
Thus the grouping rule gives $\#\operatorname{Child}(\nu)\geq2$.

For each constructed node $\nu$, define
\[
 H_\nu:=
 \bigsqcup_{i\in S_\nu}
 \bigsqcup_{j\in\{i\}\cup\operatorname{Desc}(i)}
 \mathcal E_j.
\]
For any $i,k\in S_\nu$ and $i\neq k$, we have $i\nprec k$ and $k\nprec i$, which implies that
\[
 \bigl(\{i\}\cup\operatorname{Desc}(i)\bigr)
 \cap
 \bigl(\{k\}\cup\operatorname{Desc}(k)\bigr)
 =\emptyset.
\]
Moreover, the equivalence classes satisfy
\[
 \mathcal E_j\cap\mathcal E_k=\emptyset,
\]
for $j,k\in\mathcal I$ and $j\ne k$, where $\mathcal I$ defined in \eqref{label} is the index set of $\mathcal{G}_{\operatorname{rep}}$.

\begin{rmk}
Since $\mathcal E_j\cap\mathcal I=\{j\}$, we have
\[
 H_\nu\cap\mathcal I
 =\bigsqcup_{i\in S_\nu}
       \bigl(\{i\}\cup\operatorname{Desc}(i)\bigr).
\]
At the root, $S_o=\mathcal L(\mathcal I)$, so
Remark~\ref{rmk-tree-desc-decomp} gives
\[
 H_o=\bigsqcup_{j\in\mathcal I}\mathcal E_j=\{1,\ldots,J\}.
\]
\end{rmk}

\begin{rmk}\label{h-divide}
The grouping rule and the decomposition of descendants in
Remark~\ref{rmk-tree-desc-decomp} give
\[
 H_\nu=
 \begin{cases}
 \displaystyle
 \mathcal E_i\sqcup
 \bigsqcup_{\mu\in\operatorname{Child}(\nu)}H_\mu,
 & S_\nu=\{i\},\\[2mm]
 \displaystyle
 \bigsqcup_{\mu\in\operatorname{Child}(\nu)}H_\mu,
 & \#S_\nu\geq2.
 \end{cases}
\]
\end{rmk}

\begin{coro}\label{eq-tree-number}
Each $i\in\mathcal I$ corresponds to a unique representative node,
and every leaf is a representative node. The tree $\mathcal T$ is
finite and satisfies
\[
 \#\mathcal T\leq 2\#\mathcal I-1
 \leq 2J-1\leq 2C_{\mathrm{tree}}-1.
\]
For every $\kappa_h\in\mathcal T_h$,
\[
 h\leq\#\mathcal T-1\leq 2C_{\mathrm{tree}}-2.
\]
\end{coro}

\begin{proof}
Since every branching node
has at least two children, Remark~\ref{h-divide} gives
\[
 1\leq \#S_\mu
 \leq \#(H_\mu\cap\mathcal I)
 \leq \#(H_\nu\cap\mathcal I)-1,
 \qquad \mu\in\operatorname{Child}(\nu).
\]
By $H_o\cap\mathcal I=\mathcal I$, we obtain
\[
 1\leq\#(H_\nu\cap\mathcal I)\leq\#\mathcal I-h,
 \qquad \nu\in\mathcal T_h.
\]
Thus,
 $\mathcal T_h=\emptyset$ for $h\geq\#\mathcal I$ and $\#\operatorname{Child}(\nu)\leq\#\mathcal I$.
Hence $\mathcal T$ is finite, and the final subsequence preserves
all the groups and limiting vectors.

Iterating Remark~\ref{h-divide} gives
\[
 H_\nu=
 \bigsqcup_{\substack{\mu\text{ in the subtree rooted at }\nu\\
                      \#S_\mu=1}}
 \ \bigsqcup_{i\in S_\mu}\mathcal E_i.
\]
At $\nu=o$, this is a partition of $\{1,\ldots,J\}$. Hence
\[
 \#\{\mu\in\mathcal T:S_\mu=\{i\}\}=1,
 \qquad i\in\mathcal I.
\]
Also, $\operatorname{Child}(\nu)=\emptyset$ implies $\#S_\nu=1$.

Let $b$ be the number of branching nodes. Counting edges gives
\[
 2b\leq \sum_{\nu\in\mathcal T}\#\operatorname{Child}(\nu)
      =\#\mathcal T-1=\#\mathcal I+b-1.
\]
Therefore, we have
\[
 \#\mathcal T=\#\mathcal I+b
 \leq 2\#\mathcal I-1\leq 2J-1\leq 2C_{\mathrm{tree}}-1,
\]
which implies that $h\leq\#\mathcal T-1$.
\end{proof}
\begin{lem}\label{scale-inf}
For any $\nu\in\mathcal{T}$, $r_{\nu}\to 0$ and $x_{\nu}\to 0$. For each child $\mu$ of $\nu$,
\begin{equation}\label{eq-tree-child-separation}
 \frac{r_\mu}{r_\nu}\to0,\qquad
 \frac{x_\mu-x_\nu}{r_\nu}\to z_{\nu,\mu},
\end{equation}
Distinct child groups $S_\mu$ give distinct limits $z_{\nu,\mu}$.
There exist constants $C_{lar}\geq1$ and $C_{sma}>0$, depending on
the selected finite tree, such that, for all sufficiently large $p$,
\begin{equation}\label{rmk-bound-use-1}
\begin{aligned}
 &q_i+|a_i-x_\nu|\leq C_{lar}r_\nu,\qquad i\in H_\nu,\\
 &\max\{q_i,|a_i-x_\nu|\}\geq C_{sma}r_{\pi(\nu)},\qquad i\notin H_\nu,
\end{aligned}
\end{equation}
where $a_i$ and $q_i$ is defined in \eqref{def-a-q}.
\end{lem}
\begin{proof}
By Lemma~\ref{lem-bubble-centers-scales}, we have
\[
 a_i\to0,\quad q_i\to0,
\]
which implies $x_\nu\to0,r_\nu\to0$.
Fix $\mu\in\operatorname{Child}(\nu)$. For $j\in S_\mu$,
\[
 0\leq\frac{q_j}{r_\nu}\leq
 \begin{cases}
 \dfrac{q_j}{q_i}, & S_\nu=\{i\},\\[2mm]
 \dfrac{q_j+q_k}{10|a_j-a_k|},
   & \#S_\nu\geq2,\quad k\in S_\nu\setminus\{j\},
 \end{cases}
 \qquad\longrightarrow 0.
\]
Indeed, we have used that $i\prec j$ in the first case and the cluster
condition in the second  case. By the grouping rule, we obtain
\[
 \frac{\operatorname{diam}\{a_j:j\in S_\mu\}}{r_\nu}\to0,
 \qquad
 \frac{r_\mu}{r_\nu}=
 \begin{cases}
 \dfrac{q_j}{r_\nu}, & S_\mu=\{j\},\\[2mm]
 \dfrac{10\operatorname{diam}\{a_j:j\in S_\mu\}}{r_\nu},
   & \#S_\mu\geq2
 \end{cases}
 \to0.
\]
The chosen subsequence gives the limits $z_{\nu,\mu}$. For
$x_\mu=a_j$ and $x_{\widetilde\mu}=a_k$ in distinct child groups,
\[
 |z_{\nu,\mu}-z_{\nu,\widetilde\mu}|
 =\lim_{p\to\infty}\frac{|a_j-a_k|}{r_\nu}>0.
\]

For $i\in H_\nu$, let $\nu=\nu_0,\ldots,\nu_k$ be the path to the
representative node of $\Omega_i$. By Corollary~\ref{eq-tree-number}
and \eqref{eq-tree-child-separation}, for all sufficiently large $p$, we obtain
\[
 k+1\leq\#\mathcal T\leq2C_{\mathrm{tree}}-1,\qquad
 r_{\nu_j}\leq r_\nu\quad (0\leq j\leq k).
\]
This, together with equivalence and \eqref{eq-tree-child-separation}, shows that
\[
\begin{aligned}
 q_i+|a_i-x_\nu|
 &\leq q_i+|a_i-x_{\nu_k}|
       +\sum_{j=0}^{k-1}|x_{\nu_{j+1}}-x_{\nu_j}|\\
 &\leq C\sum_{j=0}^{k}r_{\nu_j}
 \leq C(k+1)r_\nu\leq C'r_\nu.
\end{aligned}
\]

Fix $i\notin H_\nu$ and let $\xi$ be the representative node of the
equivalence class containing $\Omega_i$. By the decomposition of $H_\nu$
in the proof of Corollary~\ref{eq-tree-number}, $\xi$ lies outside the
subtree rooted at $\nu$. Hence their last common ancestor $\eta$ is a
strict ancestor of $\nu$, and $r_\eta\geq r_{\pi(\nu)}$ for large $p$
by \eqref{eq-tree-child-separation}.

If $\xi=\eta$, equivalence gives $q_i\sim r_\eta$. Otherwise, let $\chi$
and $\psi$ be the distinct children of $\eta$ leading to $\xi$ and $\nu$,
respectively. Then $i\in H_\chi$ and $x_\nu=a_j$ for some
$j\in S_\nu\subset H_\psi$. The upper bound gives
$|a_i-x_\chi|+|x_\nu-x_\psi|=O(r_\chi+r_\psi)=o(r_\eta)$.
Hence \eqref{eq-tree-child-separation} yields
\[
 \frac{a_i-x_\nu}{r_\eta}
 =\frac{x_\chi-x_\eta}{r_\eta}-\frac{x_\psi-x_\eta}{r_\eta}+o(1)
 \longrightarrow z_{\eta,\chi}-z_{\eta,\psi}\neq0.
\]
In either case, $\max\{q_i,|a_i-x_\nu|\}\geq c r_\eta\geq c r_{\pi(\nu)}$.

The constants can be chosen uniformly over the finite sets of
nodes and labels.
\end{proof}

\begin{coro}\label{tree-leaf}
The subtree rooted at any node $\nu$ contains a leaf $\ell$. For large $p$,
\begin{equation}\label{eq-tree-leaf-geometry}
 r_\ell\leq r_\nu,\qquad |x_\ell-x_\nu|\leq C_{lar}r_\nu,
 \qquad r_\ell^2V_p(x_\ell)>\gamma.
\end{equation}
If $\ell\neq\nu$, then $r_\ell/r_\nu\to0$.
\end{coro}
\begin{proof}
Since the tree is finite, choose a path $\nu=\nu_0,\ldots,\nu_k=\ell$
from $\nu$ to a leaf $\ell$. Write $S_\ell=\{i\}$, so that $i\in H_\nu$,
$(x_\ell,r_\ell)=(a_i,q_i)$, and $a_i\in\mathcal A_{m_i}$.
By \eqref{eq-tree-child-separation}, \eqref{rmk-bound-use-1}, and the
definition of $\mathcal A_{m_i}$, for large $p$,
\begin{align*}
 \frac{r_\ell}{r_\nu}
 =\prod_{j=0}^{k-1}\frac{r_{\nu_{j+1}}}{r_{\nu_j}}
   \leq1,
\end{align*}
$|x_\ell-x_\nu|
 =|a_i-x_\nu|\leq C_{lar}r_\nu$ and $ r_\ell^2V_p(x_\ell)
 =q_i^2V_p(a_i)>\gamma.$
\end{proof}

We define the node and neck domains using the centers and scales of the tree. For each fixed sufficiently large $R$, we
take $p$ sufficiently large uniformly over the tree.

\begin{defi}[Node Domain]\label{def-node-domain}
For each node $\nu$, define
\begin{equation}\label{eq-tree-domains}
 \mathcal D_\nu(R):=B_{Rr_\nu}(x_\nu)
       \setminus\bigcup_{\mu\in\operatorname{Child}(\nu)}
                         B_{\frac{r_\nu}{R}}(x_\mu).
\end{equation}
\end{defi}

\begin{defi}[Neck Domain]
For each node $\nu$, define
\[
 \mathcal N_\nu(R):=B_{\frac{r_{\pi(\nu)}}{R}}(x_\nu)
        \setminus B_{Rr_\nu}(x_\nu).
\]
\end{defi}

For each $\mu\in\operatorname{Child}(\nu)$, Lemma~\ref{scale-inf} gives
\[
 \overline{B_{Rr_\mu}(x_\mu)}
 \subset B_{\frac{r_\nu}{R}}(x_\mu),\qquad
 \overline{B_{\frac{r_\nu}{R}}(x_\mu)}
 \subset B_{Rr_\nu}(x_\nu).
\]
The balls $B_{r_\nu/R}(x_\mu)$ for distinct children are disjoint.
Also, $\overline{B_{Rr_o}(x_o)}\subset B_{\frac{s_*}{R}}(x_o)$ for large
$p$. Starting at the root and partitioning each child ball in turn
gives, up to boundary circles,
\[
 B_{\frac{s_*}{R}}(x_o)
   =\bigsqcup_{\nu\in\mathcal T}
          \bigl(\mathcal D_\nu(R)\sqcup\mathcal N_\nu(R)\bigr).
\]
Since $x_o\to0$, for every $0<\delta<s_*/R$ and all sufficiently large $p$,
\[
 B_{\frac{s_*}{R}-\delta}(0)\subset B_{\frac{s_*}{R}}(x_o)\subset B_{\frac{s_*}{R}+\delta}(0).
\]
By Corollary \ref{coro:global-density}, we obtain that $V_{\infty}$ is bounded in $B_{s_*}$, which implies that
\[\lim_{p\to\infty}\lim_{\delta\to0}\int_{B_{\frac{s_*}{R}+\delta}(x_o)\setminus B_{\frac{s_*}{R}-\delta}(x_o)}V_p\,\mathrm{d}x=0\]
and 
\[\lim_{R\to\infty}\lim_{p\to\infty}\int_{B_{\frac{s_*}{R}}(0)}V_\infty\,\mathrm{d}x=0.\]
These, together with \eqref{eq-tree-local-measure}, implies that
\[
 \lim_{R\to\infty}\lim_{p\to\infty}\int_{B_{\frac{s_*}{R}}(x_o)}V_p\,\mathrm{d}x
   =m+\lim_{R\to\infty}\int_{B_{\frac{s_*}{R}}(0)}V_\infty\,\mathrm{d}x=m.
\]
Thus
\begin{equation}\label{eq-tree-mass-decomposition}
 m=\lim_{R\to\infty}\lim_{p\to\infty}
 \sum_{\nu\in\mathcal T}\left(
    \int_{\mathcal D_\nu(R)}V_p\,\mathrm{d}x+
    \int_{\mathcal N_\nu(R)}V_p\,\mathrm{d}x\right).
\end{equation}

\begin{defi}[Bubble Domain and Null Domain]\label{def-bubble-null-domains}
For each node $\nu$, put
\[
 m_\nu:=\lim_{R\to\infty}\limsup_{p\to\infty}
                 \int_{\mathcal D_\nu(R)}V_p\,\mathrm{d}x\in[0,M].
\]
If $m_\nu>0$, we call $\nu$ a bubble node and write
$\mathcal B_\nu(R):=\mathcal D_\nu(R)$ for its bubble domain.
If $m_\nu=0$, we call $\mathcal D_\nu(R)$ a null domain.
\end{defi}

\begin{rmk}
The sets $\mathcal D_\nu(R)$ increase with $R$, so the outer limit exists.
For each fixed large $R$, Lemma~\ref{bubble convergence} gives the inner
limit. We first let $p\to\infty$ with $R$ fixed and then let $R\to\infty$.
\end{rmk}

\subsection{Properties of the Bubble Tree}\label{subsec-3-2}
To identify the limits of the rescaled potentials, we first show that concentration can occur
only at the child points. The following covering properties locate a selected bubble
region near every point where $V_p$ is large.
\begin{lem}\label{cover-lmmea}
Recall $C_4$ defined in Lemma \ref{covering number uni-bound}. Let $\mathcal C_m$ be a connected component of $\mathcal U_m$. The following properties hold.
\begin{enumerate}
\item $\operatorname{diam}\mathcal C_m\leq 2\sqrt2C_4 s_m$.
\item For each nonempty $\mathcal C_m$,
there exists a bubble region 
\[\Omega_{n,k}=\overline{B_{\tau_{m,k}s_n}(x_{n,k})}\setminus\mathcal U_{n+1},\]
such that 
$n\geq m$ and $x_{n,k}\in \mathcal{C}_m$.
In particular, for every $y\in\mathcal A_m$,
$|x_{n,k}-y|\leq 2\sqrt2C_4s_m$.
\item If $\mathcal C_m$ contains exactly one component of
$\mathcal U_{m+1}$ and none of its regions is a bubble region, then
$\mathcal C_m={D_{m,j}}$ for one $j$.
\item If $\mathcal C_{m+1}$ is a component of $\mathcal U_{m+1}$,
the center $a\in\mathcal C_{m+1}$ of every bubble region at a level
$n\geq m+1$ satisfies
\[
 \operatorname{dist}(a,\mathbb R^2\setminus\mathcal C_{m+1})
 \geq2\rho^2s_m.
\]
In particular, distinct components of $\mathcal U_{m+1}$ contain
centers of bubble regions at distance at least $2\rho^2s_m$ from each other.
\end{enumerate}
\end{lem}
\begin{proof}
Recall that $D_{m,j}$ and $\Omega_{m,j}$ at level $m$ are defined in \eqref{eq-labe-D-Om}.

For (1), any two points of the connected set $\mathcal C_m$ can be joined by a chain of intersecting balls ${D_{m,j}}\subset\mathcal C_m$. Thus
\[
 \operatorname{diam}\mathcal C_m
 \leq\sum_{{D_{m,j}}\subset\mathcal C_m}\operatorname{diam}{D_{m,j}}
 \leq2\sqrt2N_ms_m\leq 2\sqrt2C_4 s_m.
\]

For (2), suppose that a component $\mathcal C_n$ of $\mathcal U_n$
contains no level-$n$ bubble region. Let $D_{n,j}\subset\mathcal C_n$
be any covering ball, with center $x_{n,j}\in\mathcal A_n$. If
$x_{n,j}\notin\mathcal U_{n+1}$, then
\[
 x_{n,j}\in\Omega_{n,j},\qquad
 V_{n,j}(\mathrm{check})\geq s_n^2V_p(x_{n,j})>\gamma.
\]
Thus $\Omega_{n,j}$ would be a bubble region, a contradiction.
Hence every such center lies in $\mathcal U_{n+1}$. Since
$\mathcal U_{n+1}\subset\mathcal U_n$, the component of
$\mathcal U_{n+1}$ containing $x_{n,j}$ is contained in $\mathcal C_n$.

Starting from $\mathcal C_m$, we repeat this step until we reach a
component containing a bubble region at its own level. The iteration
stops by level $m_0$, since $\mathcal U_{m_0+1}=\emptyset$. We obtain
\[
 \mathcal C_m\supset\mathcal C_{m+1}\supset\cdots\supset\mathcal C_n,
 \qquad m\leq n\leq m_0,\qquad
 x_{n,k}\in\mathcal C_n,\quad V_{n,k}(\mathrm{check})\geq\gamma.
\]
For $y\in\mathcal A_m$, apply this construction to the component
$\mathcal C_m$ containing $y$. Then $s_n\leq s_m$ and
$x_{n,k},y\in\mathcal C_m$, so (1) gives
\[
 |x_{n,k}-y|
 \leq\operatorname{diam}\mathcal C_m
 \leq2\sqrt2 C_4s_m.
\]

For (3), the same argument shows that every level-$m$ center in $\mathcal C_m$ belongs to the unique component $\mathcal C_{m+1}$ of $\mathcal U_{m+1}$. Two distinct centers would satisfy
\[
 s_m\leq|x_{m,i}-x_{m,j}|
 \leq\operatorname{diam}\mathcal C_{m+1}
 \leq \sqrt2C_4 \rho s_m<s_m.
\]
Thus $\mathcal C_m$ consists of a single covering ball, and
$\mathcal C_m={D_{m,j}}$.

For (4), let $a\in\mathcal C_{m+1}$ be the center of a bubble region
at level $n\geq m+1$. If $n=m+1$, we obtain
\[
 \operatorname{dist}(a,\mathbb R^2\setminus\mathcal C_{m+1})
 \geq\frac{5}{4}s_{m+1}\geq2\rho^2s_m.
\]
If $n\geq m+2$, then $a\in\mathcal A_{m+2}$. Choose a level-$m+2$ net
point $b$ with $|a-b|<s_{m+2}$. By
\eqref{eq-tree-shrunken-containment}, for some
$D_{m+1,j}\subset\mathcal C_{m+1}$, we have
\[
 B_{2s_{m+2}}(b)
 \subset B_{(\tau_{m+1,j}-2\rho)s_{m+1}}(x_{m+1,j}),
 \]
 and
 \[
 \operatorname{dist}(b,\mathbb R^2\setminus\mathcal C_{m+1})
 \geq2s_{m+2}+2\rho s_{m+1}=4s_{m+2}.
\]
Consequently,
\[
 \operatorname{dist}(a,\mathbb R^2\setminus\mathcal C_{m+1})
 \geq4s_{m+2}-|a-b|\geq3s_{m+2}\geq2\rho^2s_m.
\]
By (2), each nonempty component of $\mathcal U_{m+1}$ contains such a center.
For centers $a\in\mathcal C_{m+1}$ and $a'\in\mathcal C'_{m+1}$
in distinct components,
\[
 B_{\rho^2s_m}(a)\subset\mathcal C_{m+1},\qquad
 B_{\rho^2s_m}(a')\subset\mathcal C'_{m+1},\qquad
 B_{\rho^2s_m}(a)\cap B_{\rho^2s_m}(a')=\emptyset,
\]
which gives $|a-a'|\geq2\rho^2s_m$.
\end{proof}

At each node $\nu$, use its center $x_\nu$ and scale $r_\nu$ to define the rescaled
solution and potential by
\begin{equation}\label{eq-hat-u-v}
    \begin{aligned}
 &\widehat u_{\nu,p}(z):=r_\nu^{\frac{2}{p-1}}u_p(x_\nu+r_\nu z),\\
 &\widehat V_{\nu,p}(z):=r_\nu^2V_p(x_\nu+r_\nu z)
                         =p|\widehat u_{\nu,p}(z)|^{p-1}.
 \end{aligned}
\end{equation}
They are defined on
\[
 \widehat\Omega_{\nu,p}:=\{z\in\mathbb R^2:x_\nu+r_\nu z\in B_1(0)\}.
\]
For every fixed $L>0$,
\[
 \overline{B_L(0)}\subset\widehat\Omega_{\nu,p},\quad p\geq p_L,\quad L>0.
\]
Let $\mathcal X_\nu:=\{z_{\nu,\mu}:\mu\in\operatorname{Child}(\nu)\}$.

\begin{lem}\label{eq-tree-no-hidden-part}
If the label $i$ of a bubble region satisfies $q_i=o(r_\nu)$ and
$\frac{a_i-x_\nu}{r_\nu}\to z\in\mathbb R^2$, then $z\in \mathcal X_\nu$.
\end{lem}
\begin{proof}
We first show that $i\in H_\nu$. If $\nu$ is not the root and $i\notin H_\nu$, then \eqref{rmk-bound-use-1} gives
\[
 C_{sma}\leq\frac{\max\{q_i,|a_i-x_\nu|\}}{r_{\pi(\nu)}}
   =O\left(\frac{r_\nu}{r_{\pi(\nu)}}\right)\to0,
\]
which is a contradiction. At the root, $H_o=\{1,\ldots,J\}$. At a representative node
with representative $j$,
\[
 \frac{q_k}{r_\nu}\sim1,\quad k\in\mathcal E_j.
\]
Since $\frac{q_i}{r_\nu}\to0$, we have $i\notin\mathcal E_j$.

Thus Remark \ref{h-divide} yields $i\in H_\mu$ for some $\mu\in\operatorname{Child}(\nu)$, and
\[
 \frac{a_i-x_\nu}{r_\nu}
 =\frac{x_\mu-x_\nu}{r_\nu}+O\left(\frac{r_\mu}{r_\nu}\right)
 \to z_{\nu,\mu}\in \mathcal X_\nu.\qedhere
\]
\end{proof}

\begin{lem}\label{bubble convergence}
Exactly one of the following alternatives holds at each
node $\nu$.
\begin{enumerate}
\item $\widehat V_{\nu,p}\to0$ in
$C_{\mathrm{loc}}(\mathbb R^2\setminus \mathcal X_\nu)$;
\item there exists $\sigma_\nu\in\{-1,1\}$. Set
\[
 w_{\nu,p}:=p(\sigma_\nu\widehat u_{\nu,p}-1)+\log p.
\]
Then
\[
 \begin{aligned}
 &\sigma_\nu\widehat u_{\nu,p}\to1\quad\hbox{in }C^1_{\mathrm{loc}}
       (\mathbb R^2\setminus \mathcal X_\nu),\\
 &w_{\nu,p}\to W_\nu\quad\hbox{in }C^2_{\mathrm{loc}}
       (\mathbb R^2\setminus \mathcal X_\nu),\\
 &\widehat V_{\nu,p}\to e^{W_\nu}\quad\hbox{in }
       C_{\mathrm{loc}}(\mathbb R^2\setminus \mathcal X_\nu).
 \end{aligned}
\]
Moreover,
\begin{equation}\label{eq-tree-limit-equation}
 -\Delta W_\nu=e^{W_\nu}-\sum_{\mu\in\operatorname{Child}(\nu)}
          \alpha_{\nu,\mu}\delta_{z_{\nu,\mu}},\quad
 \alpha_{\nu,\mu}\geq0,\quad
 \int_{\mathbb R^2}e^{W_\nu}\,\mathrm{d}z\leq M.
\end{equation}
\end{enumerate}
Every representative node satisfies the second alternative. In particular, at a
leaf the limit is a regular Liouville bubble and has mass $8\pi$.
\end{lem}
\begin{proof}
Fix a node $\nu$. We first prove that for every compact
$K\subset\mathbb R^2\setminus \mathcal X_\nu$ there exist
$C_K>0$ and $p_K>3$ such that, for all $p\geq p_K$,
\begin{equation}\label{eq-w-bbbbond}
    \sup_{z\in K}\widehat V_{\nu,p}(z)\leq C_K.
\end{equation}
Assume by contradiction that there exists $y_p\in K$ with
$\widehat V_{\nu,p}(y_p)\to\infty$, and pass to a subsequence so that
$y_p\to y\in K$. Choose $m$ such that
\[
 \sqrt{\frac{2\gamma}{V_p(x_\nu+r_\nu y_p)}}
 \leq s_m\leq\rho^{-1}
 \sqrt{\frac{2\gamma}{V_p(x_\nu+r_\nu y_p)}}.
\]
Then $s_m=o(r_\nu)$ and $x_\nu+r_\nu y_p\in\mathcal A_m$.
Lemma \ref{cover-lmmea} (2) gives a bubble region with center $a_i$ such that
$q_i\leq s_m$ and $|a_i-x_\nu-r_\nu y_p|\leq 2\sqrt{2}C_4s_m$. Since there are finitely
many labels, we may take $i$ to be independent of $p$.
Lemma~\ref{eq-tree-no-hidden-part} gives $y$ in $\mathcal X_\nu$,
a contradiction to $K\subset\mathbb R^2\setminus \mathcal X_\nu$.

By \eqref{eq-w-bbbbond}, the argument of Lemma \ref{alternative}
gives the two alternatives on $\mathbb R^2\setminus \mathcal X_\nu$.
In the second alternative, Fatou's lemma gives
\[
 \int_{\mathbb R^2}e^{W_\nu}\,\mathrm{d}z
 \leq\liminf_{p\to\infty}
           \int_{\widehat\Omega_{\nu,p}}\widehat V_{\nu,p}\,\mathrm{d}z
 \leq M.
\]

We next show that the second alternative holds at a representative node.
Let $i$ be its representative and $y_i\in\Omega_i$ the point chosen in Proposition
\ref{bubble stop lem}.
For each $j$ with $i\prec j$, \eqref{eq-tree-order} gives
$m_j\geq m_i+2$ for large $p$. Lemma \ref{cover-lmmea} (4), applied to the
component of $\mathcal U_{m_i+1}$ containing $a_j$, therefore yields
\[
 \operatorname{dist}(a_j,\mathbb R^2\setminus\mathcal U_{m_i+1})
     \geq2\rho^2q_i.
\]
Since $y_i\notin\mathcal U_{m_i+1}$, we have
\[
 \frac{y_i-a_i}{q_i}\to y_\infty,\qquad
 \operatorname{dist}(y_\infty,\mathcal X_\nu)\geq2\rho^2.
\]
For $K:=\overline{B_{\frac{3\rho^2}{2}}(y_\infty)}\subset\mathbb R^2\setminus \mathcal X_\nu$
and large $p$, \eqref{eq-ep-reg-1--1} yields
\[
 \int_K\widehat V_{\nu,p}\,\mathrm{d}z
 \geq\int_{B_{\rho^2q_i}(y_i)}V_p\,\mathrm{d}x
 \geq\frac{\gamma\rho^4}{C_1}>0,
\]
excluding convergence to $0$ in any compact set of $\mathbb{R}^2\setminus\mathcal{X}_\nu$.

Finally, we identify the singular terms in the second alternative.
For each $\mu\in\operatorname{Child}(\nu)$,
choose $b\in(0,1)$ with
\[
 {\overline{B_{4b}(z_{\nu,\mu})}}\cap \mathcal X_\nu=\{z_{\nu,\mu}\},\qquad
 \overline{B_{4b}(z_{\nu,\mu})}\subset\widehat\Omega_{\nu,p},\quad p\geq p_b.
\]
By Corollary~\ref{cor-2-2}
and \eqref{eq-w-bbbbond}, there exists $V_\nu$ such that
\begin{equation}\label{eq-aaaaaaa}
    \widehat V_{\nu,p}\,\mathrm{d}z
 \rightharpoonup V_\nu\,\mathrm{d}z+m_{\nu,\mu}\delta_{z_{\nu,\mu}}
 \quad\text{in }B_{4b}(z_{\nu,\mu}),\
\end{equation}
where $m_{\nu,\mu}\in\{0\}\cup[\varepsilon^*,M]$.
The same rescaling and Lemma~\ref{lm-leng}
give 
\[\|\widehat u_{\nu,p}\|_{L^\infty(B_b(\zeta))}\leq C_b.\]
This, together with Corollary~\ref{rmk-Vu-well-defined}, shows that there exists $W_\nu$ such that $V_\nu=e^{W_{\nu}},$
\[
 \begin{aligned}
 &w_{\nu,p}\to W_\nu\quad\text{in }L^1(B_{\frac{b}{2}}(z_{\nu,\mu})),\\
 &\sigma_\nu\widehat V_{\nu,p}\widehat u_{\nu,p}\,\mathrm{d}z
     \rightharpoonup e^{W_\nu}\,\mathrm{d}z
           +\beta_{\nu,\mu}\delta_{z_{\nu,\mu}}
       \quad\text{in }B_{\frac{b}{2}}(z_{\nu,\mu}),
 \end{aligned}
\]
where $|\beta_{\nu,\mu}|\leq C_bm_{\nu,\mu}$. 
Moreover, $W_{\nu}$ satisfies 
\[-\Delta W_\nu=e^{W_\nu}+\beta_{\nu,\mu}\delta_{z_{\nu,\mu}}
       \quad\text{in }\mathcal D'(B_{\frac{b}{2}}(z_{\nu,\mu})).\]

{\bf Claim.}\quad   $m_{{\nu,\mu}}>0$. 

Assume by contradiction that $m_{{\nu,\mu}}=0$. It follows that
$\beta_{\nu,\mu}=0$. Similarly as Corollary~\ref{coro-int-able}, we have $W_\nu=O(1)$ near
$z_{\nu,\mu}$. By $-\Delta W_\nu=e^{W_\nu}$ on
$B_{b/2}(z_{\nu,\mu})$, elliptic regularity gives a smooth extension across
$z_{\nu,\mu}$.
By\eqref{eq-aaaaaaa}, it follows that 
\[\widehat V_{\nu,p}\,\mathrm{d}z\rightharpoonup e^{W_\nu}\,\mathrm{d}z,\] 
which implies that for
$0<s<b/4$,
\[
 \lim_{p\to\infty}\int_{B_{2s}(z_{\nu,\mu})}
       \widehat V_{\nu,p}\,\mathrm{d}z
 =\int_{B_{2s}(z_{\nu,\mu})}e^{W_\nu}\,\mathrm{d}z
 =O(s^2).
\]
By Lemma~\ref{lm-1}, we can choose $s$ small enough such that $\widehat V_{\nu,p}$ is uniformly bounded on $B_s(z_{\nu,\mu})$.

Choose a leaf $\ell$ in the subtree rooted at $\mu$ as in
Corollary~\ref{tree-leaf}. By \eqref{eq-tree-leaf-geometry}
and \eqref{eq-tree-child-separation}, we obtain
\[
 z_{\ell,p}:=\frac{x_\ell-x_\nu}{r_\nu}\longrightarrow z_{\nu,\mu},
 \qquad
 \frac{r_\ell}{r_\nu}\longrightarrow0.
\]
Since $r_\ell^2V_p(x_\ell)>\gamma$, we have
\[
 \widehat V_{\nu,p}(z_{\ell,p})
 =r_\nu^2V_p(x_\ell)
 >\gamma\left(\frac{r_\nu}{r_\ell}\right)^2
 \longrightarrow+\infty.
\]
This contradicts the uniform bound on $B_s(z_{\nu,\mu})$.

Thus $m_\zeta\geq\varepsilon^*$. 
Lemma \ref{lm-energy-------} therefore yields
 $\beta_{\nu,\mu}\leq-8\pi\sqrt e$.
Set $\alpha_{\nu,\mu}:=-\beta_{\nu,\mu}\geq0$ to obtain
\eqref{eq-tree-limit-equation}.

At a leaf there are no child points, so the classification of regular finite
mass Liouville solutions \cite{Chen-Li-91} gives mass $8\pi$.
\end{proof}

For fixed large $R$, the rescaled node domains lie in a common compact
subset of $\mathbb R^2\setminus\mathcal X_\nu$, and their indicators
converge almost everywhere by \eqref{eq-tree-child-separation}.
In the nonzero alternative, Lemma~\ref{bubble convergence} gives
\begin{equation}\label{eq-remain-domain=1}
 \lim_{p\to\infty}\int_{\mathcal D_\nu(R)}V_p\,\mathrm{d}x
 =\int_{B_R(0)\setminus\bigcup_{\mu\in\operatorname{Child}(\nu)}
                    B_{\frac{1}{R}}(z_{\nu,\mu})}
          e^{W_\nu}\,\mathrm{d}z.
\end{equation}
The limit is zero in the first alternative. Letting $R\to\infty$ gives
$m_\nu=\int_{\mathbb R^2}e^{W_\nu}\,\mathrm{d}z$ in the nonzero
alternative and $m_\nu=0$ otherwise.

At a bubble node, fix $z\notin\mathcal X_\nu$. Since $r_\nu\to0$ and
$|\widehat u_{\nu,p}(z)|\to1$, Lemma~\ref{lm-leng} gives
$1\leq r_\nu^{-2/(p-1)}\leq C_2+o(1)$. Passing to a common subsequence
for the finitely many bubble nodes, we obtain
\[
 r_\nu^{-2/(p-1)}\to A_\nu\in[1,C_2],\qquad
 u_p(x_\nu+r_\nu z)\to\sigma_\nu A_\nu
 \quad\text{in }C^1_{\mathrm{loc}}(\mathbb R^2\setminus\mathcal X_\nu).
\]
\begin{coro}\label{eq-tree-bubble-count}
The number of bubble nodes is at most $\frac{M}{8\pi}$.
\end{coro}
\begin{proof}
For fixed large $R$ and sufficiently large $p$, the bubble domains
$\mathcal B_\nu(R)$ are pairwise disjoint subsets of $B_1(0)$. Hence
\[
 \begin{aligned}
 \sum_{\nu\text{ bubble}}\int_{\mathcal B_\nu(R)}V_p\,\mathrm{d}x
 &=\int_{\bigcup_{\nu\text{ bubble}}\mathcal B_\nu(R)}V_p\,\mathrm{d}x\\
 &\leq\int_{B_1(0)}V_p\,\mathrm{d}x\leq M.
 \end{aligned}
\]
Letting $p\to\infty$ with $R$ fixed and then $R\to\infty$ in
\eqref{eq-remain-domain=1}, and using Proposition \ref{bubble-enrgy-up-bound},
we obtain
\[
 8\pi\,\#\{\nu:\nu\text{ bubble}\}
 \leq\sum_{\nu\text{ bubble}}\int_{\mathbb R^2}e^{W_\nu}\,\mathrm{d}z\leq M.\qedhere
\]
\end{proof}

We next estimate the mass on the neck domains. We use the following estimate in Section~\ref{sec-no-neck} to show that this mass tends to zero.
\begin{prop}\label{small constant-neck}
There exists $R_1>1$, depending on $\gamma$, $M$, and the selected finite tree,
such that for every fixed $R>R_1$ and all sufficiently large $p$,
\begin{equation}\label{eq-tree-small-neck}
 |x-x_\nu|^2V_p(x)\leq8\gamma
 ,\qquad x\in\mathcal N_\nu(R),\quad\nu\in\mathcal T.
\end{equation}
\end{prop}
\begin{proof}
For each point in a neck domain, we choose a scale at which it lies in a neck region. We use the constants $C_{lar}$,
and $C_{sma}$ from Lemmas~\ref{scale-inf}.

\textbf{Step 1.}\quad We first establish the lower bound at the node center on the scale $r_\nu$.
At a representative node, $r_\nu^2V_p(x_\nu)>\gamma$.
At a branching node the center is chosen from a member with scale
$q_{i_\nu}=o(r_\nu)$, and for large $p$,
\[
 r_\nu^2V_p(x_\nu)\geq q_{i_\nu}^2V_p(a_{i_\nu})>\gamma.
\]

\textbf{Step 2.}\quad We choose the index $m$.
For fixed sufficiently large $R$ and large $p$, take
$x\in\mathcal N_\nu(R)$ and write $d:=|x-x_\nu|$.
Choose integers $n_-<n_+$ such that
\[
 4d\leq s_{n_-}\leq\frac{4d}{\rho},\qquad
 \frac{\rho d}{4\sqrt2C_4}\leq s_{n_+}\leq \frac{d}{4\sqrt2C_4}.
\]
These choices are possible for $R>4$, since $d<\frac{s_*}{R}$. If
$R>\frac{4\sqrt2C_4}{\rho}$, then $s_{n_+}\geq r_\nu$, and $x_\nu\in\mathcal A_n$ for
every $n_-\leq n\leq n_+$.
Let $\mathcal C_n$ be the component of $\mathcal U_n$ containing $x_\nu$.
A level-$n_-$ net point within $s_{n_-}$ of $x_\nu$ has a ball ${D_{n_-,j}}$
containing both $x$ and $x_\nu$, since
\[
 |x-x_{n_-,j}|<d+s_{n_-}\leq\frac{5}{4}s_{n_-},\qquad
 x,x_\nu\in {D_{n_-,j}}\subset\mathcal C_{n_-}.
\]
At level $n_+$, we obtain
\[
 \operatorname{diam}\mathcal C_{n_+}\leq 2\sqrt2C_4s_{n_+}\leq \frac{d}{2}
 .
\]
Thus $x\notin\mathcal C_{n_+}$.
Set
\[
 m:=\max\{n\in\{n_-,\ldots,n_+-1\}:x\in\mathcal C_n\}.
\]
The definition of $m$ and the covering with index $m+1$ give
\[
 x,x_\nu\in\mathcal C_m,\qquad
 B_{\frac{s_{m+1}}{4}}(x_\nu)\subset\mathcal C_{m+1},\qquad
 x\notin\mathcal C_{m+1}.
\]
Hence $\frac{s_{m+1}}{4}\leq d\leq\operatorname{diam}\mathcal C_m\leq 2\sqrt2C_4s_m$, so
\begin{equation}\label{eq-choose-m}
 \frac{d}{2\sqrt2C_4}\leq s_m\leq\frac{4d}{\rho},\qquad
 \frac{Rr_\nu}{2\sqrt2C_4}\leq s_m\leq
                  \frac{4r_{\pi(\nu)}}{\rho R}.
\end{equation}

\textbf{Step 3.}\quad We exclude bubble regions at level $m$ in $\mathcal C_m$.
Suppose that such a region has label $i$.
Choose $R$ such that $\frac{8\sqrt2C_4}{\rho R}<C_{sma}$ and $\frac{R}{2\sqrt2C_4}>C_{lar}$. Then
\[
 q_i=s_m,\qquad
 |a_i-x_\nu|\leq 2\sqrt2C_4s_m\leq\frac{8\sqrt2C_4}{\rho R}r_{\pi(\nu)}
       <C_{sma}r_{\pi(\nu)}.
\]
By \eqref{rmk-bound-use-1}, $i\in H_\nu$, whence
\[
 s_m\leq C_{lar}r_\nu<\frac{R}{2\sqrt2C_4}r_\nu\leq s_m,
\]
a contradiction. Thus every level-$m$ region in $\mathcal C_m$ has scaled maximum
less than $\gamma$.

\textbf{Step 4.}\quad We show that $\mathcal C_m$ contains only one component of $\mathcal U_{m+1}$.
If $\mathcal C_m$ contained two different components of $\mathcal U_{m+1}$,
Lemma \ref{cover-lmmea} (4) would give bubble regions with centers $a_i,a_j$ in the two components such that
\[
 q_i,q_j\leq s_{m+1},\qquad
 |a_i-a_j|\geq2\rho^2s_m.
\]
Both centers lie in $\mathcal C_m$, so their distances from $x_\nu$ are at most $2\sqrt2C_4s_m$. The bounds used in Step 3 and \eqref{rmk-bound-use-1} give $i,j\in H_\nu$.
For $R>\frac{2\sqrt2C_4C_{lar}}{\rho^2}$,
\[
 \frac{\rho^2R}{\sqrt2C_4}r_\nu\leq2\rho^2s_m
 \leq|a_i-a_j|\leq|a_i-x_\nu|+|a_j-x_\nu|
 \leq2C_{lar}r_\nu,
\]
a contradiction. Thus $\mathcal C_m$ contains only one component of $\mathcal U_{m+1}$.

\textbf{Step 5.}\quad By Steps 3 and 4, Lemma \ref{cover-lmmea} (3) gives
$\mathcal C_m={D_{m,j}}$ for one $j$.
Since $x\notin\mathcal C_{m+1}$, we have $x\in\Omega_{m,j}$.
The absence of bubble regions gives $s_m^2V_p(x)<\gamma$, while
$d\leq2\tau_{m,j}s_m\leq2\sqrt2s_m$. Therefore
\[
 d^2V_p(x)\leq8s_m^2V_p(x)\leq8\gamma.
\]
We may take
\begin{samepage}
\[
 R_1:=1+\max\left\{4,\frac{4\sqrt2C_4}{\rho},\frac{8\sqrt2C_4}{C_{sma}\rho},2\sqrt2C_4C_{lar},\frac{2\sqrt2C_4C_{lar}}{\rho^2}\right\}.\qedhere
\]
\end{samepage}
\end{proof}

\section{No Mass On Neck Domains}\label{sec-no-neck}
In this section, we prove that no mass is lost on the neck domains and complete
the proof of Theorem~\ref{thm-main}. In cylindrical coordinates, we estimate
the angular integral of the rescaled potential. A Pohozaev lower bound and an angular energy estimate yield a linear differential inequality, from which the neck estimate follows.

Fix a node $\nu\in\mathcal T$ in Section~\ref{sec-bubble-tree} and translate its center $x_\nu$ to $0$. Set
\[
\begin{aligned}
    &x_\nu=0,\qquad \lambda_1:=r_\nu,\qquad
    \lambda_2:=\begin{cases}
        r_{\pi(\nu)},&\nu\neq o,\\
        s_*,&\nu=o.
    \end{cases}
\end{aligned}
\]
The following proposition is the main result of this section.

\begin{prop}\label{prop-4,18}
There eixsts $R_1>0$ such that for large $p$ and $r\in[R_1, \frac{\lambda_2}{R_1\lambda_1}]$,
\begin{equation}\label{eq-no-ko-linear-new}
 \frac{\mathrm{d}}{\mathrm{d}r}\left(r\frac{\mathrm{d}}{\mathrm{d}r}f_p\right)\geq\frac{1}{16\pi^2}f_p,
\end{equation}
where 
\begin{equation}
    f_p(r)=\frac{1}{r}\int_{\partial B_r(0)} p|u_p|^{p-1} \,\mathrm{d}x.
\end{equation}
Consequently, 
\begin{equation}\label{eq-neck-no-mass}
    \lim_{R\to+\infty}\limsup_{p\to+\infty}
          \int_{\mathcal{N}_\nu(R)}p|u_p|^{p-1}\,\mathrm{d}x=0.
\end{equation}
\end{prop}


By Lemma \ref{scale-inf}, we have
\[
    \log{\lambda_2}-\log{\lambda_1}\to+\infty.
\]
Fix $C_{\mathrm{out}}>0$ such that $\lambda_2\leq C_{\mathrm{out}}$ for all sufficiently large $p$.

For $0<\gamma\leq\frac1{16}$, choose
\[
    R_0>\max\{R_1,1\},
\]
where $R_1$ is given by Proposition \ref{small constant-neck}. We use the parameter $\gamma$ fixed before the tree construction in Section~\ref{sec-bubble-tree}, chosen so small $\gamma$ that 
\[\gamma\leq \frac{1}{256\pi^2}.\]
For $p$ sufficiently large, Proposition \ref{small constant-neck} gives
\begin{equation}\label{eq-neck-base-smallness}
    |x|^2V_p(x)\leq8\gamma
    \quad\text{for }x\in
       \overline{B_{\frac{\lambda_2}{R_0}}(0)}\setminus B_{R_0\lambda_1}(0).
\end{equation}
For $R\geq R_0$, it follows that
\[
    \mathcal N_\nu(R)
       =B_{\frac{\lambda_2}{R}}(0)\setminus B_{R\lambda_1}(0)
       \subset B_{\frac{\lambda_2}{R_0}}(0)\setminus B_{R_0\lambda_1}(0).
\]

In exponential polar coordinates, define
\[
    v_p(t,\theta):=\lambda_1^{\frac{2}{p-1}}
       e^{\frac{2t}{p-1}}u_p(\lambda_1e^t\theta),
    \qquad (t,\theta)\in[L_0,\log{\lambda_2}-\log{\lambda_1}-L_0]\times\mathbb{S}^1,
\]
where $L_0:=\log R_0$. 
By direct computation, $v_p$ satisfies
\begin{equation}\label{eq-4-3}
    \partial_t^2v_p+\partial_\theta^2v_p
    -\frac4{p-1}\partial_tv_p+\frac4{(p-1)^2}v_p
    +|v_p|^{p-1}v_p=0.
\end{equation}
Define $f_p$ by
\begin{equation}\label{eq-neck-f-definition}
    f_p(t):=\int_{\mathbb{S}^1}p|v_p(t,\theta)|^{p-1}\,\mathrm{d}\theta.
\end{equation}
For $R\geq R_0$, we set $L:=\log R$. Then
\begin{equation}\label{eq-neck}
    \int_{\mathcal{N}_\nu(R)}V_p\,\mathrm{d}x
       =\int_L^{\log{\lambda_2}-\log{\lambda_1}-L}f_p(t)\,\mathrm{d}t.
\end{equation}
In these coordinates, \eqref{eq-neck-base-smallness} becomes
\begin{equation}\label{eq-small-ODE}
    p|v_p(t,\theta)|^{p-1}\leq8\gamma\leq\frac12,
    \qquad |v_p(t,\theta)|\leq1,
\end{equation}
for $(t,\theta)\in[L_0,\log{\lambda_2}-\log{\lambda_1}-L_0]\times\mathbb S^1$.
Hence,
\[
    0\leq f_p(t)\leq16\pi\gamma,
\]
for $t\in[L_0,\log{\lambda_2}-\log{\lambda_1}-L_0]$.

\subsection{A radial energy bound}
The following lemma gives a lower bound from the mass of a leaf of the tree.
\begin{lem}\label{lm-4-1}
There exists $L_3\geq L_0$ such that, for $p$ sufficiently large,
\begin{equation}\label{eq-4-5}
    \int_{\mathbb{S}^1}\left((\partial_tv_p)^2
                  +\frac2{3(p+1)}|v_p|^{p+1}\right)\,\mathrm{d}\theta
       \geq\frac{2\pi}{p^2},
\end{equation}
for $t\in[L_3, \log{\lambda_2}-\log{\lambda_1}-L_3]$.
\end{lem}
\begin{proof}
The node $\nu$ need not be a leaf. By Corollary~\ref{tree-leaf}, its subtree contains a leaf $\ell$ (possibly $\ell=\nu$). Corollary~\ref{tree-leaf} also gives, for sufficiently large $p$,
\begin{equation}\label{eq-r_l-x_l}
    r_\ell\leq\lambda_1,\qquad |x_\ell|\leq C_{lar}\lambda_1.
\end{equation}
Since $\ell$ is a leaf, $\mathcal X_\ell=\varnothing$. By Lemma~\ref{bubble convergence}, there exists $\sigma_\ell\in\{-1,1\}$ such that
\[
 \widehat u_{\ell,p}\to\sigma_\ell,\qquad
 \widehat V_{\ell,p}\to e^{W_\ell}
 \quad\text{locally uniformly in }\mathbb R^2,
\]
and $\int_{\mathbb R^2}e^{W_\ell}\,\mathrm dz=8\pi$. For each fixed $K>0$, the ball $\overline{B_K(0)}$ lies in the rescaled domain for sufficiently large $p$. The two convergences therefore give
\[
 \lim_{p\to\infty}\int_{B_K(0)}
 \widehat V_{\ell,p}\widehat u_{\ell,p}^2\,\mathrm dz
 =\int_{B_K(0)}e^{W_\ell}\,\mathrm dz.
\]
Choose $K>0$ so that the integral on the right is greater than $7\pi$. The change of variables $x=x_\ell+r_\ell z$ then gives, for sufficiently large $p$,
\[
\begin{aligned}
    p\int_{B_{Kr_\ell}(x_\ell)}|u_p|^{p+1}\,\mathrm{d}x
       =r_\ell^{-\frac4{p-1}}
          \int_{B_K(0)}\widehat V_{\ell,p}\widehat u_{\ell,p}^2\,\mathrm{d}z\geq6\pi r_\ell^{-\frac4{p-1}}
        \geq6\pi\lambda_1^{-\frac4{p-1}}.
\end{aligned}
\]
There exists $L_3>L_0$ such that 
\begin{equation}\label{eq-choose-L_3}
    e^{L_3}>C_{lar}+K+1,
    \qquad C_{\mathrm{out}}e^{-L_3}<\frac14.
\end{equation}
This, together with \eqref{eq-r_l-x_l}, shows that
\[B_{Kr_\ell}(x_\ell)\subset B_{\lambda_1e^t}(0)
       \subset B_{\lambda_2e^{-L_3}}(0)\]
for $t\in[L_3, \log{\lambda_2}-\log{\lambda_1}-L_3]$. 
By \eqref{eq-choose-L_3}, we have for sufficiently large $p$,
\[
    B_{\lambda_2e^{-L_3}}(0)\subset\overline{B_{\frac14}(0)},
\]
Hence, 
\begin{equation}\label{eq-neck-leaf-pohozaev-lower}
    p\int_{B_r(0)}|u_p|^{p+1}\,\mathrm{d}x\geq p\int_{B_{Kr_\ell}(x_\ell)}|u_p|^{p+1}\,\mathrm{d}x
       \geq 6\pi\lambda_1^{-\frac4{p-1}}.
\end{equation}
The Pohozaev identity in Lemma \ref{Pohozaev identity} on $B_r(0)$ gives
\[\begin{aligned}
    &\int_{\mathbb{S}^1}\left(
         \left(\partial_tv_p-\frac2{p-1}v_p\right)^2
                   +\frac2{p+1}|v_p|^{p+1}\right)\,\mathrm{d}\theta\\
    &=\frac4{p+1}r^{\frac4{p-1}}
             \int_{B_r(0)}|u_p|^{p+1}\,\mathrm{d}x
                +\int_{\mathbb{S}^1}(\partial_\theta v_p)^2\,\mathrm{d}\theta.
\end{aligned}\]
By \eqref{eq-neck-leaf-pohozaev-lower}, it follows that 
\[\int_{\mathbb S^1}\left(
         \left(\partial_tv_p-\frac2{p-1}v_p\right)^2
                    +\frac2{p+1}|v_p|^{p+1}\right)\,\mathrm d\theta
       \geq\frac{24\pi}{p(p+1)}e^{\frac{4t}{p-1}}
       \geq\frac{24\pi}{p(p+1)}.\]
Young's inequality and $|v_p|\leq1$ yeild
\[\int_{\mathbb S^1}\left(\partial_tv_p-\frac2{p-1}v_p\right)^2\,\mathrm d\theta
       \leq3\int_{\mathbb S^1}(\partial_tv_p)^2\,\mathrm d\theta
           +\frac{12\pi}{(p-1)^2},\]
which implies that
\[3\int_{\mathbb S^1}(\partial_tv_p)^2\,\mathrm d\theta
       +\frac2{p+1}\int_{\mathbb S^1}|v_p|^{p+1}\,\mathrm d\theta
       \geq\frac{24\pi}{p(p+1)}-\frac{12\pi}{(p-1)^2}
       \geq\frac{6\pi}{p^2}.\]
Dividing by three proves \eqref{eq-4-5}.
\end{proof}

By \eqref{eq-small-ODE} and $\gamma\leq 1/(256\pi^2)$, for large $p$,
\[
 \frac{2}{3(p+1)}\int_{\mathbb S^1}|v_p|^{p+1}\,\mathrm d\theta
 \leq\frac{4\pi(8\gamma)}{3p(p+1)}\leq\frac{2\pi}{3p^2}.
\]
Thus \eqref{eq-4-5} gives
\begin{equation}\label{eq-no-ko-radial}
 \int_{\mathbb S^1}|\partial_t v_p|^2\,\mathrm d\theta\geq\frac{\pi}{p^2},
 \qquad t\in[L_3, \log{\lambda_2}-\log{\lambda_1}-L_3].
\end{equation}

\subsection{A differential inequality}
For $p>3$, $f_p\in C^2([L_0,\log{\lambda_2}-\log{\lambda_1}-L_0])$. Differentiating \eqref{eq-neck-f-definition}, integrating by parts, and using \eqref{eq-4-3} give
\begin{align*}
 f_p''={}&p(p-1)(p-2)\int_{\mathbb S^1}|v_p|^{p-3}\bigl(|\partial_t v_p|^2+|\partial_\theta v_p|^2\bigr)\,\mathrm d\theta\\
 &+4p\int_{\mathbb S^1}|v_p|^{p-3}v_p\partial_t v_p\,\mathrm d\theta
 -\frac4{p-1}f_p
 -p(p-1)\int_{\mathbb S^1}|v_p|^{2p-2}\,\mathrm d\theta.
\end{align*}
Young's inequality and \eqref{eq-small-ODE} yield
\begin{equation}\label{eq-no-ko-ode}
 \begin{aligned}
 f_p''\geq{}&p(p-1)\int_{\mathbb S^1}|v_p|^{p-3}
 \bigl((p-3)|\partial_t v_p|^2+(p-2)|\partial_\theta v_p|^2\bigr)\,\mathrm d\theta\\
 &-\left(\frac8{p-1}+8\gamma\right)f_p.
 \end{aligned}
\end{equation}
\begin{lem}\label{lem-no-ko-positive}
For sufficiently large $p$ and $t\in[L_3, \log{\lambda_2}-\log{\lambda_1}-L_3]$,
\begin{equation}\label{eq-no-ko-positive}
 p(p-1)\int_{\mathbb S^1}|v_p|^{p-3}
 \bigl((p-3)|\partial_t v_p|^2+(p-2)|\partial_\theta v_p|^2\bigr)\,\mathrm d\theta
 \geq\frac{1}{8\pi^2}f_p.
\end{equation}
\end{lem}
\begin{proof}
If $f_p(t)=0$, the assertion is trivial. Thus assume that $f_p(t)>0$.
Fix $t$ and define 
\[w(t,\theta)=|v_p(t,\theta)|^{(p-1)/2}.\]

{\bf Case A.}
\[
 \int_{\mathbb S^1}|\partial_\theta w|^2\,\mathrm d\theta
 \geq\frac{f_p}{16\pi^2p}.
\]
Since $p\int_{\mathbb S^1}w^2\,\mathrm d\theta=f_p$, for large $p$, we obtain
\[
 p(p-1)(p-2)\int_{\mathbb S^1}|v_p|^{p-3}|\partial_\theta v_p|^2\,\mathrm d\theta
 =\frac{4p(p-2)}{p-1}\int_{\mathbb S^1}|\partial_\theta w|^2\,\mathrm d\theta
 \geq\frac{f_p}{8\pi^2}.
\]

{\bf Case B.}
\[
 \int_{\mathbb S^1}|\partial_\theta w|^2\,\mathrm d\theta
 \leq\frac{f_p}{16\pi^2p}.
\]
Since $f_p>0$, Cauchy--Schwarz inequality gives
\[
 \min_{\mathbb S^1}w\geq\sqrt{\frac{f_p}{2\pi p}}
 -\left(2\pi\int_{\mathbb S^1}|\partial_\theta w|^2\,\mathrm d\theta\right)^{1/2}
 >\frac12\sqrt{\frac{f_p}{2\pi p}}.
\]
Using $|v_p|\leq1$ and \eqref{eq-no-ko-radial}, we obtain
\[
 \begin{aligned}
 p(p-1)(p-3)\int_{\mathbb S^1}|v_p|^{p-3}|\partial_t v_p|^2\,\mathrm d\theta
 &\geq p(p-1)(p-3)\frac{f_p}{8\pi p}\frac{\pi}{p^2}\\
 &=\frac{(p-1)(p-3)}{8p^2}f_p
 \geq\frac1{16}f_p\geq\frac{1}{8\pi^2}f_p.
 \end{aligned}
\]
This proves \eqref{eq-no-ko-positive}, including the case $f_p=0$. The argument applies also when $v_p$ has zeros, since $w\in C^1(\mathbb S^1)$ for $p>3$.
\end{proof}

By \eqref{eq-no-ko-ode} and Lemma~\ref{lem-no-ko-positive}, for large $p$ and $t\in[L_3, \log{\lambda_2}-\log{\lambda_1}-L_3]$,
\begin{equation}\label{eq-no-ko-linear}
 f_p''\geq\frac{1}{16\pi^2}f_p,
\end{equation}
Indeed, we have used that for $p$ sufficiently large,
\[8\gamma\leq\frac{1}{32\pi^2} \quad\text{ and }\quad \frac{8}{p-1}\leq\frac{1}{32\pi^2}.\]
\begin{proof}[Proof of Proposition~\ref{prop-4,18}]
Choose $R_1=e^{L_3}$. Then \eqref{eq-no-ko-linear} yields \eqref{eq-no-ko-linear-new}. 
By \eqref{eq-small-ODE}, 
\[0\leq f_p\leq16\pi\gamma.\]
A comparison argument using \eqref{eq-no-ko-linear} gives
\[
 f_p(t)\leq16\pi\gamma\left(e^{\frac{-t+L_3}{4\pi}}+e^{\frac{-\log{\lambda_2}+\log{\lambda_1}+L_3+t}{4\pi}}\right),
\]
for $t\in[L_3,\log{\lambda_2}-\log{\lambda_1}-L_3]$.
This, together with \eqref{eq-neck}, yield
\[
 \int_{\mathcal N_\nu(R)}V_p\,\mathrm dx
 \leq128\pi^2\gamma\left(\frac{e^{L_3}}{R}\right)^{\frac{1}{4\pi}},
\]
for $R\geq e^{L_3}$. 
Let us choose $L_{3,\nu}$ in Lemma \ref{lm-4-1} at node $\nu$. By Corollary~\ref{eq-tree-number}, we have
$\mathcal T$ is finite. Set
\[
 L_3^*:=\max_{\nu\in\mathcal T}L_{3,\nu}.
\]
Thus, for each $\nu\in\mathcal T$ and $p$ sufficiently large,
\[
 \max_{\nu\in\mathcal T}\int_{\mathcal N_\nu(R)}V_p\,\mathrm dx
 \leq 128\pi^2\gamma
       \left(\frac{e^{L_3^*}}{R}\right)^{\frac{1}{4\pi}}.
\]
Taking the upper limit as $p\to\infty$ and then letting $R\to\infty$
gives \eqref{eq-neck-no-mass}.
\end{proof}

\begin{coro}\label{coro:local-mass-identity}
Let $m$ be the concentration mass at $0$, and let $\mathcal T_{\operatorname{bubble}}$ be the set of non-null nodes of its tree $\mathcal{T}$. Then
\begin{equation}\label{eq-main-local-mass-identity}
    m=\sum_{\nu\in\mathcal T_{\operatorname{bubble}}}
                      \int_{\mathbb{R}^2}e^{W_\nu}\,\mathrm{d}x.
\end{equation}
In particular, $\mathcal T_{\operatorname{bubble}}$ is nonempty and $m\geq8\pi$.
\end{coro}
\begin{proof}

For each node $\nu$, put
\[
 \mathcal{B}_\nu:=B_R(0)\setminus
       \bigcup_{\eta\in\operatorname{Child}(\nu)}
                         B_{\frac1R}(x_{\nu,\eta}).
\]
By \eqref{eq-remain-domain=1}, for fixed sufficiently large $R$,
\[
 \lim_{p\to\infty}\sum_{\nu\in\mathcal T}
                     \int_{\mathcal D_\nu(R)}V_p\,\mathrm dx
 =\sum_{\nu\in\mathcal T_{\operatorname{bubble}}}
                     \int_{\mathcal{B}_\nu}e^{W_\nu}\,\mathrm dx.
\]
Combining \eqref{eq-tree-mass-decomposition} with
Proposition~\ref{prop-4,18}, we obtain
\[
 m=\lim_{R\to\infty}
     \sum_{\nu\in\mathcal T_{\operatorname{bubble}}}
                         \int_{\mathcal{B}_\nu}e^{W_\nu}\,\mathrm dx.
\]
Since $\mathcal{B}_\nu\to\mathbb R^2\setminus\mathcal X_\nu$,
by the monotone convergence theorem and Corollary \ref{eq-tree-bubble-count}, we obatin
\eqref{eq-main-local-mass-identity}. Corollary~\ref{tree-leaf} and
Lemma~\ref{bubble convergence} give a regular leaf of mass $8\pi$;
hence $\mathcal T_{\operatorname{bubble}}\neq\emptyset$ and $m\geq8\pi$.
\end{proof}

\begin{proof}[Proof of Theorem \ref{thm-main}]
Corollaries~\ref{cor-2-2} and~\ref{coro:global-density} give (i).

For (ii), fix $x_i\in\mathcal S$ and choose $R_i>0$ such that
\[\overline{B_{2R_i}(x_i)}\subset\Omega,\qquad
\overline{B_{2R_i}(x_i)}\cap\mathcal S=\{x_i\}. \]
Under $x=x_i+2R_i z$, we have
$\widetilde V_p(z)\,\mathrm{d}z=V_p(x)\,\mathrm{d}x$. Thus (i) gives
\[
 \widetilde V_p\,\mathrm{d}z
 \rightharpoonup (2R_i)^2 V_\infty(x_i+2R_i z)\,\mathrm{d}z
                 +m_i\delta_0
 \quad\text{in }B_1(0).
\]
By \eqref{mass bound cond}, we obtain
\[
 \limsup_{p\to\infty}\int_{B_1(0)}\widetilde V_p\,\mathrm{d}z
 =\limsup_{p\to\infty}\int_{B_{2R_i}(x_i)}V_p\,\mathrm{d}x
 \leq M.
\]
Fix $r\in(0,1)$. By Corollary~\ref{coro:global-density}, we have
\[V_p\to V_\infty,\]
where $x\in\overline{B_{2R_i}(x_i)}\setminus B_{2rR_i}(x_i)
 \subset\Omega\setminus\mathcal S$.
Hence,
\[
 \limsup_{p\to\infty}\sup_{B_1(0)\setminus B_r(0)}\widetilde V_p
 \leq (2R_i)^2
 \sup_{\overline{B_{2R_i}(x_i)}\setminus B_{2rR_i}(x_i)}V_\infty
 <+\infty.
\]

Thus,
Section~\ref{sec-bubble-tree} gives a finite bubble tree. Let
$U_{i1},\ldots,U_{iN_i}$ be the Liouville bubbles at its bubble nodes
given by Lemma~\ref{bubble convergence}. Corollary~\ref{coro:local-mass-identity}
gives
\[
 m_i=\sum_{j=1}^{N_i}\int_{\mathbb R^2}e^{U_{ij}}\,\mathrm{d}x.\qedhere
\]
\end{proof}

\section{\texorpdfstring{\for{toc}{Bubble Tree Identities and Applications}\except{toc}{{Bubble Tree  Identities and Applications}}}{Bubble Tree Identities and Applications}}\label{sec-local-maximum}
Let $\Omega\subset\mathbb{R}^2$ be a smooth bounded domain,
and $(u_p)$ be a sequence of solutions of the Dirichlet problem \eqref{eqn:solution to Dirichlet problem},
\[
 \begin{cases}
  -\Delta u_p=|u_p|^{p-1}u_p&\text{in }\Omega,\\
  u_p=0&\text{on }\partial\Omega,
 \end{cases}
\]
with the uniformly bounded energy condition \eqref{eq-scaled-energy-bound}
\[
 \limsup_{p\to\infty}p\int_\Omega|\nabla u_p|^2\,\mathrm{d}x
 =\limsup_{p\to\infty}\int_\Omega V_pu_p^2\,\mathrm{d}x
 \leq E<\infty,
 \qquad V_p:=p|u_p|^{p-1}.
\]
By H\"older's inequality, for all sufficiently large $p$,
\begin{equation}\label{eq-dirichlet-mass-bounds}
 \begin{aligned}
 \int_\Omega V_p\,\mathrm{d}x
 &\leq p^{\frac{2}{p+1}}
       \left(\int_\Omega V_pu_p^2\,\mathrm{d}x\right)^{\frac{p-1}{p+1}}
       |\Omega|^{\frac{2}{p+1}}\leq E+1,\\
 \int_\Omega V_p|u_p|\,\mathrm{d}x
 &\leq p^{\frac{1}{p+1}}
       \left(\int_\Omega V_pu_p^2\,\mathrm{d}x\right)^{\frac{p}{p+1}}
       |\Omega|^{\frac{1}{p+1}}\leq E+1.
 \end{aligned}
\end{equation}
Suppose that $x_0\in\Omega$ is the only concentration
point in $\overline\Omega$. After a translation, we may assume that $x_0=0$.

The bubble tree is constructed in Section~\ref{sec-bubble-tree}. Section~\ref{sec-no-neck} shows that the
mass on the neck domains tends to zero.
In this section, by Green's representation formula and the Pohozaev identity, we give necessary
conditions for a given tree.

\begin{lem}\label{lem-dirichlet-green-limit}
There exists $S\in\mathbb{R}$ such that $V_pu_p\,\mathrm{d}x\rightharpoonup S\delta_0$ and
\[
pu_p\to S G_\Omega(\cdot,0)
       \quad\text{in }C^1_{\mathrm{loc}}(\Omega\setminus\{0\}),
\]
where $G_\Omega$ is the Dirichlet Green function and
\[
 S=\lim_{r\to0}\lim_{p\to\infty}
       \int_{B_r(0)}V_pu_p\,\mathrm{d}x.
\]
Moreover, there exists a constant $C_6>1$, independent of $p$, such that
\begin{equation}\label{eq-u_p-bound-L-inf}
 \Vert u_p\Vert_{L^\infty(\Omega)}\leq C_6.
\end{equation}
\end{lem}
\begin{proof}
By \cite[Proposition~2.2(iii)--(iv)]{demarchis-ianni-pacella-2017},
\eqref{eq-u_p-bound-L-inf} holds and $V_pu_p$ is bounded in $L^1(\Omega)$.
Since $0$ is the only concentration point, 
\cite[Proposition~2.4 and Corollary~2.6]{demarchis-ianni-pacella-2017}
give
$V_pu_p\to0$ locally uniformly on $\overline\Omega\setminus\{0\}$.
Thus, $V_pu_p\,\mathrm{d}x\rightharpoonup S\delta_0$
with \[
 S=\lim_{r\to0}\lim_{p\to\infty}
       \int_{B_r(0)}V_pu_p\,\mathrm{d}x.
\]
This together with Green's representation, shows that for $x\in \Omega\setminus\{0\}$,
\[
 pu_p(x)
 =\int_\Omega G_\Omega(x,y)V_p(y)u_p(y)\,\mathrm{d}y+o(1)
 =SG_\Omega(x,0)+o(1).
\]
Similarly, we obtain $p\nabla u_p\to S\nabla G_\Omega(\cdot,0)$ in $C_{\mathrm{loc}}(\Omega\setminus\{0\})$.
\end{proof}

Let $\mathcal T$ be the selected finite tree as in Section~\ref{sec-bubble-tree}, and let
$\mathcal T_{\operatorname{bubble}}$ be the set of its bubble nodes. For each $\nu\in\mathcal T_{\operatorname{bubble}}$,
let $W_\nu$ be the limiting Liouville bubble defined in
Lemma \ref{bubble convergence} with the mass
\[
 m_{\nu}:=\int_{\mathbb{R}^2}e^{W_{\nu}}\,\mathrm{d}z
\]
and the sign $\sigma_{\nu}\in\{-1,1\}$. In particular,
every representative node belongs to $\mathcal T_{\operatorname{bubble}}$, $m_{\nu}\geq8\pi$,
and $m_{\nu}=8\pi$ at a leaf.

Choose $z_{\nu,p}\to z_{\nu}\notin\mathcal X_{\nu}$ and put
$y_{\nu,p}:=x_{\nu}+r_{\nu}z_{\nu,p}$.
By Lemma~\ref{bubble convergence},
\begin{equation}\label{eq-u-------}
 |u_p(y_{\nu,p})|
 =r_\nu^{-\frac{2}{p-1}}|\widehat u_{\nu,p}(z_{\nu,p})|,
 \qquad |\widehat u_{\nu,p}(z_{\nu,p})|\to1.
\end{equation}
where $\widehat{u}_{\nu,p}$ is defined in \eqref{eq-hat-u-v}. This, together with
$r_\nu\to0$ and \eqref{eq-u_p-bound-L-inf}, shows that
\begin{equation}\label{eq-node-amplitudes}
 r_{\nu}^{-\frac{2}{p-1}}\to A_{\nu}\in[1,C_6].
\end{equation}
Again by Lemma \ref{bubble convergence}, we have $u_p(y_{\nu,p})\to u_{\nu}$ and
\[
 u_p(x_{\nu}+r_{\nu} z)\to u_{\nu}
       \qquad\text{in }\,C_{\mathrm{loc}}(\mathbb{R}^2\setminus \mathcal X_{\nu}),\]
       where $u_{\nu}:=\sigma_{\nu} A_{\nu}$.
For any compact set $K_\nu\subset\mathbb R^2\setminus
\mathcal X_\nu$, by \eqref{eq-u-------} and \eqref{eq-node-amplitudes}, we may choose $z_{\nu,p}\in K_\nu$ such that
\[
 |u_p(x_\nu+r_\nu z_{\nu,p})|=\max_{z\in K_\nu}|u_p(x_\nu+r_\nu z)|
 \longrightarrow A_\nu.
\]
If a bubble node $\eta$ lies in the subtree rooted at
$\mu\in\operatorname{Child}(\nu)$, then \eqref{eq-tree-child-separation} gives
\[
 \frac{y_{\eta,p}-x_\nu}{r_\nu}
 =\frac{x_\mu-x_\nu}{r_\nu}+O\left(\frac{r_\mu}{r_\nu}\right)
 \longrightarrow z_{\nu,\mu}\in\mathcal X_\nu,
\]
which implies that $y_{\eta,p}\notin x_\nu+r_\nu K_\nu$ for large $p$.
For a null node $\eta$, choose a leaf $\ell$ in its subtree. By
\eqref{eq-tree-leaf-geometry}, $r_\eta\to0$, and \eqref{eq-node-amplitudes}, we have
\[
 \frac{\log r_\ell}{p}\leq\frac{\log r_\eta}{p}\leq0,
 \qquad
 \frac{\log r_\ell}{p}\longrightarrow-\frac12\log A_\ell.
\]
Since $\mathcal T$ is finite (Corollary~\ref{eq-tree-number}), we may assume, for each $\nu\in\mathcal T_{\operatorname{bubble}}$,
\[
 z_{\nu,p}\longrightarrow z_\nu\in K_\nu
\]
and define, for each $\eta\in\mathcal T$,
\[\ell_\eta:=\lim_{p\to\infty}\frac{\log r_\eta}{p}
 \in\left[-\frac12\log C_6,0\right].\]

\subsection{Necessary Conditions on the Bubble Tree}\label{subsec-chapter5-example}
To evaluate Green's representation formula at $y_{\nu,p}$, we first estimate the integrals over the neck domains and null domains. 
\begin{prop}\label{prop-logarithmic-remainder}
Let $\mathcal D_p\subset\Omega$ be measurable and $y_p\in\Omega$.
Fix $L>\frac12\log C_6$. There exists $C_7=C_7(L)>0$,
independent of $p$, $\mathcal D_p$, and $y_p$, such that
\begin{equation}\label{eq-bound-up-dis}
 \frac1p\int_{\mathcal D_p}
   \bigl|\log|x-y_p|\bigr|V_p|u_p|\,\mathrm{d}x
 \leq C_7\int_{\mathcal D_p}V_p\,\mathrm{d}x+o_p(1).
\end{equation}
The error is uniform in $\mathcal D_p$ and $y_p$.
In particular, if $\mathcal E_\eta(R)$ is a neck domain
$\mathcal N_\eta(R)$ or a null domain $\mathcal D_\eta(R)$, then
for every $y_{\nu,p}$,
\begin{equation}\label{eq-zero-int}
 \lim_{R\to\infty}\limsup_{p\to\infty}
 \left|\int_{\mathcal E_\eta(R)}
   \log|x-y_{\nu,p}|\frac{V_p}{p}u_p\,\mathrm{d}x\right|=0.
\end{equation}
\end{prop}
\begin{proof}
Since $\Omega$ is bounded, we have
\[\bigl|\log|x-y_p|\bigr|\leq Lp+C_\Omega,\]
on
$\mathcal D_p\setminus B_{e^{-Lp}}(y_p)$. Thus
\[
 \frac1p\int_{\mathcal D_p\setminus B_{e^{-Lp}}(y_p)}
   \bigl|\log|x-y_p|\bigr|V_p|u_p|\,\mathrm{d}x
 \leq C_6\left(L+\frac{C_\Omega}{p}\right)
      \int_{\mathcal D_p}V_p\,\mathrm{d}x.
\]
Since $V_p|u_p|=p|u_p|^p\leq pC_6^p$, we also have
\[
 \begin{aligned}
 \frac1p\int_{\mathcal D_p\cap B_p}
   \bigl|\log|x-y_p|\bigr|V_p|u_p|\,\mathrm{d}x
 &\leq 2\pi C_6^p\int_0^{e^{-Lp}}s|\log s|\,\mathrm{d}s\\
 &\leq C(Lp+1)e^{-(2L-\log C_6)p}\longrightarrow0 .
 \end{aligned}
\]
This proves \eqref{eq-bound-up-dis}. The vanishing in
\eqref{eq-zero-int} follows from \eqref{eq-neck-no-mass} and
Definition~\ref{def-bubble-null-domains}.
\end{proof}

For distinct nodes $\eta,\nu\in\mathcal T$, let $\eta\wedge\nu$
denote their last common ancestor. Fix distinct bubble nodes $\eta,\nu$
and put $a:=\eta\wedge\nu$. For
$\kappa\in\{\eta,\nu\}\setminus\{a\}$, let $\chi_\kappa$ be the
child of $a$ on the path to $\kappa$. By
\eqref{eq-tree-child-separation} and the definition of the points
$y_{\kappa,p}$,
\[
 \frac{y_{\eta,p}-y_{\nu,p}}{r_a}\longrightarrow
 \begin{cases}
 z_\eta-z_{a,\chi_\nu}, & a=\eta,\\
 z_{a,\chi_\eta}-z_\nu, & a=\nu,\\
 z_{a,\chi_\eta}-z_{a,\chi_\nu}, & a\notin\{\eta,\nu\}.
 \end{cases}
\]
These limits are nonzero by the choice of $z_\eta,z_\nu$ and the
distinct child limits in Lemma~\ref{scale-inf}. Since the tree is
finite, there exist $C_{sma}>0$ and $C_{lar}\geq1$ such that,
for all distinct bubble nodes and all sufficiently large $p$,
\begin{equation}\label{eq-dist-small-not-0}
 C_{sma}r_{\eta\wedge\nu}\leq |y_{\eta,p}-y_{\nu,p}|
 \leq C_{lar}r_{\eta\wedge\nu}.
\end{equation}
Thus the limits
\[
 \operatorname{dist}(\eta,\nu):=\lim_{p\to\infty}
       \frac{\log|y_{\eta,p}-y_{\nu,p}|}{p}
       =\ell_{\eta\wedge\nu},\qquad\eta\neq\nu,
\]
exist and satisfy $\operatorname{dist}(\eta,\nu)
=\operatorname{dist}(\nu,\eta)$.

\begin{prop}\label{prop-bubble-logarithmic-integrals}
Let $y_{\nu,p}=x_\nu+r_\nu z_{\nu,p}$ with
$z_{\nu,p}\to z_\nu\notin\mathcal X_\nu$.
For $\eta,\nu\in\mathcal T_{\operatorname{bubble}}$,
\[
 \lim_{R\to\infty}\lim_{p\to\infty}
       \int_{\mathcal B_{\eta}(R)}
       \log|x-y_{\nu,p}|\frac{V_p(x)}{p}u_p(x)\,\mathrm{d}x
 =\begin{cases}
  -\frac{1}{2}u_{\nu} m_{\nu}\log A_{\nu},&\eta=\nu,\\
  u_{\eta} m_{\eta} \operatorname{dist}(\eta,\nu),&\eta\neq\nu.
 \end{cases}
\]
Consequently, Green's representation formula at $y_{\nu,p}$ gives
\begin{equation}\label{eq-node-green-identities}
 u_{\nu}=\frac{u_{\nu} m_{\nu}}{4\pi}\log A_{\nu}
       -\frac{1}{2\pi}\sum_{\substack{\eta\in\mathcal T_{\operatorname{bubble}}\\
                                      \eta\neq\nu}}
               u_{\eta} m_{\eta} \operatorname{dist}(\eta,\nu).
\end{equation}
\end{prop}
\begin{proof}
Recall 
$\widehat V_{\eta,p}(z):=r_{\eta}^2V_p(x_{\eta}+r_{\eta} z)$ defined in \eqref{eq-hat-u-v}.
For fixed sufficiently large $R$, let us denote
\[
 C_\eta(R):=B_R(0)\setminus
   \bigcup_{\mu\in\operatorname{Child}(\eta)}
          B_{1/R}(z_{\eta,\mu}).
\]
On the compact set containing the rescaled domains in
\eqref{eq-remain-domain=1}, Lemma~\ref{bubble convergence} and
\eqref{eq-node-amplitudes} give uniform convergence of $v_{\eta,p}$
to $u_\eta$. Hence \eqref{eq-remain-domain=1} also gives
\begin{equation}\label{eq-fixed-bubble-signed-mass}
 \int_{\mathcal B_\eta(R)}V_pu_p^k\,\mathrm{d}x
 \longrightarrow u_\eta^k\int_{C_\eta(R)}e^{W_\eta}\,\mathrm{d}z,
 \qquad k=1,2 .
\end{equation}

For $\eta=\nu$, the change of variables gives
\[
 \begin{aligned}
 \int_{\mathcal B_{\nu}(R)}\log|x-y_{\nu,p}|
                       \frac{V_p}{p}u_p\,\mathrm{d}x
 ={}&\frac{\log r_{\nu}}{p}
               \int_{\mathcal B_{\nu}(R)}V_pu_p\,\mathrm{d}x\\
 &+\frac{1}{p}\int_{\frac{\mathcal B_{\nu}(R)-x_{\nu}}{r_{\nu}}}
         \log|z-z_{\nu,p}|\,\widehat V_{\nu,p}(z)v_{\nu,p}(z)\,\mathrm{d}z,
 \end{aligned}
\]
where $v_{\eta,p}(z):=u_p(x_{\eta}+r_{\eta} z)$.
By \eqref{eq-w-bbbbond}, \eqref{eq-u_p-bound-L-inf}, and
local integrability of the logarithmic kernel, we have
\[
 \frac1p\int_{(\mathcal B_\nu(R)-x_\nu)/r_\nu}
     \bigl|\log|z-z_{\nu,p}|\bigr|\,\widehat V_{\nu,p}|v_{\nu,p}|
       \,\mathrm{d}z
 \leq\frac{C_R}{p}\longrightarrow0.
\]
By \eqref{eq-node-amplitudes} and \eqref{eq-fixed-bubble-signed-mass}, we obtain
\[
 \begin{aligned}
 \lim_{p\to\infty}\int_{\mathcal B_\nu(R)}
       \log|x-y_{\nu,p}|\frac{V_p}{p}u_p\,\mathrm{d}x
 &=-\frac12u_\nu\log A_\nu
                \int_{C_\nu(R)}e^{W_\nu}\,\mathrm{d}z\\
 &\longrightarrow-\frac12u_\nu m_\nu\log A_\nu,
                  \qquad R\to\infty.
 \end{aligned}
\]

For $\eta\ne\nu$, \eqref{eq-tree-child-separation} and
\eqref{eq-dist-small-not-0} give
\[\begin{cases}
    |y_{\eta,p}-y_{\nu,p}|\sim r_\eta,&\eta=\eta\wedge\nu,\\
    r_\eta=o(|y_{\eta,p}-y_{\nu,p}|),&\eta\neq\eta\wedge\nu.
\end{cases}\] 
In the first case the deleted child ball in
\eqref{eq-tree-domains} gives 
\[|x-y_{\nu,p}|\geq r_\eta/(2R) \qquad\text{on }\,\,\mathcal B_\eta(R),\] for all large $p$.
Since $|x-y_{\eta,p}|\leq C_R r_\eta$ on $\mathcal B_\eta(R)$, 
\[
 C_R^{-1}\leq\frac{|x-y_{\nu,p}|}{|y_{\eta,p}-y_{\nu,p}|}\leq C_R,
 \qquad x\in\mathcal B_\eta(R).
\]
Taking logarithms and using \eqref{eq-dirichlet-mass-bounds} and
\eqref{eq-fixed-bubble-signed-mass} gives
\[
 \begin{aligned}
 \int_{\mathcal B_\eta(R)}\log|x-y_{\nu,p}|
                         \frac{V_p}{p}u_p\,\mathrm{d}x
 &=\frac{\log{|y_{\eta,p}-y_{\nu,p}|}}{p}\int_{\mathcal B_\eta(R)}V_pu_p\,\mathrm{d}x
      +O_R(p^{-1})\\
 &\longrightarrow u_\eta\operatorname{dist}(\eta,\nu)
           \int_{C_\eta(R)}e^{W_\eta}\,\mathrm{d}z.
 \end{aligned}
\]
Letting $R\to\infty$ proves the formula for $\eta\neq\nu$.

 By Lemma~\ref{lem-dirichlet-green-limit} $V_pu_p\to 0$ on $\overline\Omega\setminus\{0\}$.
This, together with 
\[V_p=p^{\frac1p}|V_pu_p|^{\frac{p-1}{p}}\] implies that $V_p\to0$ uniformly
outside each fixed disk about $0$. Thus, $\int_\Omega V_p\,\mathrm{d}x\to m$. By the disjointness of
the bubble domains, \eqref{eq-remain-domain=1} and
\eqref{eq-main-local-mass-identity} yeild
\begin{equation}\label{eq-complete-tree-remainder}
 \lim_{R\to\infty}\limsup_{p\to\infty}
 \int_{\Omega\setminus
       \bigcup_{\eta\in\mathcal T_{\operatorname{bubble}}}\mathcal B_\eta(R)}
       V_p\,\mathrm{d}x
 =m-\sum_{\eta\in\mathcal T_{\operatorname{bubble}}}m_\eta=0.
\end{equation}
Proposition \ref{prop-logarithmic-remainder} gives
\[
 \lim_{R\to\infty}\limsup_{p\to\infty}
 \frac1p\int_{\Omega\setminus
       \bigcup_{\eta\in\mathcal T_{\operatorname{bubble}}}\mathcal B_\eta(R)}
       |\log|x-y_{\nu,p}||V_p|u_p|\,\mathrm{d}x=0.
\]
Write
\[
 G_\Omega(x,y)=-\frac{1}{2\pi}\log|x-y|+H_\Omega(x,y).
\]
For $x\in B_r(0)$ with $r\in(0,1)$, we have
\begin{equation}\label{eq-green-regular-part-bound}
 \sup_{y\in\Omega}\left(|H_\Omega(x,y)|+|\nabla_xH_\Omega(x,y)|\right)
 \leq C .
\end{equation}
In particular, \eqref{eq-dirichlet-mass-bounds} yields
\[
 \left|\frac1p\int_\Omega H_\Omega(y_{\nu,p},x)V_pu_p\,\mathrm{d}x\right|
 \leq\frac Cp\int_\Omega V_p|u_p|\,\mathrm{d}x=O(p^{-1}).
\]
Green's representation formula now yields
\[
 \begin{aligned}
 u_p(y_{\nu,p})
 &=-\frac1{2\pi p}\int_\Omega
       \log|x-y_{\nu,p}|V_pu_p\,\mathrm{d}x+O(p^{-1})\\
 &\longrightarrow\frac{u_\nu m_\nu}{4\pi}\log A_\nu
    -\frac1{2\pi}\sum_{\eta\neq\nu}
          u_\eta m_\eta\operatorname{dist}(\eta,\nu).
 \end{aligned}
\]
Together with \eqref{eq-node-amplitudes}, this proves
\eqref{eq-node-green-identities}.
\end{proof}

\begin{prop}\label{energy-used-1}
For every bubble node $\nu$,
\[
 \begin{aligned}
 &\lim_{R\to\infty}\lim_{p\to\infty}
        \int_{\mathcal B_{\nu}(R)}V_pu_p\,\mathrm{d}x=u_{\nu} m_{\nu},\\
 &\lim_{R\to\infty}\lim_{p\to\infty}
        \int_{\mathcal B_{\nu}(R)}V_pu_p^2\,\mathrm{d}x=u_{\nu}^2m_{\nu}.
 \end{aligned}
\]
Both integrals tend to zero on every neck domain and every null domain as $p\to\infty$ and then $R\to\infty$. In particular,
\begin{equation}\label{eq-tree-total-weighted-masses}
 S=\sum_{\nu\in\mathcal T_{\operatorname{bubble}}}u_{\nu} m_{\nu},
 \qquad Q:=\lim_{p\to\infty}p\int_{\Omega}|u_p|^{p+1}\,\mathrm{d}x
       =\sum_{\nu\in\mathcal T_{\operatorname{bubble}}}u_{\nu}^2m_{\nu}.
\end{equation}
\end{prop}
\begin{proof}
Letting $R\to\infty$ in \eqref{eq-fixed-bubble-signed-mass} and using
$m_\nu=\int_{\mathbb R^2}e^{W_\nu}\,\mathrm{d}z$ gives the bubble limits.
By \eqref{eq-u_p-bound-L-inf}, for every measurable
$\mathcal A_p\subset\Omega$,
\[
 \left|\int_{\mathcal A_p}V_pu_p^k\,\mathrm{d}x\right|
 \leq C_6^k\int_{\mathcal A_p}V_p\,\mathrm{d}x,\qquad k=1,2.
\]
The neck and null contributions vanish by \eqref{eq-neck-no-mass}
and Definition~\ref{def-bubble-null-domains}. Applying the same bound
to the complement of all bubble domains and using
\eqref{eq-complete-tree-remainder} proves
\eqref{eq-tree-total-weighted-masses}.
\end{proof}

\begin{coro}\label{coro-global-weighted-pohozaev}
The total signed mass and energy satisfy
\begin{equation}\label{eq-global-weighted-pohozaev}
 \left(\sum_{\nu\in\mathcal T_{\operatorname{bubble}}}u_{\nu} m_{\nu}\right)^2
       =8\pi\sum_{\nu\in\mathcal T_{\operatorname{bubble}}}u_{\nu}^2m_{\nu}.
\end{equation}
\end{coro}
\begin{proof}
Choose $\overline{B_\rho(0)}\subset\Omega$. Multiplying the identity in Lemma~\ref{Pohozaev identity} by $p^2$, we obtain
\[
 \begin{aligned}
 \frac{2p^2}{p+1}\int_{B_\rho(0)}|u_p|^{p+1}\,\mathrm{d}x
 ={}&\rho\int_{\partial B_\rho(0)}
       \left((\partial_{\vec{n}}(pu_p))^2
                    -\frac12|\nabla(pu_p)|^2\right)\,\mathrm{d}s\\
 &+\frac{p^2\rho}{p+1}\int_{\partial B_\rho(0)}
                          |u_p|^{p+1}\,\mathrm{d}s.
 \end{aligned}
\]
For fixed $\rho$, Lemma \ref{lem-dirichlet-green-limit} gives
\[
 \frac{p^2\rho}{p+1}\int_{\partial B_\rho(0)}|u_p|^{p+1}\,\mathrm{d}s
 \leq C_\rho p\left(\frac{C_\rho}{p}\right)^{p+1}\to0.
\]
By Proposition \ref{energy-used-1} and the $C^1$ convergence on
$\partial B_\rho(0)$, we obtain
\[
 2Q=\rho\int_{\partial B_\rho(0)}
       \left((\partial_{\vec{n}}(SG_\Omega))^2
                      -\frac12|\nabla(SG_\Omega)|^2\right)\,\mathrm{d}s.
\]
As $\rho\to0$,
\[
 \nabla(SG_\Omega(x,0))=-\frac{S}{2\pi}\frac{x}{|x|^2}+O(1),
\]
and hence
\[
 2Q=\rho\int_{\partial B_\rho(0)}
       \frac{S^2}{8\pi^2\rho^2}\,\mathrm{d}s+O(\rho)
     =\frac{S^2}{4\pi}+O(\rho).
\]
Letting $\rho\to0$ proves \eqref{eq-global-weighted-pohozaev}.
\end{proof}

For a node $\eta$, let $\mathcal T_{\operatorname{bubble}}(\eta)$ consist of all
bubble nodes in its subtree, including $\eta$ when it is a bubble, and set
\[
 S_{\eta}:=\sum_{\nu\in\mathcal T_{\operatorname{bubble}}(\eta)}u_{\nu} m_{\nu},
 \qquad Q_{\eta}:=\sum_{\nu\in\mathcal T_{\operatorname{bubble}}(\eta)}u_{\nu}^2m_{\nu}.
\]
\begin{lem}\label{lem-subtree-weighted-pohozaev}
For every node $\eta\in\mathcal T$,
\begin{equation}\label{eq-subtree-weighted-pohozaev}
 S_{\eta}^2=8\pi Q_{\eta}.
\end{equation}
If its parent $a:=\pi(\eta)$ is a bubble node, then
the singular coefficient of $W_a$ at $z_{a,\eta}$ is
\begin{equation}\label{eq-parent-singular-weight}
 \alpha_{a,\eta}=-\frac{S_{\eta}}{u_a}.
\end{equation}
\end{lem}
\begin{proof}
At the root, the identity follows from \eqref{eq-global-weighted-pohozaev}. Fix a node $\eta$ other than the root and write $a:=\pi(\eta)$,
$\zeta_p:=(x_{\eta}-x_a)/r_a\to\zeta:=z_{a,\eta}$.
Set
\[
 \begin{aligned}
 &v_p(z):=u_p(x_a+r_a z),\qquad
   \widehat V_p(z):=r_a^2V_p(x_a+r_a z).
 \end{aligned}
\]
By \eqref{eq-dirichlet-mass-bounds} and \eqref{eq-u_p-bound-L-inf}, we have
\[
 \int_{\frac{\Omega-x_a}{r_a}}\bigl(|\widehat V_pv_p|+\widehat V_pv_p^2\bigr)\,\mathrm{d}z
 =\int_\Omega V_p(|u_p|+u_p^2)\,\mathrm{d}x\leq C.
\]

{\bf Claim.}\quad If $a$ is bubble, one has
\begin{equation}\label{eq-parent-weighted-measures}
 \begin{aligned}
 \widehat V_pv_p\,\mathrm{d}z
      &\rightharpoonup u_ae^{W_a}\,\mathrm{d}z
          +\sum_{\xi\in\operatorname{Child}(a)}S_\xi\delta_{z_{a,\xi}},\\
 \widehat V_pv_p^2\,\mathrm{d}z
      &\rightharpoonup u_a^2e^{W_a}\,\mathrm{d}z
          +\sum_{\xi\in\operatorname{Child}(a)}Q_\xi\delta_{z_{a,\xi}}.
 \end{aligned}
\end{equation}

Fix $\varphi\in C_c(\mathbb R^2)$ and sufficiently large $R$.
For each $\xi\in\operatorname{Child}(a)$ and
$\nu\in\mathcal T_{\operatorname{bubble}}(\xi)$,
\eqref{eq-tree-child-separation} and \eqref{eq-tree-domains} give
\[
 \sup_{x\in\mathcal B_\nu(R)}
     \left|\frac{x-x_a}{r_a}-z_{a,\xi}\right|
 \leq\left|\frac{x_\xi-x_a}{r_a}-z_{a,\xi}\right|
      +\frac{|x_\nu-x_\xi|+Rr_\nu}{r_a}\longrightarrow0 .
\]
By $\varphi\in C_c(\mathbb R^2)$ and
\eqref{eq-fixed-bubble-signed-mass}, we obtain for $k=1,2$,
\[
 \int_{\mathcal B_\nu(R)}
   \varphi\left(\frac{x-x_a}{r_a}\right)V_pu_p^k\,\mathrm{d}x
 \longrightarrow
 \varphi(z_{a,\xi})u_\nu^k\int_{C_\nu(R)}e^{W_\nu}\,\mathrm{d}z .
\]
If $a$ is a bubble, \eqref{eq-remain-domain=1}, together with
Lemma~\ref{bubble convergence} and \eqref{eq-node-amplitudes}, shows
\[
 \int_{\mathcal B_a(R)}
   \varphi\left(\frac{x-x_a}{r_a}\right)V_pu_p^k\,\mathrm{d}x
 \longrightarrow u_a^k\int_{C_a(R)}\varphi e^{W_a}\,\mathrm{d}z,
 \qquad k=1,2.
\]
For $\nu\in\mathcal T_{\operatorname{bubble}}\setminus
\mathcal T_{\operatorname{bubble}}(a)$,
\eqref{eq-tree-domains} and \eqref{eq-tree-child-separation} give
\[
 \inf_{x\in\mathcal B_\nu(R)}\frac{|x-x_a|}{r_a}
 \longrightarrow\infty .
\]
If $\nu$ is an ancestor of $a$, the deleted child ball gives
\[|x-x_a|\geq \frac{r_\nu}{2R}\qquad\text{on }\,\,\mathcal B_\nu(R)\] 
Otherwise, the distinct child limits give a lower bound proportional
to the scale of the last common ancestor of $\nu$ and $a$.
In both cases, \eqref{eq-tree-child-separation} gives the divergence.
Consequently,
\[
 \left(\frac{\mathcal B_\nu(R)-x_a}{r_a}\right)
     \cap\operatorname{supp}\varphi=\varnothing
\]for all large $p$.
For the remaining integral, \eqref{eq-u_p-bound-L-inf} gives
\[
 \left|\int_{\Omega\setminus
       \bigcup_{\nu\in\mathcal T_{\operatorname{bubble}}}\mathcal B_\nu(R)}
       \varphi\left(\frac{x-x_a}{r_a}\right)V_pu_p^k\,\mathrm{d}x\right|
 \leq C_6^k\|\varphi\|_\infty
      \int_{\Omega\setminus
       \bigcup_{\nu\in\mathcal T_{\operatorname{bubble}}}\mathcal B_\nu(R)}
          V_p\,\mathrm{d}x.
\]
By \eqref{eq-complete-tree-remainder}, the last bound tends to zero
as $p\to\infty$ and then $R\to\infty$. Summing the preceding limits gives
\eqref{eq-parent-weighted-measures}, including the case of a null node $a$.

Differentiating Green's representation and using
\eqref{eq-green-regular-part-bound} and \eqref{eq-dirichlet-mass-bounds},
we obtain
\begin{equation}\label{eq-parent-green-gradient}
 \nabla(pv_p)(z)=-\frac{1}{2\pi}
       \int_{\mathbb R^2}\frac{z-w}{|z-w|^2}
          \widehat V_p(w)v_p(w)\,\mathrm{d}w+O(r_a),
\end{equation}
where $z\in \frac{\Omega-x_a}{r_a}$. 
Fix a compact subset $\mathcal{K}\subset\mathbb R^2\setminus\mathcal X_a$ contained
in $B_{K_0}(0)$ and choose $\varepsilon>0$ less than half its distance
from $\mathcal X_a$. 
For $|z|\leq K_0$ and $K>2K_0$, we have
\begin{equation}\label{eq-parent-gradient-tail}
 \left|\int_{|w|>K}\frac{z-w}{|z-w|^2}
       \widehat V_p(w)v_p(w)\,\mathrm{d}w\right|
 \leq\frac{2}{K}\int_{\mathbb R^2}|\widehat V_pv_p|\,\mathrm{d}w\leq\frac{C}{K}.
\end{equation}
For $z$ in the chosen compact set, \eqref{eq-w-bbbbond} and
\eqref{eq-u_p-bound-L-inf} give
\[
 \left|\int_{|w-z|<\varepsilon}\frac{z-w}{|z-w|^2}
        \widehat V_p(w)v_p(w)\,\mathrm{d}w\right|
 \leq C\int_{B_\varepsilon(z)}\frac{\mathrm{d}w}{|z-w|}
 =2\pi C\varepsilon .
\]
Choose $K>2K_0$ such that $\mathcal X_a\subset B_K(0)$, and let
$\varphi\in C_c^\infty(B_{2K}(0))$ satisfy
$0\leq\varphi\leq1$ and $\varphi=1$ on $B_K(0)$.
For $|z|\leq K_0$ and $w\neq z$, we have
\[
 \left|\frac{z-w}{|z-w|^2}
 -\frac{(z-w)\varphi(w)}{\max\{|z-w|^2,\varepsilon^2\}}\right|
 \leq
 \frac{\boldsymbol{1}_{\{|w-z|<\varepsilon\}}}{|z-w|}
 +\frac{2}{K}\boldsymbol{1}_{\{|w|>K\}}.
\]
For fixed $\varepsilon$ and $K$, we also have
\[
 \sup_{w\in\mathbb R^2}
 \left|
 \frac{(z-w)\varphi(w)}{\max\{|z-w|^2,\varepsilon^2\}}
 -\frac{(z'-w)\varphi(w)}{\max\{|z'-w|^2,\varepsilon^2\}}
 \right|
 \leq \frac{|z-z'|}{\varepsilon^2}.
\]
By the first line of (5.16), the preceding estimate, and
$\int_{\mathbb R^2}|\widehat V_pv_p|\,dw\leq C$, we obtain
\[ \begin{aligned}
 \lim_{p\to\infty}\sup_{z\in\mathcal{K}}
 &\left|
 \int_{\mathbb R^2}
 \frac{(z-w)\varphi(w)}{\max\{|z-w|^2,\varepsilon^2\}}
 \widehat V_p(w)v_p(w)\,\mathrm{d}w\right.\\
 &\left.-\int_{\mathbb R^2}
 \frac{(z-w)\varphi(w)}{\max\{|z-w|^2,\varepsilon^2\}}e^{W_a(w)}u_a(w) \,\mathrm{d}w-\sum_{\xi\in\operatorname{Child}(a)}
 S_\xi\frac{z-z_{a,\xi}}{|z-z_{a,\xi}|^2}
 \right|=0.
\end{aligned}
\]
The estimates in (5.18) and over $B_\varepsilon(z)$ also hold with
$\widehat V_pv_p$ replaced by $u_a e^{W_a}$.
Combining these estimates with (5.17) and the preceding convergence,
we obtain
\[
 \limsup_{p\to\infty}\sup_{z\in \mathcal{K}}|\nabla(pv_p)(z)-D_a(z)|
 \leq C\varepsilon+\frac{C}{K},
\]
 where 
\[
D_a(z):=-\frac{1}{2\pi}\biggl(
 u_a\int_{\mathbb R^2}\frac{z-w}{|z-w|^2}e^{W_a(w)}\,\mathrm{d}w+\sum_{\xi\in\operatorname{Child}(a)}
        S_\xi\frac{z-z_{a,\xi}}{|z-z_{a,\xi}|^2}\biggr).
\]
Letting
$\varepsilon\to0$ and $K\to\infty$ yields
\begin{equation}\label{eq-parent-gradient-limit}
 \nabla(pv_p)\to D_a
\end{equation}
locally uniformly on
$\mathbb R^2\setminus\mathcal X_a$.

Choose $\rho_0>0$ so small that
$\overline{B_{2\rho_0}(\zeta)}\cap\mathcal X_a=\{\zeta\}$
and $e^{W_a}$ is bounded on $B_{2\rho_0}(\zeta)$ by
\eqref{app:singular-asymptotic} when $a$ is a bubble.
If $a$ is a bubble, then $e^{W_a}\in L^1(\mathbb R^2)$, and splitting
the integral at $B_{2\rho_0}(\zeta)$ gives
\[
 \begin{aligned}
 \sup_{z\in B_{\rho_0}(\zeta)}
 \left|\int_{\mathbb R^2}\frac{z-w}{|z-w|^2}e^{W_a(w)}\,\mathrm{d}w\right|
 &\leq 6\pi\rho_0\|e^{W_a}\|_{L^\infty(B_{2\rho_0}(\zeta))}+\frac{1}{\rho_0}\|e^{W_a}\|_{L^1(\mathbb R^2)}.
 \end{aligned}
\]
The terms with $\xi\ne\eta$ in the definition of $D_a$ are bounded
near $\zeta$. Therefore,
\begin{equation}\label{eq-child-gradient-asymptotic}
 D_a(z)=-\frac{S_\eta}{2\pi}\frac{z-\zeta}{|z-\zeta|^2}+O(1)
       \qquad\text{as }z\to\zeta.
\end{equation}
Fix $0<\rho<\rho_0$, the Pohozaev identity to $v_p$
on $B_\rho(\zeta_p)$ yeilds
\[
 \begin{aligned}
 \frac{2p}{p+1}\int_{B_\rho(\zeta_p)}\widehat V_pv_p^2\,\mathrm{d}z
 ={}&\rho\int_{\partial B_\rho(\zeta_p)}
       \left((\partial_{\vec{n}}(pv_p))^2
                        -\frac{1}{2}|\nabla(pv_p)|^2\right)\,\mathrm{d}s\\
 &+\frac{p\rho}{p+1}\int_{\partial B_\rho(\zeta_p)}
                                  \widehat V_pv_p^2\,\mathrm{d}s.
 \end{aligned}
\]
Since $\widehat V_pv_p^2\geq0$ and $\zeta_p\to\zeta$, by
\eqref{eq-parent-weighted-measures}, we have
\begin{equation}\label{eq-******}
    \int_{B_\rho(\zeta_p)}\widehat V_pv_p^2\,\mathrm{d}z
 \longrightarrow Q_\eta+u_a^2\int_{B_\rho(\zeta)}e^{W_a}\,\mathrm{d}z.
\end{equation}
Using \eqref{eq-parent-weighted-measures}, \eqref{eq-parent-gradient-limit} and \eqref{eq-******}, we obtain
\[2\left(Q_{\eta}+u_a^2\int_{B_\rho(\zeta)}e^{W_a}\,\mathrm{d}z\right)
 =\rho\int_{\partial B_\rho(\zeta)}
       \left((D_a\cdot\vec{n})^2-\frac{1}{2}|D_a|^2\right)\,\mathrm{d}s
 +\rho u_a^2\int_{\partial B_\rho(\zeta)}e^{W_a}\,\mathrm{d}s.
\]
If $a$ is a bubble, the bound for $e^{W_a}$ on $B_{2\rho_0}(\zeta)$ gives
\[
 \int_{B_\rho(\zeta)}e^{W_a}\,\mathrm{d}z
 +\rho\int_{\partial B_\rho(\zeta)}e^{W_a}\,\mathrm{d}s
 =O(\rho^2).
\]
Combining this estimate with \eqref{eq-child-gradient-asymptotic} gives
\[
 2Q_\eta+o_\rho(1)
 =\rho\int_{\partial B_\rho(\zeta)}
       \left(\frac{S_\eta^2}{8\pi^2\rho^2}
                     +O(\rho^{-1})\right)\,\mathrm{d}s
 =\frac{S_\eta^2}{4\pi}+O(\rho).
\]
Letting $\rho\to0$ proves \eqref{eq-subtree-weighted-pohozaev}.

Finally, if $a$ is a bubble, Lemma \ref{bubble convergence} and
\eqref{eq-node-amplitudes} give
\[
 \nabla W_a=\frac{1}{u_a}D_a
       \quad\text{on }\mathbb{R}^2\setminus \mathcal X_a.
\]
Thus \eqref{eq-child-gradient-asymptotic} and
\eqref{eq-tree-limit-equation} give
\[
 \frac{S_\eta}{u_a}
 =\lim_{\rho\to0}-\int_{\partial B_\rho(\zeta)}
                           \partial_{\vec{n}} W_a\,\mathrm{d}s=\lim_{\rho\to0}\left(\int_{B_\rho(\zeta)}e^{W_a}\,\mathrm{d}z
                                      -\alpha_{a,\eta}\right)
 =-\alpha_{a,\eta}.
\]
This proves \eqref{eq-parent-singular-weight}.
\end{proof}

We can now complete the proof of Theorem~\ref{thm-dirichlet-tree-conditions}.

\begin{proof}[Proof of Theorem~\ref{thm-dirichlet-tree-conditions}]
The three identities follow from \eqref{eq-node-green-identities},
\eqref{eq-global-weighted-pohozaev}, and
\eqref{eq-subtree-weighted-pohozaev}, respectively, with the definitions
of $S_\eta$ and $Q_\eta$ in the last identity.
\end{proof}

We next apply these identities to a node and its children.

\newtheorem{cororevised}[thm]{Corollary}
\begin{cororevised}\label{prop-dirichlet-tree-constraints}
If $\eta$ is a bubble node, then
\begin{equation}\label{eq-bubble-outward-mass}
 m_\eta-\sum_{\xi\in\operatorname{Child}(\eta)}\alpha_{\eta,\xi}>4\pi.
\end{equation}
Moreover, $\operatorname{sgn}S_\eta=\sigma_\eta$, while
$\operatorname{sgn}S_\xi=-\sigma_\eta$ for every child $\xi$.
A bubble node and any child that is also a bubble therefore have opposite signs.
\end{cororevised}
\begin{proof}
For any node $\nu$, Corollary~\ref{tree-leaf} and
Lemma~\ref{bubble convergence} give a regular leaf $\ell$
in its subtree. Hence $Q_\nu\geq u_\ell^2m_\ell=8\pi A_\ell^2>0$,
so $S_\nu\ne0$ by \eqref{eq-subtree-weighted-pohozaev}.

For $r$ sufficiently large that $B_r(0)$ contains $\mathcal X_\eta$,
integrating \eqref{eq-tree-limit-equation} gives
\[
 \begin{aligned}
 -2\pi r\frac{\mathrm{d}}{\mathrm{d}r}
   \left(\frac{1}{2\pi r}\int_{\partial B_r(0)}W_\eta\,\mathrm{d}s\right)
 &=\int_{B_r(0)}e^{W_\eta}\,\mathrm{d}z
    -\sum_{\xi\in\operatorname{Child}(\eta)}\alpha_{\eta,\xi}\\
 &\leq m_\eta-\sum_{\xi\in\operatorname{Child}(\eta)}\alpha_{\eta,\xi}.
 \end{aligned}
\]
If \eqref{eq-bubble-outward-mass} failed, integration from a fixed
sufficiently large $R$ to $r\geq R$ would give
\[
 \frac{1}{2\pi r}\int_{\partial B_r(0)}W_\eta\,\mathrm{d}s
 \geq \frac{1}{2\pi R}\int_{\partial B_R(0)}W_\eta\,\mathrm{d}s
       -2\log(\frac{r}{R})\geq -C-2\log r .
\]
Jensen's inequality and integration in $r$ then yield
\[
 \int_{\mathbb R^2}e^{W_\eta}\,\mathrm{d}z
 \geq 2\pi\int_R^\infty r
   \exp\left(\frac{1}{2\pi r}\int_{\partial B_r(0)}W_\eta\,\mathrm{d}s\right)
     \mathrm{d}r
 \geq 2\pi e^{-C}\int_R^\infty\frac{\mathrm{d}r}{r}=\infty,
\]
a contradiction to \eqref{eq-tree-limit-equation}. This proves
\eqref{eq-bubble-outward-mass}.
By \eqref{eq-parent-singular-weight},
\[
 \begin{aligned}
 S_\eta&=u_\eta m_\eta+\sum_{\xi\in\operatorname{Child}(\eta)}S_\xi
       =u_\eta\left(m_\eta-
                   \sum_{\xi\in\operatorname{Child}(\eta)}\alpha_{\eta,\xi}\right),\\
 S_\xi&=-u_\eta\alpha_{\eta,\xi}\ne0
       \qquad(\xi\in\operatorname{Child}(\eta)).
 \end{aligned}
\]
Since $u_\eta=\sigma_\eta A_\eta$ and $\alpha_{\eta,\xi}\geq0$,
these identities give the asserted signs.
\end{proof}

For the two applications below, we use the symmetry group $G$,
its order $k=|G|$, and the rotation $\mathcal R_k$ from the statements of
Theorems~\ref{coro-tower-conjectures} and~\ref{coro-cluster-obstruction}.

\subsection{Proof of Theorem \ref{coro-tower-conjectures}}\label{subsec-proof-tower}

Let $x_p^+$ and $x_p^-$ be maximum and minimum points of $u_p$,
respectively. Set
\[
 A_p=\lVert u_p^+\rVert_\infty,\qquad
 B_p=\lVert u_p^-\rVert_\infty,\qquad d_p=|x_p^--x_p^+|,
\]
where $(\lambda_p^+)^2pA_p^{p-1}
 =(\lambda_p^-)^2pB_p^{p-1}=1$.

\begin{lem}\label{lem-two-bubble-tower}
Under the assumptions of Theorem~\ref{coro-tower-conjectures}, with
the choice of sign in that theorem, the complete concentration tree
at $0$ consists of exactly two bubbles: an inner positive regular
bubble and an outer negative bubble with one singularity. Their
scales are comparable to $\lambda_p^+$ and $\lambda_p^-$, respectively.
\end{lem}
\begin{proof}
By \cite[Lemma~2.1 and Theorem~1.2(v)]{demarchis-ianni-pacella-2015},
$\sup_p\lVert u_p\rVert_\infty<\infty$, and $0$ is the only
concentration point in $\overline\Omega$. Thus
\eqref{eq-dirichlet-mass-bounds} and Theorem~\ref{thm-main} give a
finite bubble tree at $0$. Write
$A_p\to A\geq1$ and $B_p\to B\geq1$.

Suppose that a representative node $\nu$ satisfies
$|x_\nu|/r_\nu\to\infty$. For fixed sufficiently large $R$, we have
\[
 \frac1{r_\nu}
 \min_{0\leq i<j<k}
 |\mathcal R_k^i x_\nu-\mathcal R_k^j x_\nu|
 =2\sin\frac\pi k\,\frac{|x_\nu|}{r_\nu}
 \longrightarrow\infty.
\]
Since $\mathcal B_\nu(R)\subset B_{Rr_\nu}(x_\nu)$, the domains
$\mathcal R_k^j\mathcal B_\nu(R)$, $0\leq j<k$, are pairwise
disjoint for large $p$. Lemma~\ref{bubble convergence} and symmetry
give
\[
 \sigma_\nu u_p>0
 \quad\text{on }\bigcup_{j=0}^{k-1}
       \mathcal R_k^j\mathcal B_\nu(R)
\]
and 
\[\int_{\mathcal R_k^j\mathcal B_\nu(R)}V_pu_p^2\,\mathrm dx
 =\int_{\mathcal B_\nu(R)}V_pu_p^2\,\mathrm dx.\]
By \cite[Lemma~3.1]{demarchis-ianni-pacella-2015}, it follows that
\[
 \liminf_{p\to\infty}
 \int_{\{\sigma_\nu u_p<0\}}V_pu_p^2\,\mathrm dx\geq8\pi e.
\]
Proposition~\ref{energy-used-1}, \eqref{eq-node-amplitudes}, and
Proposition~\ref{bubble-enrgy-up-bound} therefore yield
\[
 \begin{aligned}
 E_0
 &\geq\lim_{R\to\infty}\liminf_{p\to\infty}
 \left(\sum_{j=0}^{k-1}
 \int_{\mathcal R_k^j\mathcal B_\nu(R)}V_pu_p^2\,\mathrm dx
 +\int_{\{\sigma_\nu u_p<0\}}V_pu_p^2\,\mathrm dx\right)\\
 &\geq kA_\nu^2m_\nu+8\pi e
 \geq8\pi(k+e)\geq40\pi e,
 \end{aligned}
\]
a contradiction to $E_0<40\pi e$. Hence
\begin{equation}\label{eq-tower-actual-center-bound}
 |x_\nu|=O(r_\nu)
 \qquad\text{at every representative node.}
\end{equation}

For any node $\mu$, choose a representative leaf $\eta$ in its
subtree. By \eqref{eq-tree-leaf-geometry} and
\eqref{eq-tower-actual-center-bound},
\[
 |x_\mu|\leq|x_\mu-x_\eta|+|x_\eta|
 \leq C r_\mu+C r_\eta\leq C' r_\mu.
\]
If $\mu,\widetilde\mu$ were distinct children of $\nu$, then
\eqref{eq-tree-child-separation} would give
\[
 0<|z_{\nu,\mu}-z_{\nu,\widetilde\mu}|
 =\lim_{p\to\infty}\frac{|x_\mu-x_{\widetilde\mu}|}{r_\nu}
 \leq\lim_{p\to\infty}
       C\frac{r_\mu+r_{\widetilde\mu}}{r_\nu}=0.
\]
Thus every node has at most one child. Since each branching node
has at least two children, the tree consists entirely of
representative nodes, which are bubbles by
Lemma~\ref{bubble convergence}.

Label this chain from its leaf to its root by $j=1,\ldots,N$.
After passing to a subsequence, \eqref{eq-tree-child-separation} and
\eqref{eq-tower-actual-center-bound} give
\[
 \frac{r_j}{r_{j+1}}\longrightarrow0,\qquad
 \frac{x_j}{r_j}\longrightarrow b_j,\qquad
 \frac{x_i}{r_j}=O\!\left(\frac{r_i}{r_j}\right)\longrightarrow0
 \quad(i<j).
\]
Translate each limiting bubble to the coordinates $x=r_jz$,
and retain the notation $W_j$. Lemma~\ref{bubble convergence}
and \eqref{eq-node-amplitudes} imply
\[
 r_j^2V_p(r_jz)\longrightarrow e^{W_j(z)},\qquad
 u_p(r_jz)\longrightarrow\sigma_jA_j
 \quad\text{in }C_{\mathrm{loc}}(\mathbb R^2\setminus\{0\}).
\]
For $j=1$, both convergences hold locally on all of $\mathbb R^2$.
By \eqref{eq-tree-limit-equation},
\begin{equation}\label{eq-tower-chain-equation}
 \begin{cases}
     -\Delta W_j=e^{W_j}-\alpha_j\delta_0,\\
\alpha_j\geq0,\\
 m_j:=\int_{\mathbb R^2}e^{W_j}\,\mathrm dz<\infty.
 \end{cases}
\end{equation}
Moreover, $\alpha_1=0$ and $m_1=8\pi.$
Corollary~\ref{prop-dirichlet-tree-constraints} and the
local convergence give
\[
 \sigma_j=-\sigma_{j-1}\quad(2\leq j\leq N),\qquad
 \sigma_j u_p>0\quad\text{on }\partial B_{r_j}(0)
 \quad\text{for large }p.
\]
If $N\geq3$, let $\mathcal O_j$ be the nodal domain containing
$\partial B_{r_j}(0)$, $j=1,2,3$. Since
$r_1<r_2<r_3$ and $\sigma_1=\sigma_3=-\sigma_2$,
\[
 \mathcal O_1\subset B_{r_2}(0),\qquad
 \mathcal O_3\subset\Omega\setminus\overline{B_{r_2}(0)},\qquad
 \mathcal O_2\cap(\mathcal O_1\cup\mathcal O_3)=\varnothing.
\]
This gives at least three nodal domains, a contradiction to the hypothesis.
Hence $N\leq2$.

By \cite[Propositions~3.2, 3.8 and~4.2--4.4]{demarchis-ianni-pacella-2015},
\begin{equation}\label{eq-tower-known-scales}
 \frac{x_p^+}{\lambda_p^+}\longrightarrow0,\qquad
 \frac{\lambda_p^+}{\lambda_p^-}\longrightarrow0,\qquad
 \frac{x_p^-}{\lambda_p^-}\longrightarrow a,\qquad |a|=\ell>0,
\end{equation}
and
\[
 \frac p{A_p}\bigl(u_p(x_p^++\lambda_p^+z)-A_p\bigr)
 \longrightarrow U(z)=-2\log(1+\frac{|z|^2}{8}),
 \qquad\int_{\mathbb R^2}e^U\,\mathrm dz=8\pi,
\]
locally on $\mathbb R^2$. Moreover,
\begin{equation}\label{eq-tower-negative-profile}
 \frac p{-B_p}\bigl(u_p(\lambda_p^-z)+B_p\bigr)
 \longrightarrow V(z)
 \quad\text{in }C^1_{\mathrm{loc}}(\mathbb R^2\setminus\{0\}),
\end{equation}
where $V$ is a finite-mass singular Liouville bubble with its only
singularity at $0$. 

Consequently, for $0<c<C<\infty$,
\begin{equation}\label{eq-tower-annular-profile-masses}
 \begin{aligned}
 \lim_{p\to\infty}
 \int_{B_{C\lambda_p^+}(0)\setminus B_{c\lambda_p^+}(0)}
       V_p\,\mathrm dx
 &=\int_{B_C(0)\setminus B_c(0)}e^U\,\mathrm dz>0,\\
 \lim_{p\to\infty}
 \int_{B_{C\lambda_p^-}(0)\setminus B_{c\lambda_p^-}(0)}
       V_p\,\mathrm dx
 &=\int_{B_C(0)\setminus B_c(0)}e^V\,\mathrm dz>0.
 \end{aligned}
\end{equation}

All ratios $\lambda_p^\pm/r_j$
converge in $[0,\infty]$, and fix $\lambda_p\in\{\lambda_p^+,\lambda_p^-\}$.
If $\lambda_p/r_1\to0$, regular convergence at the leaf gives
\[
 \sup_{c\leq|z|\leq C}\lambda_p^2V_p(\lambda_pz)
 \leq C'\left(\frac{\lambda_p}{r_1}\right)^2
 \longrightarrow0,
\]
contradicting \eqref{eq-tower-annular-profile-masses}.
Suppose that no $r_j$ is comparable to $\lambda_p$.
The remaining possibility is $r_1/\lambda_p\to0$ and, for every $j$,
$r_j/\lambda_p\to0$ or $\infty$. For fixed $R$ and large $p$,
\[
 \begin{cases}
 \displaystyle
 \sup_{x\in\mathcal B_j(R)}\frac{|x|}{\lambda_p}
 \leq\frac{|x_j|+Rr_j}{\lambda_p}\longrightarrow0,
 &\frac{r_j}{\lambda_p}\to0,\\[3mm]
 \displaystyle
 \inf_{x\in\mathcal B_j(R)}\frac{|x|}{\lambda_p}
 \geq\frac{r_j/R-|x_{j-1}|}{\lambda_p}
 \geq\frac{r_j}{2R\lambda_p}\longrightarrow\infty,
 &\frac{r_j}{\lambda_p}\to\infty.
 \end{cases}
\]
In the second case $j\geq2$, and we used
\eqref{eq-tree-domains} and $|x_{j-1}|/r_j\to0$.
Thus, for every fixed $0<c<C<\infty$ and sufficiently large $R$,
\[
 \bigl(B_{C\lambda_p}(0)\setminus B_{c\lambda_p}(0)\bigr)
 \cap\bigcup_{j=1}^N\mathcal B_j(R)=\varnothing
 \quad\text{for large }p.
\]
By \eqref{eq-complete-tree-remainder}, we obtain
\[
 \begin{aligned}
 0&\leq\limsup_{p\to\infty}
 \int_{B_{C\lambda_p}(0)\setminus B_{c\lambda_p}(0)}V_p\,\mathrm dx\\
 &\leq\lim_{R\to\infty}\limsup_{p\to\infty}
 \int_{\Omega\setminus\bigcup_{j=1}^N\mathcal B_j(R)}
       V_p\,\mathrm dx=0,
 \end{aligned}
\]
again contradicting \eqref{eq-tower-annular-profile-masses}.

There are therefore indices $j_+,j_-$ and $c_+,c_->0$ such that
\[
 \frac{r_{j_+}}{\lambda_p^+}\longrightarrow c_+,\qquad
 \frac{r_{j_-}}{\lambda_p^-}\longrightarrow c_-.
\]
Comparison of the local limits yields
\[
 \begin{aligned}
 &\sigma_{j_+}=1,\quad &A_{j_+}=A,\qquad
 &e^{W_{j_+}(z)}=c_+^2e^{U(c_+z)},\\
 &\sigma_{j_-}=-1,\quad &A_{j_-}=B,\qquad
 &e^{W_{j_-}(z)}=c_-^2e^{V(c_-z)}.
 \end{aligned}
\]
By \eqref{eq-tower-known-scales}, $j_+<j_-$.
Together with $N\leq2$, this gives $N=2$, $j_+=1$, and $j_-=2$.
Dilation preserves the masses and singular coefficients, proving
the lemma.
\end{proof}

\begin{proof}[Proof of Theorem~\ref{coro-tower-conjectures}]
By
Lemma~\ref{lem-two-bubble-tower}, we have $A_p\to A\geq1$, $B_p\to B\geq1$ and
\[
 u_1=A,\quad u_2=-B,\quad m_1=\int_{\mathbb R^2}e^{W_+}\,\mathrm dz=8\pi.
\]
where $W_+,W_-,\ell$ defined in Lemma~\ref{lem-two-bubble-tower}, and put
\[m_2=\int_{\mathbb R^2}e^{W_-}\,\mathrm dz.\]
Equations~\eqref{eq-parent-singular-weight} and
\eqref{eq-global-weighted-pohozaev} give
\[
 \alpha_2=\frac{8\pi A}{B},\qquad
 (8\pi A-Bm_2)^2=8\pi(8\pi A^2+B^2m_2),
\]
hence
\[
 Bm_2\bigl(Bm_2-16\pi A-8\pi B\bigr)=0.
\]
Since $B,m_2>0$, we obtain
\begin{equation}\label{eq-tower-negative-source}
 -\Delta V=e^V-\frac{8\pi A}{B}\delta_0,
 \qquad m_2=\int_{\mathbb R^2}e^V\,\mathrm dz
 =8\pi\left(1+\frac{2A}{B}\right).
\end{equation}

By Proposition~\ref{energy-used-1}, the signs of the two bubbles,
and \eqref{eq-complete-tree-remainder},
\begin{equation}\label{eq-tower-exhaustion}
 \begin{aligned}
 &p\int_\Omega(u_p^+)^p\,\mathrm dx\longrightarrow8\pi A,
 &&p\int_\Omega(u_p^-)^p\,\mathrm dx\longrightarrow8\pi(B+2A),\\
 &p\int_\Omega(u_p^+)^{p+1}\,\mathrm dx\longrightarrow8\pi A^2,
 &&p\int_\Omega(u_p^-)^{p+1}\,\mathrm dx
       \longrightarrow8\pi B(B+2A).
 \end{aligned}
\end{equation}
Since node $2$ is the parent of node $1$ and
$r_2/\lambda_p^-\to c_->0$,
\eqref{eq-dist-small-not-0} and \eqref{eq-node-amplitudes} give
\begin{equation}\label{eq-tower-green-limits}
 \operatorname{dist}(1,2)
 =\lim_{p\to\infty}\frac{\log r_2}{p}
 =\lim_{p\to\infty}\frac{\log\lambda_p^-}{p}
 =-\frac12\log B.
\end{equation}
Substituting \eqref{eq-tower-negative-source} and
\eqref{eq-tower-green-limits} into \eqref{eq-node-green-identities}
at nodes $1$ and $2$, respectively, yields
\begin{equation}\label{eq-tower-peak-equations}
 A=2A\log A-2(B+2A)\log B,
 \qquad -B=-2(A+B)\log B.
\end{equation}
Consequently,
\[
 \log B=\frac{B}{2(A+B)},\qquad
 2\frac AB\log\frac AB=\frac AB+1.
\]
With $\bar t:=\sqrt e\,B/A$, these identities become
\[
 2\sqrt e\log\bar t+\bar t=0,\qquad
 B=e^{\frac{\bar t}{2(\bar t+\sqrt e)}},\qquad
 A=\frac{\sqrt e}{\bar t}B.
\]
The first equation is the one obtained in the radial case
\cite[Theorem~2]{grossi-grumiau-pacella-2014}. Since
\[
 \frac{\mathrm d}{\mathrm dt}(2\sqrt e\log t+t)
 =\frac{2\sqrt e}{t}+1>0,\qquad
 \lim_{t\to0}(2\sqrt e\log t+t)=-\infty,
\]
and its value at $t=1$ is $1$, it has a unique root in $(0,1)$.
It follows that $A>\sqrt e$ and $1<B<\sqrt e$.

Testing the equation with $u_p^+$ and $-u_p^-$ gives
\[
 p\int_\Omega|\nabla u_p^\pm|^2\,\mathrm dx
 =p\int_\Omega(u_p^\pm)^{p+1}\,\mathrm dx.
\]
Thus \eqref{eq-tower-exhaustion} yields both energy limits; in
particular,
\[
 \lim_{p\to\infty}p\int_\Omega|\nabla u_p^-|^2\,\mathrm dx
 =8\pi e^{\frac{\bar t}{\bar t+\sqrt e}}
       \left(1+\frac{2\sqrt e}{\bar t}\right)
 >8\pi(1+2\sqrt e)>8\pi e.\qedhere
\]

\end{proof}

\subsection{Proof of Theorem \ref{coro-cluster-obstruction}}\label{subsec-proof-cluster}

Throughout this subsection we work along the subsequence in
Theorem~\ref{coro-cluster-obstruction}. Its complete tree has exactly
$k+1$ bubble nodes, corresponding to
\[
 x_{0,p}=x_p^+=0,\qquad
 x_{j,p}=\mathcal R_k^{j-1}x_p^-\quad(1\leq j\leq k),
 \qquad d_p=|x_p^-|.
\]
The remaining nodes, if any, are null. By symmetry, for $1\leq j\leq k$,
\[
 A_p=u_p(0)>0,\qquad B_p=-u_p(x_{j,p})>0
\]
and
\begin{equation}\label{eq-cluster-scales}
 (\lambda_p^+)^2pA_p^{p-1}=1,\qquad
 (\lambda_p^-)^2pB_p^{p-1}=1.
\end{equation}

\begin{lem}\label{lem-cluster-convergence}
Under the assumptions of Theorem~\ref{coro-cluster-obstruction},
$k\geq2$ and
\begin{equation}\label{eq-cluster-limits}
 \begin{aligned}
 A:&=\lim_{p\to\infty}A_p
   =\sqrt e\left(\frac{k-1}{2}\right)^{\frac{4k}{(k+1)^2}},\\
 B:&=\lim_{p\to\infty}B_p
   =\sqrt e\left(\frac{k-1}{2}\right)^{-\frac{(k-1)^2}{(k+1)^2}},\\
 X:&=\lim_{p\to\infty}-\frac{4\log d_p}{p}
   =\frac{4(k-1)}{(k+1)^2}\log\frac{k-1}{2}.
 \end{aligned}
\end{equation}
\end{lem}
\begin{proof} Let $\nu_j$ be the
regular bubble node corresponding to $x_{j,p}$.
These nodes are leaves: a child $\xi$
of a regular bubble node would satisfy, by
\eqref{eq-parent-singular-weight} and
\eqref{eq-subtree-weighted-pohozaev},
\[
 0=\alpha_{\nu_j,\xi}=-\frac{S_\xi}{u_{\nu_j}},
 \qquad S_\xi^2=8\pi Q_\xi>0,
\]
where $Q_\xi>0$ follows from Corollary~\ref{tree-leaf} and
Lemma~\ref{bubble convergence}.
Set
\[
 \begin{aligned}
 &\sigma_0:=\sigma_{\nu_0}=1,\quad a_{0,p}=A_p,\quad\lambda_{0,p}=\lambda_p^+,\\
 &\sigma_j:=\sigma_{\nu_j}=-1,\quad a_{j,p}=B_p,\quad\lambda_{j,p}=\lambda_p^-
 \end{aligned}
\]
for $1\leq j\leq k$.
By the choice of the prescribed bubble centers in
Theorem~\ref{coro-cluster-obstruction}, \[|x_{j,p}-x_{\nu_j}|=O(r_{\nu_j}).\]
We may therefore assume
\[
 z_{j,p}:=\frac{x_{j,p}-x_{\nu_j}}{r_{\nu_j}}\longrightarrow z_j
 \in\mathbb R^2.
\]
Lemma~\ref{bubble convergence} and \eqref{eq-cluster-scales} give
\[
 \begin{aligned}
 &c_{j,p}:=\frac{\lambda_{j,p}}{r_{\nu_j}}
 =\bigl(\widehat V_{\nu_j,p}(z_{j,p})\bigr)^{-1/2}
   \longrightarrow c_j:=e^{-W_{\nu_j}(z_j)/2}>0,\\
 &a_{j,p}
 =r_{\nu_j}^{-\frac{2}{p-1}}
       \sigma_j\widehat u_{\nu_j,p}(z_{j,p})
   \longrightarrow A_{\nu_j}\in[1,C_6],
 \end{aligned}
\]
where the last limit also uses \eqref{eq-node-amplitudes}. In particular,
\[
 A_p\longrightarrow A:=A_{\nu_0}\geq1,\qquad
 B_p\longrightarrow B:=A_{\nu_j}\geq1,
\]
and
\[
 m_{\nu_j}=8\pi,\qquad
 u_{\nu_0}=A,\qquad u_{\nu_j}=-B
\]
for $1\leq j\leq k$.
With $w_{\nu_j,p}$ as in Lemma~\ref{bubble convergence}, the
normalization at the peak satisfies the exact identity
\[
 \begin{aligned}
 w_{j,p}(z)
 &:=p\left(\frac{\sigma_j u_p(x_{j,p}+\lambda_{j,p}z)}{a_{j,p}}-1\right)\\
 &=\frac{w_{\nu_j,p}(z_{j,p}+c_{j,p}z)
              -w_{\nu_j,p}(z_{j,p})}
          {\sigma_j\widehat u_{\nu_j,p}(z_{j,p})}\\
 &\longrightarrow
 W_{\nu_j}(z_j+c_jz)-W_{\nu_j}(z_j)
 \qquad\text{in }C^2_{\mathrm{loc}}(\mathbb R^2).
 \end{aligned}
\]
Each limit has finite mass and satisfies
$-\Delta U=e^U$, $U(0)=0$, and $\nabla U(0)=0$.
By Chen--Li \cite[Theorem~1]{Chen-Li-91},
\begin{equation}\label{eq-cluster-profile}
 \begin{gathered}
 w_{j,p}\longrightarrow
 U(z):=-2\log\left(1+\frac{|z|^2}{8}\right)
 \quad\text{in }C^2_{\mathrm{loc}}(\mathbb R^2),\\
 -\Delta U=e^U,\qquad
 \int_{\mathbb R^2}e^U\,\mathrm{d}z=8\pi.
 \end{gathered}
\end{equation}

The bubble cluster condition is
\begin{equation}\label{eq-cluster-separation}
 d_p\longrightarrow0,\qquad
 \frac{d_p}{\lambda_p^++\lambda_p^-}\longrightarrow\infty.
\end{equation}
Fix $r>0$ with $\overline{B_r(0)}\subset\Omega$, and put
\[
 \mathcal N_{p,R,r}:=B_r(0)\setminus
       \bigcup_{j=0}^k B_{R\lambda_{j,p}}(x_{j,p}).
\]
For fixed $R$, the balls in this union are disjoint and contained in
$B_r(0)$ for large $p$. By \eqref{eq-complete-tree-remainder} and
Lemma~\ref{bubble convergence},
\[
 \lim_{p\to\infty}\int_{B_r(0)}V_p\,\mathrm{d}x
 =\lim_{p\to\infty}\int_\Omega V_p\,\mathrm{d}x
 =\sum_{j=0}^k m_{\nu_j}=8\pi(k+1).
\]
Together with \eqref{eq-cluster-profile}, this gives
\[
 \lim_{p\to\infty}\int_{\mathcal N_{p,R,r}}V_p\,\mathrm{d}x
 =(k+1)\left(8\pi-\int_{B_R(0)}e^U\,\mathrm{d}z\right),
\]
and hence
\begin{equation}\label{eq-cluster-exhaustion}
 \lim_{R\to\infty}\limsup_{p\to\infty}
 \int_{\mathcal N_{p,R,r}}V_p\,\mathrm{d}x=0.
\end{equation}

By \eqref{eq-cluster-scales} and \eqref{eq-cluster-separation},
\[
 0\leq-\frac{4\log d_p}{p}
 \leq-\frac{4\log\lambda_p^-}{p}
 =\frac{2\log p}{p}+\frac{2(p-1)}p\log B_p\leq C.
\]
Write
$-\frac{4}{p}\log d_p\to X\geq0$.
Equation~\eqref{eq-tree-total-weighted-masses} yields
\begin{equation}\label{eq-cluster-mass-energy}
 \begin{aligned}
 S&=\sum_{j=0}^k u_{\nu_j}m_{\nu_j}=8\pi(A-kB),\\
 Q&=\sum_{j=0}^k u_{\nu_j}^2m_{\nu_j}=8\pi(A^2+kB^2).
 \end{aligned}
\end{equation}
Thus \eqref{eq-global-weighted-pohozaev} gives
\begin{equation}\label{eq-cluster-pohozaev}
 (A-kB)^2=A^2+kB^2.
\end{equation}
Since $A,B>0$ and
\[
 0=(A-kB)^2-A^2-kB^2=kB\bigl((k-1)B-2A\bigr),
\]
we have $k\geq2$ and
\begin{equation}\label{eq-cluster-ratio}
 2A=(k-1)B.
\end{equation}

We may take $y_{\nu_j,p}=x_{j,p}$ in
\eqref{eq-node-green-identities}. The rotational configuration gives
\[
 \begin{aligned}
 |x_{0,p}-x_{j,p}|&=d_p &&(1\leq j\leq k),\\
 |x_{i,p}-x_{j,p}|&=2d_p\left|\sin\frac{\pi(i-j)}k\right|
       &&(1\leq i\ne j\leq k),\\
 \operatorname{dist}(\nu_i,\nu_j)
 &=\lim_{p\to\infty}\frac{\log|x_{i,p}-x_{j,p}|}{p}
   =-\frac X4 &&(0\leq i\ne j\leq k).
 \end{aligned}
\]
Substituting these distances and $m_{\nu_j}=8\pi$ into
\eqref{eq-node-green-identities}, we obtain
\begin{equation}\label{eq-cluster-peak-equations}
 \begin{aligned}
 A&=2A\log A-kBX,\\
 -B&=-2B\log B-(k-1)BX+AX.
 \end{aligned}
\end{equation}
Equations~\eqref{eq-cluster-ratio} and
\eqref{eq-cluster-peak-equations} imply
\[
 \log B=\frac12-\frac{k-1}{4}X,\qquad
 \frac{(k+1)^2}{2(k-1)}X=2\log\frac{k-1}{2}.
\]
Consequently,
\[
 \begin{aligned}
 X&=\frac{4(k-1)}{(k+1)^2}\log\frac{k-1}{2},\\
 \log B&=\frac12-\frac{(k-1)^2}{(k+1)^2}\log\frac{k-1}{2},\\
 \log A&=\log\frac{k-1}{2}+\log B
       =\frac12+\frac{4k}{(k+1)^2}\log\frac{k-1}{2}.
 \end{aligned}\qedhere
\]
\end{proof}

\begin{proof}[Proof of Theorem~\ref{coro-cluster-obstruction}]
Lemma~\ref{lem-cluster-convergence} gives $k\geq2$ and $X\geq0$.
For $k=2$, however,
\[
 X=\frac49\log\frac12<0.
\]
Hence $k\geq3$. By \eqref{eq-cluster-scales},
\begin{equation}\label{eq-cluster-log-separation}
 \frac2p\log\frac{d_p}{\lambda_p^-}
 =\frac{\log p}{p}+\frac{2\log d_p}{p}
       +\frac{p-1}{p}\log B_p.
\end{equation}
Using \eqref{eq-cluster-separation} and \eqref{eq-cluster-limits},
we obtain
\begin{equation}\label{eq-cluster-obstruction}
 0\leq\lim_{p\to\infty}\frac2p\log\frac{d_p}{\lambda_p^-}
 =-\frac X2+\log B
 =\frac12-\frac{k-1}{k+1}\log\frac{k-1}{2}.
\end{equation}
For real $k\geq3$,
\[
 \frac{\mathrm d}{\mathrm d k}
 \left(\frac{k-1}{k+1}\log\frac{k-1}{2}\right)
 =\frac{2}{(k+1)^2}\log\frac{k-1}{2}+\frac1{k+1}>0.
\]
Thus, if $k\geq6$,
\[
 \frac12-\frac{k-1}{k+1}\log\frac{k-1}{2}
 \leq\frac12-\frac57\log\frac52<0,
\]
contradicting \eqref{eq-cluster-obstruction}. Therefore $3\leq k\leq5$.
\end{proof}

\begin{rmk}\label{rmk-cluster-boundary}
For $k=3$, \eqref{eq-cluster-limits} and
\eqref{eq-cluster-mass-energy} give
\[
 A=B=\sqrt e,\qquad X=0,\qquad S=-16\pi\sqrt e,
 \qquad d_p\to0,\quad\frac{\log d_p}{p}\to0.
\]
The existence of this cluster remains open;
see \cite[Remark~1.4]{battaglia-ianni-pistoia-2025}.
For $k=4,5$,
\[
 X>0,\qquad
 \lim_{p\to\infty}\frac2p\log\frac{d_p}{\lambda_p^-}
 =\frac12-\frac{k-1}{k+1}\log\frac{k-1}{2}>0.
\]
\end{rmk}

\appendix
\section{Bubble Mass Estimate}\label{app:bubble-mass}

\begin{prop}\label{bubble-enrgy-up-bound}
Let $w\in L^1_{\mathrm{loc}}(\mathbb R^2)$ satisfy
\[
 \begin{cases}
  \displaystyle-\Delta w=e^w-\sum_{k=1}^m\alpha_k\delta_{z_k}
       &\text{in }\mathcal D'(\mathbb R^2),\\
  \displaystyle0<\int_{\mathbb R^2}e^{w(x)}\,\mathrm{d}x<+\infty,
 \end{cases}
\]
where the $z_k$ are distinct and $\alpha_k\geq0$. Then
\[
 \int_{\mathbb R^2}e^{w(x)}\,\mathrm{d}x\geq8\pi.
\]
\end{prop}
\begin{proof}
We adapt the level-set argument of Chanillo--Kiessling
\cite[Section 2]{C-S-95} to the present singular equation.
We first prove regularity away from the singularities and decay at
infinity.
Omit the terms with $\alpha_k=0$, and write $Z:=\{z_1,\ldots,z_m\}$.
The local estimates for logarithmic potentials give
\[
 w\in W^{1,q}_{\mathrm{loc}}(\mathbb R^2)
 ,\qquad1<q<2,
\]
since $-\Delta w$ is a locally finite signed measure.
For $a\in\mathbb R^2$, define
\[
 b_a:=\begin{cases}\alpha_k,&a=z_k,\\0,&a\notin Z,\end{cases}
 \qquad
 \overline{B_{2R_a}(a)}\cap Z\subset\{a\},\quad R_a>0.
\]

Apply the decomposition in the proof of Corollary~\ref{coro-int-able} with
coefficient $-b_a$. We obtain
\[
 w=P_a+H_a+\frac{b_a}{2\pi}\log|x-a|
 \quad\text{in }B_{2R_a}(a),
\]
where $P_a$ is the logarithmic potential of $e^w$ on this ball.
$H_a$ is harmonic in the sense of distributions and hence smooth. The Brezis--Merle argument used there gives
$e^{q|P_a|}\in L^1(B_{R_a}(a))$ for every finite $q\geq1$.
Since $b_a\geq0$, the factor $|x-a|^{b_a/(2\pi)}$ is locally bounded,
so $e^w\in L^q(B_{R_a}(a))$ for every finite $q>1$.
Interior elliptic estimates give a bound for $P_a$ on $B_{R_a/2}(a)$.

Hence
\begin{equation}\label{app:singular-asymptotic}
 \left|w(x)-\frac{\alpha_k}{2\pi}\log|x-z_k|\right|\leq C_k
 ,\quad0<|x-z_k|<\frac{R_{z_k}}{2},\ 1\leq k\leq m.
\end{equation}
For $a\notin Z$, $b_a=0$ and interior elliptic regularity gives
\[
 w\in C^\infty(B_{\frac{R_a}{2}}(a)),\qquad
 w\in C^\infty(\mathbb R^2\setminus Z).
\]

To control the solution at infinity, define
\[
 \eta_\infty(R):=\int_{\mathbb R^2\setminus B_R(0)}e^{w(y)}\,\mathrm{d}y.
\]
Choose $R_\infty>2+\max(\{0\}\cup\{|z_k|:1\leq k\leq m\})$ with
$\eta_\infty(R_\infty)\leq\varepsilon^*$. For $R\geq R_\infty$ and
$|x|\geq R+2$,
\[
 B_2(x)\cap Z=\emptyset,\qquad
 -\Delta e^w\leq e^{2w}\ \text{in }B_2(x),\qquad
 \int_{B_1(x)}e^{w(y)}\,\mathrm{d}y\leq\eta_\infty(R)\leq\varepsilon^*.
\]
By Lemma~\ref{lm-1} and~\eqref{app:singular-asymptotic}, we obtain
\[
 \begin{aligned}
 &\sup_{|x|\geq R+2}e^{w(x)}\leq C_1\eta_\infty(R)\to0
       ,&&R\to+\infty,\\
 &\sup_{|x|\geq R+2}w(x)\to-\infty ,&&R\to+\infty,\\
 &w(x)\to-\infty ,&&x\to z_k,\ 1\leq k\leq m.
 \end{aligned}
\]

For $t\in\mathbb R$, define
\[
 \begin{aligned}
 &\Omega_t:=\{x\in\mathbb R^2\setminus Z:w(x)>t\},\qquad
 \Sigma_t:=\{x\in\mathbb R^2\setminus Z:w(x)=t\},\\
 &A(t):=|\Omega_t|,\qquad M(t):=\int_{\Omega_t}e^{w(x)}\,\mathrm{d}x.
 \end{aligned}
\]
For each $t$, the preceding estimates give $R_t<+\infty$ and
$\rho_{k,t}>0$ such that
\[
 \overline{\Omega_t}\cup\Sigma_t\subset B_{R_t}(0)\setminus
                 \bigcup_{k=1}^m\overline{B_{\rho_{k,t}}(z_k)}.
\]
For a regular value $t$, the boundary of
$\Omega_t$ is smooth and compact, and $\partial\Omega_t=\Sigma_t$.
Since $\partial_{\vec{n}} w=-|\nabla w|$ for the outward unit normal, the divergence theorem gives
\[
 M(t)=-\int_{\Omega_t}\Delta w(x)\,\mathrm{d}x
     =-\int_{\partial\Omega_t}\partial_{\vec{n}} w\,\mathrm{d}s
     =\int_{\partial\Omega_t}|\nabla w|\,\mathrm{d}s.
\]

Since $\Delta w=-e^w<0$, at every critical point some
$\partial_{ij}w\ne0$. By the implicit function theorem, the critical set
is locally contained in the smooth curve $\{\partial_iw=0\}$, hence has
zero area. For $s<t$, the coarea formula gives

\[
 \begin{aligned}
 A(s)-A(t)
   &=\int_s^t\int_{\Sigma_\tau}
               \frac{1}{|\nabla w|}\,\mathrm{d}\mathcal H^1\,\mathrm{d}\tau,\\
 M(s)-M(t)
   &=\int_s^t e^\tau\int_{\Sigma_\tau}
               \frac{1}{|\nabla w|}\,\mathrm{d}\mathcal H^1\,\mathrm{d}\tau.
 \end{aligned}
\]
By Sard's theorem, almost every $\tau$ is a regular value.
The coarea formula therefore gives
\[
 -A'(t)=\int_{\partial\Omega_t}\frac{1}{|\nabla w|}\,\mathrm{d}s,
 \qquad -M'(t)=e^t\int_{\partial\Omega_t}
                           \frac{1}{|\nabla w|}\,\mathrm{d}s
 \quad\text{for a.e. }t\in\mathbb R.
\]
Cauchy--Schwarz and the planar isoperimetric inequality imply

\begin{equation}\label{app:mass-differential-inequality}
 \begin{aligned}
 M(t)(-M'(t))
  &=e^t\left(\int_{\partial\Omega_t}|\nabla w|\,\mathrm{d}s\right)
        \left(\int_{\partial\Omega_t}\frac{1}{|\nabla w|}\,\mathrm{d}s\right)\\
  &\geq e^t\bigl(\mathcal H^1(\partial\Omega_t)\bigr)^2
   \geq4\pi e^tA(t)\qquad\text{for a.e. }t\in\mathbb R.
 \end{aligned}
\end{equation}
By the definition of $M(t)$ and integration of \eqref{app:mass-differential-inequality}, we obtain
\[
 \begin{aligned}
 &\lim_{t\to-\infty}M(t)=\int_{\mathbb R^2}e^{w(x)}\,\mathrm{d}x,\qquad
   \lim_{t\to+\infty}M(t)=0,\\
 &\frac{M(s)^2-M(t)^2}{2}
    \geq4\pi\int_s^t e^\tau A(\tau)\,\mathrm{d}\tau,\quad s<t.
 \end{aligned}
\]
Letting $s\to-\infty$ and $t\to+\infty$, and then using Tonelli's theorem, we obtain
\begin{samepage}
\[
 \begin{aligned}
 \frac12\left(\int_{\mathbb R^2}e^{w(x)}\,\mathrm{d}x\right)^2
 &\geq4\pi\int_{-\infty}^{+\infty}e^tA(t)\,\mathrm{d}t\\
 &=4\pi\int_{\mathbb R^2}e^{w(x)}\,\mathrm{d}x.
 \end{aligned}
\]
Since the total mass is positive, we obtain
$\int_{\mathbb R^2}e^{w(x)}\,\mathrm{d}x\geq8\pi$.
\end{samepage}
\end{proof}

\section*{Acknowledgments}
The authors began investigating the problem addressed in this paper in
October 2025 and developed the proof framework. The authors completed the
no-neck proof in January 2026, the bubble tree construction in May 2026,
and the first draft in September 2026.

During drafting and revision, the authors used AI tools, including
\mbox{GPT-6 Astra} and \mbox{GPT-6.1 Sol}, for language editing, assistance
with terminology and notation
(including nodes, parent-child relations, and subtrees), mathematical
calculations and checks, and proof review. Specific assistance included
obtaining a bound on the total number of bubble regions in
Proposition~\ref{bubble stop lem} (the earlier bound applied only to a single
chain).

The authors take full responsibility for the accuracy, originality, and
integrity of the entire paper.

\end{document}